\documentclass[10pt, reqno]{amsart}
\usepackage[utf8]{inputenc}
\usepackage{amsmath,amssymb,amsthm,dsfont}
\usepackage{xspace}
\usepackage[colorlinks = true,
			cite color = cyan!70!blue,
			linkcolor = cyan!70!blue]{hyperref}
\usepackage{mathtools}
\usepackage[shortlabels]{enumitem}
\usepackage[T1]{fontenc}
\usepackage{tikz}
\newcommand{\dd}{\mathop{}\!\mathrm{d}}
 

\newif\iffast
\fasttrue

\iffast
  \usepackage[disable]{todonotes}

\else
  \usepackage{todonotes}
  \usepackage{showlabels}
\fi

\mathtoolsset{showonlyrefs}

\newcommand{\rd}{{\rm d}}
\newcommand{\e}{{\rm e}}
\newcommand{\Ran}{\mathop{\rm Ran}}
\newcommand{\N}{{\mathbb N}}
\newcommand{\R}{{\mathbb R}}
\newcommand{\C}{{\mathbb C}}

\newcommand\eps{\epsilon}
\newcommand{\dist}{\mathrm{dist}}
\newcommand\re{\mathrm{Re}\,}
\newcommand\im{\mathrm{Im}\,}
\newcommand\I{\mathrm{i}}

\DeclareMathOperator{\supp}{supp}

\newcommand{\g}{{\rm g}}

\DeclareMathOperator{\dom}{Dom}
\newcommand{\cI}{\mathcal I}
\newcommand{\cT}{\mathcal T}
\newcommand{\Schat}{\mathfrak S}

\newcommand{\sn}[2]{\left\|#1\right\|_{\cI_{#2}}}

\usetikzlibrary{arrows.meta,calc}

\let\Re\relax
\let\Im\relax
\DeclareMathOperator{\Re}{Re}
\DeclareMathOperator{\Im}{Im}

\newcommand{\SC}{\mathfrak{S}}

\newcommand{\schatten}{\mathfrak{S}} 
\newcommand{\normSch}[3]{\left\lVert #1 \right\rVert_{\mathfrak{S}^{#2}#3}}

\newcommand\Hc{\mathcal{H}}

\usepackage{scalerel,stackengine}
\stackMath%
\newcommand\widecheck[1]{%
\savestack{\tmpbox}{\stretchto{%
  \scaleto{%
    \scalerel*[\widthof{\ensuremath{#1}}]{\kern-.6pt\bigwedge\kern-.6pt}%
    {\rule[-\textheight/2]{1ex}{\textheight}}
  }{\textheight}%
}{0.5ex}}%
\stackon[1pt]{#1}{\scalebox{-1}{\tmpbox}}%
}

\usepackage{xcolor}

\DeclareSymbolFont{bbold}{U}{bbold}{m}{n}
\DeclareSymbolFontAlphabet{\mathbbold}{bbold}

\newcommand{\coloneq}{\mathrel{\vcentcolon=}}

\newtheorem{theorem}{Theorem}[section]

\newtheorem{proposition}[theorem]{Proposition}
\newtheorem{corollary}[theorem]{Corollary}
\newtheorem{lemma}[theorem]{Lemma}

\theoremstyle{definition}
\newtheorem{definition}[theorem]{Definition}
\newtheorem{remark}[theorem]{Remark}

\newtheoremstyle{stepstyle}
  {}
  {}
  {}
  {}
  {\bfseries}
  {.}
  { }
  {\thmname{#1}\thmnumber{ #2}\thmnote{ (#3)}}

\theoremstyle{stepstyle}

\DeclareMathOperator{\Tr}{Tr}

\begin{document}

\title[Orthonormal spectral cluster bounds on surfaces with boundary]{spectral cluster bounds for orthonormal functions on compact surfaces with boundary}

\author{Jean-Claude Cuenin}
\address[Jean-Claude Cuenin]{Department of Mathematical Sciences,\hfil\break Loughborough University, Loughborough, Leicestershire,\hfil\break LE11 3TU, United Kingdom}
\email{J.Cuenin@lboro.ac.uk}

\author{Xiaoyan Su}
\address[Xiaoyan Su]{Department of Mathematical Sciences,\hfil\break Loughborough University, Loughborough, Leicestershire,\hfil\break LE11 3TU, United Kingdom}
\email{suxiaoyan0427@hotmail.com}

\date{December 2026}


\begin{abstract}
We generalize the $L^q$ spectral cluster bounds of Smith--Sogge \cite{MR2316270} on a two-dimensional compact Riemannian manifold with boundary to systems of orthonormal functions, and we show optimality of these new bounds on the unit disk.  The spectral cluster bounds follow from localization arguments and resolvent estimates in Schatten spaces that are new in the context of orthonormal systems.
\end{abstract}



\maketitle

\setcounter{tocdepth}{1}
\tableofcontents
\clearpage

\section{Introduction and main results}
 Let $(M,g)$ be a smooth compact two-dimensional Riemannian manifold with boundary. Let $-\Delta_g$ be the Laplace--Beltrami operator, viewed as a nonnegative
self-adjoint operator on $L^2(M)$ with respect to the Riemannian volume measure~$\rd V_g$, and either Dirichlet or Neumann boundary conditions $\mathrm{bc}\in\{D,N\}$.
For $\lambda\geq1$, we define the spectral projection $\Pi_{\lambda}$ and the associated spectral cluster $E_{\lambda}$ by
\begin{equation}
\Pi_\lambda := \mathbf{1}_{[\lambda,\lambda+1)}(\sqrt{-\Delta_g}),\quad E_\lambda := \mathrm{Ran}(\Pi_\lambda) \subset L^2(M).
\end{equation}
Given a finite orthonormal system $(u_j)_{j\in J}$ in $E_\lambda$ and
coefficients $\nu_j\in\mathbb C$, we consider the density
\[
 \rho_\nu(x)=\sum_{j\in J}\nu_j|u_j(x)|^2.
\]
On a closed manifold and in the scalar case, Sogge's spectral cluster estimates~\cite{Sogge-1988-concerning} give sharp bounds on the $L^{q/2}$ norm of $\rho=|u|^2$. In the systems case, applying the scalar bound term by term with the triangle inequality yields an estimate proportional to $\|\nu\|_{\ell^1}$. The
question is how much of this growth can be saved by orthogonality. Frank and Sabin~\cite{FrankSabin-2017clust} extended
Sogge's spectral cluster estimates to
orthonormal systems. On a closed surface their estimate has the form
\[
\|\rho_\nu\|_{L^{q/2}}\lesssim
\lambda^{\delta(q)}\|\nu\|_{\ell^{\alpha(q)}},\quad \mbox{with}\quad
 (\delta(q),\alpha(q))=
 \begin{cases}
 \bigl(\frac12(1-\frac2q),\,\frac{2q}{q+2}\bigr), & 2\leq q\leq6,\\[2pt]
 \bigl(1-\frac4q,\,\frac q4\bigr), & 6\leq q\leq\infty .
 \end{cases}
\]
For $q\leq 6$, the saturating examples of Frank and Sabin~\cite{FrankSabin-2017clust} on the two-sphere $\mathbb{S}^2$ have rank $\#J=N$, with $1\ll N\ll\lambda$, and density of size
$(\lambda N)^{1/2}$ on an equatorial strip of area comparable to
$(N/\lambda)^{1/2}$. 

Boundaries allow concentration on smaller sets: Grieser observed that the whispering gallery eigenfunctions on the
disk~\cite{Grieserthesis} concentrate in a collar of width $\lambda^{-2/3}$. These eigenfunctions force a power of $\lambda$ strictly greater than $\delta(q)$ for $2<q<8$.
Smith and Sogge~\cite{MR2316270} proved the
sharp universal scalar bounds for smooth compact surfaces with
boundary, under either Dirichlet or Neumann conditions. 

\subsection{Upper bounds}
We prove the orthonormal analogue of the Smith--Sogge estimates. To our knowledge, this is the first paper
devoted to orthonormal spectral cluster bounds on compact manifolds
with boundary.

\begin{theorem}\label{thm:main}
  For each $q\in[2,8)\cup(8,\infty]$, there exists
  $C=C(M,g,q,\mathrm{bc})>0$ such that for any $\lambda\geq 1$, any finite orthonormal system $(u_j)_{j\in J}\subset E_{\lambda}$ and any sequence $\nu=(\nu_j)_{j\in J}\subset \C$, we have
  \begin{align}
    \bigg\|\sum_{j\in J} \nu_j |u_j|^2\bigg\|_{L^{q/2}(M)}
      \leq C
     \begin{cases}\label{eq:main_q_neq_8}
     \lambda^{\frac{2}{3}(1-\frac{2}{q})}\|\nu\|_{\ell^{\frac{3q}{q+4}}(J)}\quad &2\leq q< 8,\\   
     \lambda^{1-\frac{4}{q}}\|\nu\|_{\ell^{\frac{q}{4}}(J)},\quad &8<q\leq \infty. 
     \end{cases}
 \end{align}    
 For $q=8$ there is $C=C(M,g,\mathrm{bc})>0$ such that, for every
 $\lambda\geq1$, every finite orthonormal system
 $(u_j)_{j\in J}\subset E_\lambda$, and every $\kappa>0$, we have
 the restricted weak-type estimate
\begin{align}\label{eq:main_q=8}
 V_g(\{x\in M:\sum_{j\in J}  |u_j(x)|^2>\kappa\})
     \leq \left(\frac{C\lambda^{\frac12}(\#J)^{\frac12}}{\kappa}\right)^4.  
\end{align}
\end{theorem}

For $2<q<8$ the power of $\lambda$ is larger than in the closed-surface
case, while the power of $N$ for coefficients $\nu_j=1$ for $1\leq j\leq N$, and $\nu_j=0$ for $j>N$, is smaller by
the same amount. The two bounds have the same order when $N$ is
comparable to $\lambda$. For $q>8$ the exponents agree. In the scalar case, Smith and Sogge prove a strong $L^{q/2}$ bound at $q=8$. In the systems case, we obtain a restricted weak estimate at this endpoint, which suffices for obtaining strong estimates for $q\neq 8$ by interpolation. The strong endpoint case will be addressed in future work.

\begin{corollary}
Let $(u_j)_{j\in J}$ be as in Theorem~\ref{thm:main} and  set $\rho=\sum_{j\in J}|u_j|^2$. Assume $E\subset M$ contains at least half of the mass of $\rho$, i.e., $\int_E\rho\, \rd V_g\geq (\#J)/2$. Then
\[
V_g(E)\gtrsim (\#J/\lambda)^{2/3}.
\]
\end{corollary}

\begin{proof}
In Lorentz space notation (see Subsection \ref{ss:Lorentz-spaces}) the bound \eqref{eq:main_q=8} takes the form
\[
\|\rho\|_{L^{4,\infty}(M)}\leq C\lambda^{\frac12}(\#J)^{\frac12}.
\]
By H\"older's inequality in Lorentz spaces,
\begin{align}
(\#J)/2\leq \int_E \rho \,\rd V_g
\lesssim  V_g(E)^{\frac{3}{4}}\|\rho\|_{4,\infty}
\lesssim \lambda^{\frac{1}{2}}(\#J)^{\frac{1}{2}}V_g(E)^{\frac{3}{4}}, 
\end{align}
where we used \eqref{eq:main_q=8} in the last inequality. Rearranging gives the claimed bound.
\end{proof}

Corollary~\ref{cluster} of Theorem~\ref{comp} converts the cluster bounds of Theorem \ref{thm:main} to two-weight resolvent estimates in Schatten spaces (see Subsection \ref{ss:Schatten} for the definition of Schatten spaces). This mechanism is the analogue of \cite{MR4664427} in the orthonormal systems setting. Resolvent estimates of this type have applications, for instance, to spectral inequalities for Schr\"odinger operators with complex potentials; see \cite{FrankSabin-2017rest,MR4150258,MR5012875}.

\begin{corollary}\label{cor:intro-resolvent}
For $q\in(2,8)\cup(8,\infty)$, let $r(q)=2q/(q-2)$ and
\[
(\sigma(q),p(q))=
\begin{cases}
\displaystyle
\left(\frac{2}{3}\left(1-\frac{2}{q}\right),
      \frac{3q}{2(q-2)}\right), & 2<q<8,\\[6pt]
\displaystyle
\left(1-\frac{4}{q},\frac{q}{q-4}\right), & 8<q<\infty.
\end{cases}
\]
Then, for $\lambda\geq 1$, either sign $\pm$ and all $W_1,W_2\in L^{r(q)}(M)$,
\[
 \bigl\|W_1(-\Delta_g-(\lambda\pm\I)^2)^{-1}W_2\bigr\|_{\mathfrak S^{p(q)}}
 \lesssim \lambda^{\sigma(q)-1}
          \|W_1\|_{L^{r(q)}(M)}\|W_2\|_{L^{r(q)}(M)}.
\]
At $q=8$, for all $W_1,W_2\in L^{8/3,2}(M)$,
\[
 \bigl\|W_1(-\Delta_g-(\lambda\pm\I)^2)^{-1}W_2\bigr\|_{\mathfrak S^{2,\infty}}
 \lesssim \lambda^{-1/2}
          \|W_1\|_{L^{8/3,2}(M)}\|W_2\|_{L^{8/3,2}(M)}.
\]
The implicit constants may depend on $(M,g)$, the boundary condition,
and $q$.
\end{corollary}

\subsection{Lower bounds}
The next theorem gives matching powers for the Dirichlet Laplacian on the unit disk in a frequency window of length ten.

\begin{theorem}\label{thm:optimality}
  Let $(M,g)$ be the closed unit disk $\{|x|\leq 1\}$ in $\R^2$ with the Euclidean metric. Then for any $N_\lambda \in\mathbb N$ satisfying
  \begin{align}\label{N to infty N/lambda to zero}
\lim_{\lambda\to\infty}N_{\lambda}=\infty,\quad \lim_{\lambda\to\infty}\frac{N_{\lambda}}{\lambda}=0,
  \end{align}
  for all sufficiently large $\lambda$ there exist index sets $J_1,J_2,J_3$ with $\# J_i\asymp N_{\lambda}$, $i=1,2,3$, orthonormal Dirichlet eigenfunctions $(u_j)_{j\in J_1}$, $(v_j)_{j\in J_2}$, $(w_j)_{j\in J_3}$ with eigenvalues in $[\lambda^2, (\lambda +10)^2)$ such that for some $C>0$
  \begin{alignat}{2}
    \bigg\|\sum_{j\in J_1}  |u_j|^2\bigg\|_{L^{q/2}(M)}
     & \geq C\lambda^{\frac{2}{3}(1-\frac{2}{q})}N_{\lambda}^{\frac{q+4}{3q}}, &  & \quad 2 \leq q < 8, \label{ineq:low-bd-small-q}      \\
    \bigg\|\sum_{j\in J_2} |v_j|^2\bigg\|_{L^{q/2}(M)}
     & \geq C\lambda^{1-\frac{4}{q}}N_{\lambda}^{\frac{4}{q}},                 &  & \quad 8 < q \leq \infty, \label{ineq:low-bd-large-q}\\
\bigg\|\sum_{j\in J_3}  |w_j|^2\bigg\|_{L^{4,\infty}(M)}
     &\geq C\lambda^{\frac12}N_{\lambda}^{\frac12}.\label{ineq:low-bd-large-8}   
  \end{alignat}
The constants in the bounds are independent of $\lambda$ and $N_\lambda$, but may depend on $q$.
\end{theorem}

For $2\leq q<8$, we construct a family of densities of size $\lambda^{2/3}N_{\lambda}^{1/3}$ on a
boundary annulus of area comparable to $(N_{\lambda}/\lambda)^{2/3}$. For $q> 8$, we construct a family whose density near the
origin is of size $\lambda$ on an annulus of area
comparable to $(N_{\lambda}/\lambda)^2$, which has the same scales as in the point concentration examples on the sphere.
Both families give the matching weak $L^4$ norm at $q=8$. The density in the window of length 10 is the sum of the densities in its ten half-open unit windows. By the triangle inequality in $L^{q/2}$, or the quasi-triangle inequality in weak $L^4$ at $q=8$, at least one of those unit-window densities attains the lower bound up to a fixed factor. The choice of window may depend on $\lambda$, $q$ and the family. This gives optimality of the powers in Theorem~\ref{thm:main}. The construction relies on the asymptotics of Bessel functions and their zeros, together with a van der Corput lemma for oscillatory sums.


\subsection{Friedlander model}
The lower bounds for $q\leq 8$ can also be seen in the
Friedlander model~\cite{MR393861}: Take
\[
 M=[0,1]\times\bigl(\mathbb R/(4\pi\mathbb Z)\bigr),
 \qquad
 g=\mathrm dx^2+(1+x)^{-1}\mathrm dy^2.
\]
Writing $w(x)=(1+x)^{-1/2}$, the Riemannian measure is
$\mathrm dV_g=w(x)\,\mathrm dx\,\mathrm dy$, and
\[
 -\Delta_g=-w^{-1}\partial_x(w\partial_x)-(1+x)\partial_y^2.
\]
For the Fourier mode $e^{\I k y}$, where
$k\in\tfrac12\mathbb Z$, the normal operator has quadratic form
\[
 Q_k(v)=\int_0^1\bigl(|v'|^2+k^2(1+x)|v|^2\bigr)w\,\mathrm dx
\]
on $L^2([0,1],w\,\mathrm dx)$, with form domain $H_0^1(0,1)$ for
Dirichlet conditions and $H^1(0,1)$ for Neumann conditions. Let
$\omega_m(k)^2$ be the $m$th eigenvalue of the associated operator, allowing $k$ to vary over $\R$.
For $1\leq m\leq k$, the min--max principle gives
\[
 k^2\leq\omega_m(k)^2\leq k^2+C k^{4/3}m^{2/3}.
\]
Indeed, the lower bound follows from $1+x\geq1$. For the upper bound,
consider the span of the first $m$ Dirichlet sine functions on $(0,r)$
extended by zero. Since $w$ is bounded above and below, the Rayleigh
quotient on this subspace is at most
$k^2+C(m/r)^2+k^2r$. The choice $r=(m/k)^{2/3}$ gives the upper bound.

Fix $1\leq N\leq\varepsilon\lambda$, with $\varepsilon>0$ sufficiently
small. For $m\leq N$ the preceding bounds give
$\omega_m(\lambda/2)<\lambda\leq\omega_m(\lambda)$.
For $k'>k\geq0$, the min--max principle gives
$0\leq\omega_m(k')^2-\omega_m(k)^2\leq2(k'^2-k^2)$,
so $0\leq\omega_m(k')-\omega_m(k)\leq2(k'-k)$ since $\omega_m(k)\geq k$.
Thus we can choose $\eta_m\in[\lambda/2,\lambda]$ with $\omega_m(\eta_m)=\lambda$.
Rounding up to $k_m=\tfrac12\lceil2\eta_m\rceil$ increases $\omega_m$
by less than one. If $v_{m,k_m}$ is the corresponding
normalized normal eigenfunction, then
\[
 u_m(x,y)=(4\pi)^{-1/2}e^{\I k_m y}v_{m,k_m}(x),
 \qquad 1\leq m\leq N,
\]
are eigenfunctions of $-\Delta_g$ in the frequency window
$[\lambda,\lambda+1)$. They are orthonormal by Fourier orthogonality
when the $k_m$ differ and by orthogonality of the normal eigenfunctions
when they coincide.

Dropping the kinetic energy from
$Q_{k_m}(v_{m,k_m})-k_m^2$ gives
\[
 \int_M x|u_m|^2\,\mathrm dV_g
 \leq \frac{\omega_m(k_m)^2-k_m^2}{k_m^2}
 \lesssim (m/\lambda)^{2/3}.
\]
Consequently, for a sufficiently large fixed $A>0$, the collar
$E=\{x<A(N/\lambda)^{2/3}\}$ contains at least half the mass of each
$u_m$. Taking $\varepsilon$ so small that \(A\varepsilon^{2/3}\leq \tfrac12\), we have $E\subset \{x<1/2\}$ and
$V_g(E)\asymp(N/\lambda)^{2/3}$. For $\rho_N=\sum_{m=1}^N|u_m|^2$,
H\"older's inequality gives
\[
 \|\rho_N\|_{L^{q/2}(M)}
 \gtrsim N V_g(E)^{2/q-1}
 \asymp \lambda^{\frac23(1-\frac2q)}N^{\frac{q+4}{3q}},
 \qquad 2\leq q<8.
\]
At $q=8$, Lorentz-H\"older gives
\[
 N/2\leq\int_E\rho_N\,\mathrm dV_g
 \lesssim V_g(E)^{3/4}\|\rho_N\|_{L^{4,\infty}(M)},
\]
so $\|\rho_N\|_{L^{4,\infty}(M)}\gtrsim\lambda^{1/2}N^{1/2}$.

\subsection{Proof strategy}
The proof of Theorem~\ref{thm:main} starts from the restricted weak Schatten estimate~\eqref{ineq: weak form} for the spectral projector. Frank and Sabin~\cite{FrankSabin-2017clust} estimate a smoothed spectral projector using
a Schatten version of the Carleson--Sj\"olin oscillatory integral theorem. We use functional
calculus in Subsection~\ref{ss:reduction-to-resolvent-estimates} to reduce the critical estimate to the stationary weak Schatten bound
\begin{align}\label{eq:intro-Schatten-4}
 \bigl\|\mathbf 1_E(-\Delta_g-(\lambda+\I)^2)^{-1}
 \bigr\|_{\mathfrak S^{4,\infty}}
 \lesssim \lambda^{-3/4}|E|^{3/8}
\end{align}
for measurable $E\subset M$. 
As Smith and Sogge~\cite{MR2316270} do, we then use reflection across the boundary, which turns the boundary conditions into parity
conditions for an operator with Lipschitz coefficients on a manifold without boundary. Smith and Sogge use an auxiliary Cauchy problem for the wave equation, while we work directly in the stationary setting. We adapt
their angular decomposition near the boundary to that setting and use wave packets
to prove dispersive and propagation estimates, with a spatial coordinate as the evolution variable. Their homogeneous estimate is for the operator obtained by
transporting wave-packet coefficients along the Hamiltonian flow
and then reconstructing the function with the wave packet transform~\cite[Section~5]{MR2316270}.
We prove a one-dimensional version of the phase-space localization
theorem of Marzuola, Metcalfe and
Tataru~\cite[Theorem~2]{MarzuolaMetcalfeTataru-2010} for the exact
propagator of a regularized first-order operator (Proposition~\ref{prop:packet-localization}). The matrix elements of the propagator in a wave-packet frame decay rapidly away from the graph of the Hamiltonian flow.
Together with the separation of trajectories with different
initial frequencies, this gives an $L^1\to L^\infty$ dispersive
estimate on each dyadic angular band $|\xi_2/\xi_1|\asymp\theta$ (Proposition~\ref{prop:common-dispersion}). The gliding band $|\xi_2/\xi_1|\lesssim\lambda^{-1/3}$ is handled by interpolation between Hilbert--Schmidt and operator norm bounds.
On the tangential angular bands above the gliding scale, the Hilbert--Schmidt bound gains \(\theta^{1/2}\) as the angle decreases, while the Schatten-six bound has a factor \(\theta^{-1/6}\).
We balance the two bounds at each singular-value index when summing over angles (Proposition~\ref{prop:bourgain-interpolation}). Combining the tangential, transverse and elliptic estimates gives
the weak Schatten-four estimate~\eqref{eq:intro-Schatten-4}. Proposition~\ref{prop:cluster-interpolation} gives the restricted weak density bound at $q=8$ and the strong bounds on either side by interpolation.

A major technical obstacle that we have to deal with is that smoothing errors can be large near the boundary: in a boundary collar of width \(r_\theta=\sqrt{\theta/\lambda}\) they can be as large as \(\sqrt{\lambda\theta}\). A ray with normal speed comparable to \(\theta\) spends only \(O(r_\theta/\theta)\) time there. The product is \(O(1)\), since \(\lambda r_\theta^2/\theta=1\). This is the balance behind the weighted \(L^2\) estimates used in the smoothing error bounds. Here, we also deviate from the approach of Smith and Sogge. To control error terms via inhomogeneous estimates, they use bounded $2$-variation along the
flow and the Koch--Tataru atomic decomposition~\cite[Section~4]{MR2316270}. We estimate a
zero-initial-data inverse on a bounded interval by the Gohberg--Krein triangular truncation theorem (Lemma~\ref{lem:common-volterra}). The weighted $L^2$ estimates allow us to absorb the smoothing error in Lemma~\ref{lem:tan-perturbed-inverse}.

\subsection{Organisation of the paper}
In Section~\ref{s:prelims} we recall the Lorentz and Schatten space facts used in this paper. In Section~\ref{s:reductions} we reduce the spectral cluster estimate to a resolvent estimate, reflect across the boundary, smooth the coefficients and split the symbol into elliptic and characteristic parts. In Section~\ref{sec:elliptic-region} we handle the elliptic part, and in Section~\ref{s:characteristic} we reduce the characteristic part to first-order resolvents.

\begin{figure}[!ht]
  \centering
  \begingroup
  \linespread{1}\fontsize{10}{12}\selectfont
  \newcommand{\proofhead}[1]{\textbf{#1}}
  \resizebox{\linewidth}{!}{%
    \begin{tikzpicture}[
        x=1pt, y=-1pt,
        step box/.style={anchor=north, align=center, draw=black!78,
          line width=.48pt, rounded corners=2pt, outer sep=.25pt,
          inner xsep=5.5pt, inner ysep=4.5pt, minimum height=32pt},
        tall box/.style={step box, minimum height=44pt, minimum width=#1},
        result/.style={step box, draw=black, line width=.65pt,
          minimum height=26pt, inner xsep=12pt, inner ysep=6pt},
        branch/.style={draw=black, line width=.58pt, line join=round},
        dep/.style={branch, shorten >=1.3pt, -{Latex[length=5pt,width=4.5pt]}}
      ]
      \node[step box, minimum width=210pt] (local) at (0,0)
        {\proofhead{Localization, reflection and smoothing}\\
          Section~\ref{s:reductions}};
      \node[step box, minimum width=124pt] (factor) at (0,56)
        {\proofhead{First-order reduction}\\
          Proposition~\ref{prop:characteristic-resolvent-reduction}};
      \node[tall box=162pt] (common) at (-67,112)
        {\proofhead{Wave packets and dispersion}\\
          First-order Schatten estimates\\
          Sections~\ref{s:wave-packet-propagation}--\ref{s:common-schatten}};
      \node[tall box=112pt] (smoothing) at (93,112)
        {\proofhead{Absorption of the}\\ \proofhead{smoothing error}\\
          Lemma~\ref{lem:tan-perturbed-inverse}};

      \node[tall box=96pt] (elliptic) at (-185,180)
        {\proofhead{Elliptic estimate}\\
          \vphantom{p}Section~\ref{sec:elliptic-region}};
      \node[tall box=114pt] (transverse) at (-67,180)
        {\proofhead{Transverse estimate}\\
          Proposition~\ref{prop:transverse-resolvent}};
      \node[tall box=122pt] (dyadic) at (63,180)
        {\proofhead{Dyadic angular bands}\\ Local resolvent bound\\
          Proposition~\ref{prop:tangential-local-resolvent}};
      \node[tall box=96pt] (gliding) at (185,180)
        {\proofhead{Gliding estimate}\\
          Proposition~\ref{prop:gliding-resolvent}};

      \node[step box, minimum width=162pt] (angular) at (124,248)
        {\proofhead{Tangential angular endpoint}\\
          Proposition~\ref{prop:bourgain-interpolation}};
      \node[result, minimum width=292pt] (closure) at (0,304)
        {\proofhead{Global resolvent and projector estimates}\quad
          Section~\ref{s:resolvent-closure}};
      \node[result, minimum width=96pt] (theorem) at (0,368)
        {\proofhead{Theorem~\ref{thm:main}}};

      \draw[branch] (local.south) -- ++(0,11) coordinate (from-local);
      \draw[dep] (from-local) -| (elliptic.north);
      \draw[dep] (from-local) -- (factor.north);
      \draw[branch] (factor.south) -- ++(0,11) coordinate (from-factor);
      \draw[dep] (from-factor) -| (common.north);
      \draw[dep] (from-factor) -| (gliding.north);
      \draw[branch] (common.south) -- ++(0,11) coordinate (from-common);
      \draw[dep] (from-common) -- (transverse.north);
      \draw[dep] (from-common) -| ([xshift=-30pt]dyadic.north);
      \draw[dep] (smoothing.south) -- (smoothing |- dyadic.north);

      \coordinate (tangent-row) at ([yshift=13pt]angular.north);
      \draw[dep] (dyadic.south) -- (dyadic |- tangent-row)
        -| ([xshift=-30pt]angular.north);
      \draw[dep] (gliding.south) -- (gliding |- tangent-row)
        -| ([xshift=30pt]angular.north);
      \coordinate (global-row) at ([yshift=16pt]closure.north);
      \draw[dep] (elliptic.south) -- (elliptic |- global-row)
        -| ([xshift=-124pt]closure.north);
      \draw[dep] (transverse.south) -- (transverse |- global-row)
        -| (closure.north);
      \draw[dep] (angular.south) -- (angular |- closure.north);
      \draw[dep] (closure.south) -- node[midway, right=6pt, inner sep=0pt]
        {Proposition~\ref{prop:cluster-interpolation}} (theorem.north);
    \end{tikzpicture}%
  }
  \par\endgroup
  \caption{Main dependencies in the proof of Theorem~\ref{thm:main}.}
  \label{fig:proof-dependencies}
\end{figure}
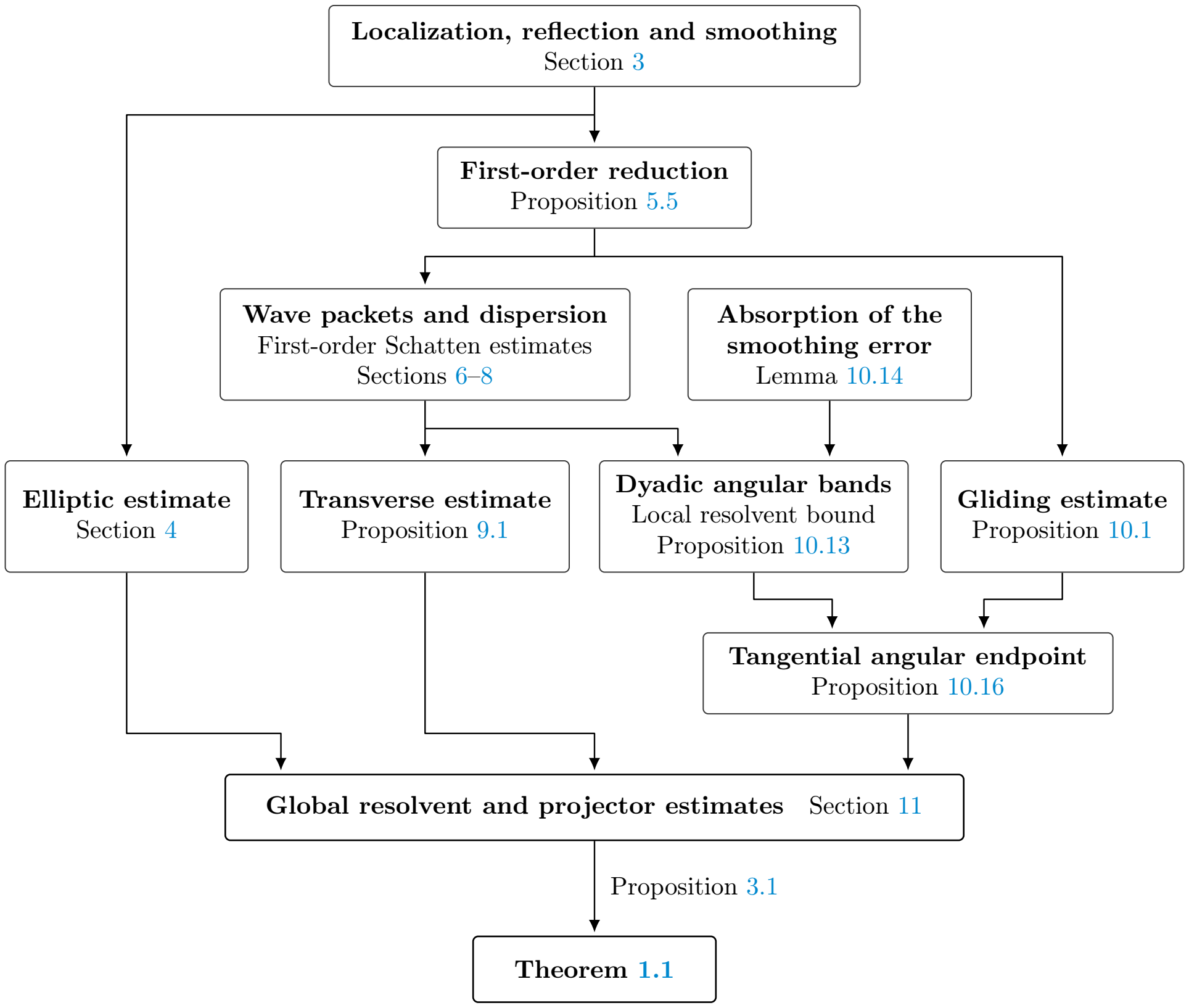

In Sections~\ref{s:wave-packet-propagation}--\ref{s:common-schatten} we develop the wave-packet, dispersive and Schatten estimates used in the transverse and tangential regions, treated in Sections~\ref{ss:transverse} and~\ref{s:tangential}, respectively. In the tangential region we handle the gliding band separately and sum the estimates for the other bands over dyadic angles. In Section~\ref{s:resolvent-closure} we return to the Dirichlet and Neumann spectral projectors and complete the proof of Theorem~\ref{thm:main}. In Section~\ref{ss:disk example} we establish lower bounds on the disk that prove Theorem \ref{thm:optimality}. We prove the uniform Schatten resolvent estimates in Sections~\ref{s:cluster-to-resolvent} and~\ref{s:comparison} by reducing to the orthonormal spectral cluster bounds. Appendix~\ref{sec:Pseudodifferential-calculus} contains the pseudodifferential calculus used in the reductions. Figure~\ref{fig:proof-dependencies} shows the main dependencies in the proof of Theorem~\ref{thm:main}.

\newpage

\section{Preliminaries}\label{s:prelims}

Throughout, inner products are conjugate linear in the first variable
and linear in the second. In particular,
$\langle u,v\rangle_{L^2(M)}=\int_M\overline u v\,\rd V_g$, and
$|u\rangle\langle v|$ denotes the linear operator
$f\mapsto u\langle v,f\rangle$.
Our convention for the Fourier transform is
\[
 \widehat f(\xi)=\int_{\R^d}e^{-\I x\cdot\xi}f(x)\,\rd x,
 \qquad D_j=-\I\partial_j.
\]
We write $A\lesssim B$ if $A\leq CB$ for a constant independent of
the large parameters, and $A\asymp B$ if $A\lesssim B$ and $B\lesssim A$. 

\subsection{Lorentz spaces}\label{ss:Lorentz-spaces}

Let $(X,\mu)$ be a $\sigma$-finite measure space and let $f:X\to\C$ be a
measurable function. Its distribution function is defined by
\[
\mu_f(\alpha)
\coloneq
\mu\big(\{x\in X:\ |f(x)|>\alpha\}\big),
\qquad \alpha>0.
\]

For $1\le p<\infty$ and $1\le q\le\infty$, the Lorentz space $L^{p,q}(X)$ consists
of all measurable functions $f$ for which the (quasi-)norm
\[
\|f\|_{L^{p,q}(X)}
\coloneq
\begin{cases}
\displaystyle
\left(
\int_0^\infty
\big(\alpha\,\mu_f(\alpha)^{1/p}\big)^q\,
\frac{d\alpha}{\alpha}
\right)^{1/q},
& 1\le q<\infty, \\[1.2em]
\displaystyle
\sup_{\alpha>0} \alpha\,\mu_f(\alpha)^{1/p},
& q=\infty,
\end{cases}
\]
is finite.
The space $L^{p,p}(X)$ coincides with the usual Lebesgue space $L^p(X)$, with
equivalent norms. For fixed $p$, the Lorentz spaces satisfy the continuous
embeddings
\[
L^{p,1}(X)\subset L^{p,q}(X)\subset L^{p,\infty}(X),
\qquad 1\le q\le\infty.
\]
\subsection{Schatten spaces}\label{ss:Schatten}
We recall the definition and some basic properties of Schatten spaces. For background, we refer, for instance, to~\cite{Simon-2005}. 

In the following, $\Hc,\Hc'$ are (complex) separable Hilbert spaces, $\mathcal{B}(\Hc,\Hc')$ denotes the space of bounded operators $A:\Hc\to \Hc'$, equipped with the operator norm $$\|A\|_{\mathcal{B}(\Hc,\Hc')}\coloneq\sup_{\|u\|_{\Hc}=1}\|Au\|_{\Hc'},$$ and $\mathcal{C}(\Hc,\Hc')$ denotes the subspace of compact operators. If the spaces are clear from the context, we also write $\|A\|=\|A\|_{\mathcal{B}(\Hc,\Hc')}$.

\begin{definition}\label{def.Schatten spaces}
Let $p\in[1,\infty]$.
For $A\in \mathcal{C}(\Hc,\Hc')$ let
$(s_n(A))_{n=1}^{\infty}$
denote the nonincreasing sequence of singular values of $A$, i.e.\ the
eigenvalues of $(A^*A)^{1/2}$.
The Schatten $p$-norm of $A$ is defined by
\[
\|A\|_{\SC^p(\Hc;\Hc')}
\coloneq
\begin{cases}
\displaystyle
\bigg(\sum_{n=1}^{\infty} s_n(A)^p\bigg)^{1/p},& 1\le p<\infty, \\
\|A\|,& p=\infty.
\end{cases}
\]
For $p<\infty$, the Schatten class $\SC^p(\Hc;\Hc')$ consists of compact operators with finite $p$-norm.
For $p=\infty$ we set $\SC^\infty(\Hc;\Hc')=\mathcal B(\Hc,\Hc')$ with the operator norm.
More generally, for $1\leq p<\infty$ and $1\leq q\leq\infty$ we say that a compact operator
$A$ belongs to the Schatten--Lorentz space $\mathfrak S^{p,q}(\Hc;\Hc')$ if the sequence $(s_n(A))_{n\ge1}$ belongs
to the Lorentz sequence space $\ell^{p,q}(\N)$. For $1\le p<\infty$, the
corresponding quasi-norm is given by
\[
\|A\|_{\mathfrak S^{p,q}(\Hc;\Hc')}
\coloneq
\begin{cases}
\displaystyle
\bigg(\sum_{n=1}^\infty n^{\frac{q}{p}-1}\, s_n(A)^q\bigg)^{\!1/q},
& 1\le q<\infty, \\[1.2em]
\displaystyle
\sup_{n\ge1} n^{1/p}\, s_n(A),
& q=\infty.
\end{cases}
\]
\end{definition}

If $\Hc=\Hc'$, we write $\schatten^{\alpha}(\Hc)$ instead of $\schatten^{\alpha}(\Hc,\Hc')$ (and similarly $\mathcal{B}(\Hc)$ and $\mathcal{C}(\Hc)$), and we sometimes omit $\Hc,\Hc'$ if it is clear from the context which Hilbert spaces are meant. The spaces $\mathfrak S^{p,\infty}(\Hc;\Hc')$ are called \emph{weak Schatten
spaces}. For $1<p<\infty$, they can be equipped with the norm
\[
\|A\|_{\mathfrak S^{p,\infty}(\Hc;\Hc')}
\coloneq
\sup_{N\in\N} N^{\frac{1}{p}-1}\sum_{n=1}^N s_n(A),
\]
which we use as the weak Schatten norm from this point onward.
It is equivalent to the weak quasi-norm in Definition \ref{def.Schatten spaces}. 
It follows from $s_n(AB)\leq s_n(A)\|B\|$ that
\[
\|AB\|_{\mathfrak S^{p,\infty}}\leq \|A\|_{\mathfrak S^{p,\infty}}\|B\|.
\]

\subsubsection{Marcinkiewicz interpolation}
We will use the following Schatten space version of the Marcinkiewicz interpolation theorem. Write
\[
 \mathcal Y_q=
 \begin{cases}
 \mathfrak S^1,&q=1,\\
 \mathfrak S^{q,\infty},&1<q<\infty,\\
 \mathcal B,&q=\infty.
 \end{cases}
\]
All of the above spaces are taken over operators from $\Hc$ to $\Hc'$.

\begin{theorem}\label{thm: Marcinkiewicz interpolation}
Let $1\le p_0\neq p_1\le\infty$ and $1\le q_0\neq q_1\le\infty$.
Let $(X,\mu)$ be a $\sigma$-finite measure space, $\Hc,\Hc'$ separable
Hilbert spaces, and $\mathcal T$ a linear map from simple functions
of finite-measure support, identified almost everywhere, into
$\mathcal B(\Hc,\Hc')$.
Suppose that
\[
 \|\mathcal T(\mathbf1_E)\|_{\mathcal Y_{q_i}}
 \leq M_i\mu(E)^{1/p_i},\qquad i=0,1,
\]
for every measurable $E$ of finite positive measure, with
$1/\infty=0$.
Let $0<\theta<1$ and define $p,q$ by
\begin{equation*}
\frac1p=\frac{1-\theta}{p_0}+\frac{\theta}{p_1},
\qquad
\frac1q=\frac{1-\theta}{q_0}+\frac{\theta}{q_1}.
\end{equation*}
For $1\leq r<\infty$, the map extends uniquely to a bounded operator
$L^{p,r}(X)\to\mathfrak S^{q,r}$, with
\[
 \|\mathcal T(W)\|_{\mathfrak S^{q,r}}
 \leq C M_0^{1-\theta}M_1^\theta\|W\|_{L^{p,r}}.
\]
The constant may depend on $p_0,p_1,q_0,q_1,\theta,r$, but not on the
Hilbert spaces. In particular, if $p\leq q$, then
\[
 \|\mathcal T(W)\|_{\mathfrak S^q}
 \leq C M_0^{1-\theta}M_1^\theta\|W\|_{L^p}.
\]
\end{theorem}

\begin{proof}
Following the argument of
\cite[Theorem~2.10 and Remark~1 thereafter]{Simon-2005},
apply the scalar off-diagonal Marcinkiewicz theorem
\cite[Theorem~1.4.19]{MR3243734} to the maps 
\[
W\mapsto (\langle f_j,\mathcal T(W)e_j\rangle)_{j=1}^N,
\]
where $(e_j)_{j=1}^N$ and
$(f_j)_{j=1}^N$ are finite
orthonormal systems in $\Hc$ and $\Hc'$, respectively. 
Indeed, by Ky Fan's inequality the sum of the $k$ largest absolute
values of these matrix elements is bounded by $\sum_{j=1}^k s_j(\mathcal T(W))$.
Thus the endpoint bounds hold uniformly in $N$. For simple $W$ of finite-measure
support, $\mathcal T(W)$ is compact since one of the $q_i$ is finite.
Choosing right and left singular vectors and taking the supremum over $N$
gives the stated estimate. The extension follows by density. Taking $r=p$ and using
$\mathfrak S^{q,p}\subseteq\mathfrak S^q$ when $p\leq q$
gives the strong estimate. 
\end{proof}


\subsubsection{Gohberg--Krein theorem}
 We shall require the following Christ--Kiselev type lemma in Schatten spaces. It is a special case of \cite[Theorem 6.3]{MR264447} due to Gohberg and Krein, see also \cite[Theorem 7.2]{MR2002663}. This result was rediscovered by Hadama in the context of Strichartz estimates \cite{MR4912672}, and we adopt the formulation given there.
We use it in Lemma~\ref{lem:common-volterra} and Section~\ref{s:comparison}.

\begin{theorem}\label{thm:Gohberg-Krein}
Let $\mathfrak h$ be a separable Hilbert space.
Let $-\infty \le a < b \le \infty$, let $1<\alpha<\infty$, and let
$$
K : (a,b)\times(a,b) \to \mathcal B(\mathfrak h)
$$
be strongly continuous. Define the integral operator $T$ on
$L^2((a,b);\mathfrak h)$ by
$$
(T g)(t)
= \int_a^b K(t,s)\, g(s)\, ds.
$$
Assume that $T \in \mathfrak S^\alpha\big(L^2((a,b);\mathfrak h)\big)$.
Define the truncated operator $T_<$ by
$$
(T_< g)(t)
= \int_a^t K(t,s)\, g(s)\, ds.
$$
Then $T_< \in \mathfrak S^\alpha\big(L^2((a,b);\mathfrak h)\big)$ and there exists a constant $C_\alpha>0$, depending only on $\alpha$, such that
$$
\|T_<\|_{\mathfrak S^\alpha(L^2((a,b);\mathfrak h))}
\le C_\alpha\,
\|T\|_{\mathfrak S^\alpha(L^2((a,b);\mathfrak h))}.
$$
\end{theorem}

By density of finite-rank operators with smooth compactly supported kernels,
triangular truncation extends to a bounded map on $\mathfrak S^\alpha$.
For $T\in\mathfrak S^\alpha\cap\mathfrak S^2$ this amounts to multiplying
its Hilbert--Schmidt kernel by $\mathbf1_{\{s<t\}}$, since the approximation
can be made in $\mathfrak S^{\min(\alpha,2)}$.

\subsection{$L^{\infty}$ bound}

For a smooth compact surface with boundary, the spectral cluster
estimate of Smith and Sogge~\cite[(1.5)]{MR2316270} at $q=\infty$ gives
\begin{equation}\label{eq:surface-cluster-supremum}
 \|\Pi_\lambda\|_{L^2(M)\to L^\infty(M)}\lesssim\lambda^{1/2}
\end{equation}
for either Dirichlet or Neumann boundary conditions.

The bound \eqref{eq:surface-cluster-supremum} immediately yields the $q=\infty$ case in Theorem \ref{thm:main}, as a consequence of the following abstract result. Its proof may be found, e.g., in \cite{cuenin2025spectralclusterboundsorthonormal}.

\begin{proposition}\label{Prop.Linfty}
 Let $(X,\rd x),(Y,\rd y)$ be measure spaces, and let $T:L^2(Y)\to L^\infty(X)$ be a bounded operator with continuous integral kernel. 
If $J$ is a countable index set, $(u_j)_{j\in J}$ an orthonormal system in $L^2(Y)$ and $(\nu_j)_{j\in J}\subset \C$, then
\begin{equation*}
    \|\sum_{j\in J} \nu_j|Tu_j|^2\|_{L^{\infty}(X)}\leq \|T\|_{L^2(Y)\to L^{\infty}(X)}^2\sup_{j\in J} |\nu_j|.
\end{equation*}
\end{proposition}

\section{Reductions}\label{s:reductions}

We will establish the restricted weak Schatten bound
  \begin{align}\label{ineq: weak form}
\normSch{\mathbf{1}_{E}\Pi_{\lambda}\mathbf{1}_E}{2,\infty}{(L^2(M))}\lesssim \lambda^{\frac{1}{2}} |E|^{\frac{3}{4}},  
  \end{align}
for every measurable $E\subset M$. We first give the interpolation
and duality argument that yields the stated main theorem from this bound.

\begin{proposition}\label{prop:cluster-interpolation}
For either Dirichlet or Neumann boundary conditions, \eqref{ineq: weak form} implies
Theorem~\ref{thm:main}, with constants depending on $q$, the manifold, and the boundary condition, but not on
$\lambda$, the orthonormal system $(u_j)_{j\in J}$, or its coefficients $(\nu_j)_{j\in J}$.
\end{proposition}

\begin{proof}
We assume that $2<q<\infty$. The result $q=\infty$ follows from Proposition \ref{Prop.Linfty}, and the case $q=2$ is trivial since $\|u_j\|_2=1$.

Fix $\lambda\geq1$ and consider the linear map
\[
 \mathcal T_\lambda(W)=\Pi_\lambda W\Pi_\lambda.
\]
For $W\in L^1(M)$, this is a finite-rank operator with
matrix elements $\int_M W\overline{e_j}e_k\rd V_g$ in an orthonormal
basis $(e_j)$ of $E_\lambda$, extended by zero on $E_\lambda^\perp$.
These entries are well defined since the eigenfunctions are bounded.
Set $K_\lambda(x)=\sum_j|e_j(x)|^2$. By
\eqref{eq:surface-cluster-supremum},
\[
 K_\lambda(x)\leq C\lambda\quad\hbox{a.e. on }M.
\]
For $W=\mathbf{1}_E$, positivity therefore gives
$\|\mathcal T_\lambda(\mathbf{1}_E)\|_{\mathfrak S^1}
=\int_E K_\lambda\leq C\lambda |E|$.
Thus
\begin{equation}\label{eq:sandwich-extreme-bounds}
 \|\mathcal T_\lambda(\mathbf{1}_E)\|_{\mathfrak S^1}
       \leq C\lambda |E|,\qquad
 \|\mathcal T_\lambda(\mathbf{1}_E)\|_{\mathcal B}
       \leq 1.
\end{equation}
The second estimate follows by Cauchy-Schwarz since $\|\Pi_\lambda\|,\|\mathbf{1}_E\|_{L^{\infty}}\leq 1$.
For $B=\mathbf1_E\Pi_\lambda$, the operators
$B^*B=\Pi_\lambda\mathbf1_E\Pi_\lambda$ and
$BB^*=\mathbf1_E\Pi_\lambda\mathbf1_E$ have the same nonzero
eigenvalues. Hence \eqref{ineq: weak form} gives
\begin{align}\label{eq:sandwich-restricted-endpoint}
 \|\mathcal T_\lambda(\mathbf1_E)\|_{\mathfrak S^{2,\infty}}
       \lesssim\lambda^{\frac{1}{2}} |E|^{\frac{3}{4}}.
\end{align}
Let $2<q<8$. Apply Theorem~\ref{thm: Marcinkiewicz interpolation}
to $\mathcal T_\lambda$ between the endpoints
$(p_0,q_0)=(\infty,\infty)$ and $(p_1,q_1)=(4/3,2)$, with
\[
 \theta=\frac43\left(1-\frac2q\right)\in(0,1),\qquad
 \frac1p=\frac{3\theta}{4}=1-\frac2q,\qquad
 \frac1s=\frac \theta2=\frac23\left(1-\frac2q\right).
\]
Here \(s\) denotes the Schatten exponent called \(q\) in Theorem~\(\ref{thm: Marcinkiewicz interpolation}\). Taking \(r=p\) and using \(p<s\) gives the strong estimate
\begin{equation}\label{eq:sandwich-low-q}
 \|\mathcal T_\lambda(W)\|_{\mathfrak S^{3q/(2(q-2))}}
 \lesssim_q\lambda^{\frac23(1-2/q)}
                  \|W\|_{L^{q/(q-2)}}.
\end{equation}
For $8<q<\infty$, interpolate between $(p_0,q_0)=(1,1)$ and
$(p_1,q_1)=(4/3,2)$ with
\[
 \theta=\frac8q\in(0,1),\qquad
 \frac1p=1-\frac \theta4=1-\frac2q,\qquad
 \frac1s=1-\frac \theta2=1-\frac4q.
\]
Now $p=q/(q-2)<q/(q-4)=s$, and the power of $\lambda$ is $1-\theta+\theta/2=1-4/q$, giving
\begin{equation}\label{eq:sandwich-high-q}
 \|\mathcal T_\lambda(W)\|_{\mathfrak S^{q/(q-4)}}
 \lesssim_q\lambda^{1-4/q}\|W\|_{L^{q/(q-2)}}.
\end{equation}

We now fix an orthonormal system
$(u_j)_{j\in J}\subset E_\lambda$ as in Theorem~\ref{thm:main} and set
\[
 \gamma=\sum_{j\in J}\nu_j|u_j\rangle\langle u_j|.
\]
The space $E_\lambda$ is finite dimensional, so $J$ is finite, and
$\|\gamma\|_{\mathfrak S^{s'}}=\|\nu\|_{\ell^{s'}}$. The definition of $\mathcal T_\lambda$
and $\Pi_\lambda\gamma\Pi_\lambda=\gamma$ yield
\[
 \left|\int_M W\sum_{j\in J}\nu_j|u_j|^2\,\rd V_g\right|
 =|\Tr(\mathcal T_\lambda(W)\gamma)|
 \leq\|\mathcal T_\lambda(W)\|_{\mathfrak S^s}
                         \|\nu\|_{\ell^{s'}}.
\]
Lebesgue duality with $p=(q/2)'$ proves
\eqref{eq:main_q_neq_8}, since $s'=3q/(q+4)$ in
\eqref{eq:sandwich-low-q} and $s'=q/4$ in
\eqref{eq:sandwich-high-q}. 

Finally, for  $q=8$ and $\nu_j=1$ let $N=\#J$ and
$E_\kappa=\{\sum_{j\in J}|u_j|^2>\kappa\}$. The rank-$N$ projection $\gamma$ and
\eqref{eq:sandwich-restricted-endpoint} give
\[
 \kappa|E_\kappa|
 \leq\Tr(\mathcal T_\lambda(\mathbf1_{E_\kappa})\gamma)
 \leq\sum_{n=1}^N s_n(\mathcal T_\lambda(\mathbf1_{E_\kappa}))
 \lesssim\lambda^{1/2}|E_\kappa|^{3/4}N^{1/2}.
\]
If $|E_\kappa|>0$, divide and raise to the fourth power to obtain
\eqref{eq:main_q=8}; the zero-measure case is immediate.
\end{proof}

It remains to prove \eqref{ineq: weak form}. A finite partition into
interior and boundary charts will be carried out at the resolvent level
below. We start with a sequence of reductions.

\subsection{Reduction to resolvent estimates}\label{ss:reduction-to-resolvent-estimates}
We start with the elementary inequality
\begin{align}
\im(\tau^2-(\lambda+\I)^2)^{-1}\gtrsim \lambda^{-1}\mathbf{1}_{[\lambda,\lambda+1)}(\tau),\quad \tau\in \R.
\end{align}
By the functional calculus, it follows that
\begin{align}
\im (-\Delta_{g}-(\lambda+\I)^2)^{-1}\gtrsim \lambda^{-1}\Pi_{\lambda},
\end{align}
in the quadratic form sense. Using the resolvent identity
\begin{align}
\im (-\Delta_g-(\lambda+\I)^2)^{-1}
= 2\lambda\,(-\Delta_g-(\lambda+\I)^2)^{-1}
(-\Delta_g-(\lambda-\I)^2)^{-1}
 \end{align}
 and a $TT^*$ argument, we then see that \eqref{ineq: weak form} would follow from the resolvent estimate
\begin{align}\label{ineq:resolvent on M}
  \normSch{\mathbf{1}_{E}(-\Delta_{g}-(\lambda\pm \rm i)^2)^{-1}}{4,\infty}{(L^2(M))}\lesssim \lambda^{-\frac{3}{4}} |E|^{\frac{3}{8}}.
\end{align}

\subsection{Reflection across the boundary}\label{ss:boundary-reduction}
We work in a boundary normal chart where $x_2>0$ defines the manifold and $x_1$ is a coordinate function on $\partial M$ chosen so that $\partial_{x_1}$ has unit length along $\partial M$. In these coordinates,
\[
 g^{22}=1,\qquad g^{12}=0,\qquad g^{11}(x_1,0)=1.
\]
We now extend the coefficient \( g^{11} \) and the density $\rho=(g^{11})^{-1/2}$ evenly across \( x_2=0 \) by setting
\[
  g^{11}(x_1,-x_2)=g^{11}(x_1,x_2)
  ,\quad x_2\geq 0.
\]
The extended coefficients are then piecewise smooth, and of Lipschitz
regularity across \( x_2=0 \). 

After possibly shrinking and rescaling the chart, we may assume that $g^{11}$ has a global extension to $\R^2$ satisfying
\begin{equation}\label{eq: def. c_0}
\|g^{11}-1\|_{C^N(\R^2_+)}\leq c_0,
 \qquad g^{11}=1\quad\hbox{outside }B_{3/4}(0),
\end{equation}
for a sufficiently large fixed $N$. The constant $c_0$ can be chosen
as small as required below. A fixed rescaling replaces $\lambda\pm\I$ by $\mu\pm\I r$, where
$\mu=r\lambda$ and $r>0$ is fixed. By the spectral theorem we may use
$\nu\pm\I$ instead, with $\nu=\max(\mu,1)$, since
\[
 \sup_{s\geq0}\left|\frac{s-(\nu\pm\I)^2}{s-(\mu\pm\I r)^2}\right|\lesssim_r1.
\]

Since the reflected metric is only Lipschitz across \( x_2=0 \), we
define the Laplacian using quadratic-form methods. More precisely, let $A$ be the nonnegative self-adjoint operator in
$L^2(\R^2,\rho\,dx)$ associated with the densely defined, closed, nonnegative symmetric form
\begin{equation}\label{eq:doubled-form}
 Q(u,v)=\int_{\R^2}
       (g^{11}\overline{\partial_1u}\,\partial_1v
          +\overline{\partial_2u}\,\partial_2v)\rho\,dx,
 \qquad \dom Q=H^1(\R^2).
\end{equation}
Distributionally,
\begin{equation}\label{Laplacian near the boundary}
 A=-g^{11}\partial_1^2-\partial_2^2
       -\rho^{-1}\partial_1(\rho g^{11})\partial_1
       -\rho^{-1}(\partial_2\rho)\partial_2.
\end{equation}
The first-order coefficients are bounded since $g^{11}\in W^{1,\infty}$. 

The operator domain of $A$ is
\begin{equation}\label{eq:operator domain}
 \dom A=\{u\in H^1: Q(v,u)=\langle v,f\rangle
                   \text{ for some }f\in L^2\text{ and all }v\in H^1\}.
\end{equation}
The first and second representation theorems for quadratic forms \cite[Theorems VI.2.1 and VI.2.23]{MR407617} yield
\begin{align}
Q(u,v)&=\langle u,Av\rangle,\quad u\in \dom Q,\quad v\in \dom A,\label{eq:quadratic-form-identity-1}\\
Q(u,v)&=\langle A^{1/2}u,A^{1/2}v\rangle,\quad u,v\in\dom Q=\dom A^{1/2}.\label{eq:quadratic-form-identity-2}
\end{align}
In the chosen coordinate chart, 
\begin{equation}\label{eq:equivalence-fraphnorm-H2}
\dom(A)=H^2(\R^2),\quad\|u\|_{H^2}\lesssim\|Au\|_2+\|u\|_2.
\end{equation}
Indeed, the interior $H^2$ estimate for uniformly elliptic operators
with Lipschitz coefficients
\cite[Theorem~8.8]{MR1814364}, applied on a covering
of $\R^2$ by balls with bounded overlap, gives
\[
\|u\|_{H^2}\lesssim\|Au\|_2+\|u\|_{H^1},
 \qquad u\in\dom A.
\]
Uniform ellipticity and the quadratic form identity \eqref{eq:quadratic-form-identity-1}
bound the last term by
\begin{align}
 \|u\|_{H^1}\lesssim \|Au\|_2+\|u\|_{2}.
\end{align}
Conversely, integration by parts shows that
$H^2(\R^2)\subset\dom A$, proving the domain assertion.

The maps
\[
 (J_Nu)(x_1,x_2)=2^{-1/2}u(x_1,|x_2|),\qquad
 (J_Du)(x_1,x_2)=2^{-1/2}\operatorname{sgn}(x_2)u(x_1,|x_2|)
\]
are unitary from $L^2(\R^2_+,\rho\,dx)$ onto the even and
odd subspaces of $L^2(\R^2,\rho\,dx)$, respectively. Restricting \eqref{eq:doubled-form} to those
subspaces therefore gives the Neumann and Dirichlet
realizations. More explicitly,
for $B\in\{D,N\}$, let $Q_B$ be the closed nonnegative form
\[
\begin{aligned}
 Q_B(u,v)
 &=\int_{\R^2_+}
 \left(g^{11}\overline{\partial_1u}\,\partial_1v
       +\overline{\partial_2u}\,\partial_2v\right)\rho\,dx,\\
 \dom Q_D&=H^1_0(\R^2_+),
 \qquad \dom Q_N=H^1(\R^2_+).
\end{aligned}
\]
Its associated operator $A_B$ is the Dirichlet or Neumann
realization of the half-plane Laplace--Beltrami operator.
Write $H^1_{\mathrm{even}}$ and $H^1_{\mathrm{odd}}$ for
the even and odd subspaces of $H^1(\R^2)$. Since the doubled metric is diagonal and its coefficients and
volume density are even in $x_2$, we have
\[
 \dom Q_N=J_N^{-1}\bigl(H^1_{\mathrm{even}}\bigr),
 \qquad
 \dom Q_D=J_D^{-1}\bigl(H^1_{\mathrm{odd}}\bigr),
\]
and
\[
 Q(J_Bu,J_Bv)=Q_B(u,v),
 \qquad u,v\in\dom Q_B.
\]
Thus $A_B$ is unitarily equivalent to the restriction of $A$
to the corresponding parity subspace. In particular,
\begin{equation}\label{eq:boundary-resolvent-intertwining}
 (A-z)^{-1}J_B=J_B(A_B-z)^{-1},
 \qquad B\in\{D,N\},\quad z\in\C\setminus[0,\infty).
\end{equation}

\subsection{Localization of the global resolvent}
We now localize the global resolvent.
Let $A_B=-\Delta_g$ on the compact manifold with
boundary condition $B\in \{D,N\}$, and set $z=(\lambda\pm\I)^2$.
The spectral theorem and the analogue of the quadratic form identity \eqref{eq:quadratic-form-identity-1} give
\begin{equation}\label{eq:global-resolvent-energy}
 \|(A_B-z)^{-1}\|_{L^2\to L^2}\lesssim\lambda^{-1},
 \qquad \|(A_B-z)^{-1}\|_{L^2\to H^1}\lesssim 1.
\end{equation}
We omit the details and refer to Section~\ref{sec:elliptic-region} for the corresponding
argument for the smoothed operator.

Choose a smooth coordinate cutoff $\chi$ whose even extension across
the boundary is constant in the normal variable
near the boundary. In particular, its normal derivative is zero there, so the cutoff preserves the form and operator domains.
Identifying functions supported in the chart with their zero extensions
to the half-plane, we obtain from \eqref{eq:boundary-resolvent-intertwining}
and the product rule
\begin{equation}\label{eq:boundary-local-resolvent}
 \chi (A_B-z)^{-1}=J_{B}^{-1}(A-z)^{-1}
             J_{B}\bigl(\chi+[A_B,\chi](A_B-z)^{-1}\bigr).
\end{equation}
Since $[A_B,\chi]$ is first order,
\eqref{eq:global-resolvent-energy} implies that the term in parentheses is a bounded operator, with uniform bounds in $\lambda$. 
Interior charts are treated by the same identity without the map $J_{B}$. In this case, one can choose normal coordinates to a smooth interior curve, and all coefficients are smooth.

Consequently, to prove \eqref{ineq:resolvent on M}, it suffices to establish, for each doubled or smooth
extension and each measurable $E\subset \R^2$ supported in a small ball,
\begin{equation}\label{ineq:resolvent for Lipschitz metric}
 \|\mathbf1_E(A-(\lambda\pm\I)^2)^{-1}\|_{\mathfrak S^{4,\infty}}
       \lesssim\lambda^{-3/4}|E|^{3/8}.
\end{equation}
Indeed, we use a finite partition of unity on \(M\) and apply \eqref{eq:boundary-local-resolvent} on each chart, together with the ideal property and unitary invariance of the weak Schatten norm. In a boundary chart, we apply \eqref{ineq:resolvent for Lipschitz metric} to the even reflection of the coordinate image of \(E\) in that chart, whose coordinate measure is twice that of the original set. The Riemannian and coordinate measures are uniformly comparable.

\subsection{Paradifferential smoothing}\label{ss:paradifferential-smoothing}
In a boundary normal chart where $g^{22}=1$, $g^{12}=0$,
we smooth $g^{11}$ by setting
\[
g^{11}_\lambda=\phi(D/(c\lambda))g^{11},
\]
where $\phi\in C_c^\infty$ is real and even, and equals one near zero. Here, \( c>0 \) is a suitably small constant, to be chosen later. Since \( g\) is Lipschitz,
\begin{align}\label{eq:g-g_lambda}
  \|g^{11}-g^{11}_\lambda\|_{L^\infty(\R^2)}\lesssim c_0(c\lambda)^{-1},\quad \|\nabla(g-g_\lambda)\|_{L^\infty}\lesssim c_0,
  \qquad
\|g_\lambda\|_{W^{1,\infty}}\lesssim 1.
\end{align}
where $c_0$ is the small constant in \eqref{eq: def. c_0}.

   We henceforth regard both operators $\Delta_{g}$, $\Delta_{\g_{\lambda}}$ as closed
operators on the common space $L^2(\mathbb R^2,dx)$, with domain
$H^2(\mathbb R^2)$. More precisely, for
$h\in\{g,g_\lambda\}$, write
\[
  \rd V_h=\rho_h\,\rd x,
  \qquad \rho_h=(h^{11})^{-1/2}.
\]
By uniform ellipticity,
\begin{equation}\label{eq:comparison_of_measures}
  C^{-1}\leq \rho_h(x)\leq C.
\end{equation}
with $C$ independent of $\lambda$. Thus the identity map
\[
  I_h:L^2(\R^2,\rd x)\to L^2(\R^2,\rd V_h),
  \qquad I_hu=u,
\]
is bounded and invertible, uniformly in $\lambda$. On $L^2(\R^2,\rd x)$
we define
\begin{align}\label{def-A_h}
  A_h:=I_h^{-1}(-\Delta_h)I_h,
  \qquad \dom(A_h)=H^2(\mathbb R^2).
\end{align}
Although $A_h$ need not be self-adjoint on $L^2(\R^2,\rd x)$, its
resolvent satisfies
\[
  (A_h-z)^{-1}
  =I_h^{-1}(-\Delta_h-z)^{-1}I_h.
\]
Consequently, operator norms and weak Schatten norms of these
resolvents, including their localizations by $\mathbf1_E$, are
equivalent in the two realizations, with constants independent
of $\lambda$. Here we use the ideal property and the fact that
$I_h$ commutes with multiplication by $\mathbf1_E$.

On the common domain $H^2(\mathbb R^2)$, 
\[
  A_{g}-A_{g_\lambda}
  =
  \sum_{i,j}d_\lambda^{ij}\partial_i\partial_j
  +\sum_j b_\lambda^j\partial_j,
\]
where
\[
  \|d_\lambda^{ij}\|_{L^\infty}
  \lesssim \frac{c_0}{c\lambda},
  \qquad
  \|b_\lambda^j\|_{L^\infty}\lesssim c_0.
\]
Here the second estimate includes the first-order terms arising from the
Riemannian volume densities.

Fix a sign $\pm$ and let
\begin{align}\label{def:R-lambda}
R:=(A_{g}-(\lambda\pm \I)^2)^{-1},\quad R_{\lambda}:=(A_{g_\lambda}-(\lambda\pm \I)^2)^{-1},\quad D_{\lambda}:=A_{g_\lambda}-A_{g}.
\end{align}
The analogue of the $H^2$ estimate \eqref{eq:equivalence-fraphnorm-H2} holds for $\Delta_{g_{\lambda}}$
with a constant independent of~\(\lambda\).
Applying the spectral theorem in $L^2(\R^2,dV_{g_\lambda})$ and
then transferring the bounds to $L^2(\R^2,\rd x)$ as above, uniform
ellipticity and the preceding $H^2$ estimate give
\[
  \|R_\lambda\|\lesssim\lambda^{-1},
  \qquad
  \|\nabla R_\lambda\|\lesssim1,
  \qquad
  \|\nabla^2R_\lambda\|\lesssim\lambda.
\]
It follows that
\begin{align}\label{eq:form perturbation bound smoothing}
  \|D_\lambda R_\lambda\|
  &\lesssim
  \frac{c_0}{c\lambda}\|\nabla^2R_\lambda\|
  +c_0\|\nabla R_\lambda\|
  \lesssim \frac{c_0}{c}.
\end{align}
We first fix \(c>0\) and then choose the coordinate patch so small that (possibly after fixed rescaling)
\(c_0/c\) makes the norm in
\eqref{eq:form perturbation bound smoothing} smaller than \(1/2\).
By a Neumann series argument, we then have
\begin{align}\label{eq:smoothing-resolvent-identity}
R=R_{\lambda}(\mathbf{1}-D_{\lambda}R_{\lambda})^{-1},\qquad \|(\mathbf{1}-D_{\lambda}R_{\lambda})^{-1}\|\leq 2.
\end{align}
Therefore, it suffices to prove 
\begin{align}\label{ineq:resolvent for smoothed Lipschitz metric}
  \normSch{
    \mathbf{1}_{E}
    R_{\lambda}
  }{4,\infty}{(L^2(\mathbb R^2))}
  \lesssim \lambda^{-\frac{3}{4}}|E|^{\frac{3}{8}}
\end{align}
for all measurable subsets \( E \) of \( B_1(0)\subset \mathbb R^2 \).

\subsection{Microlocal partition of unity}\label{ss:microlocal-partition-of-unity}
We use a finite microlocal partition, uniform in $\lambda$. 
In the following, for $r\in[0,1]$, we write $p(x,\xi;\lambda)\in S^m_{\lambda;r}$ if, for all multi-indices $\alpha,\beta$, there exist constants $C_{\alpha,\beta}$ such that
\begin{align}\label{eq:def-S^m_lambda;1}
|\partial_{x}^{\alpha}\partial_{\xi}^{\beta}p(x,\xi;\lambda)|\leq C_{\alpha,\beta}\,\lambda^{r|\alpha|}(\lambda+|\xi|)^{m-|\beta|},
\end{align}
and $p(x,\xi;\lambda)\in C^1S^m_{\lambda;r}$ if
\begin{align} |\partial_{x}^{\alpha}\partial_{\xi}^{\beta}p(x,\xi;\lambda)|&\leq C_{\alpha,\beta}\,\lambda^{r(|\alpha|-1)_+}(\lambda+|\xi|)^{m-|\beta|},
 \end{align}
 where $s_+=\max(s,0)$. Replacing $\lambda+|\xi|$ by $\lambda$
in these bounds gives the fixed-frequency classes
\[
 \lambda^mS_{\lambda,\lambda^r},\qquad
 \lambda^mC^1S_{\lambda,\lambda^r}.
\]
See Appendix~\ref{sec:Pseudodifferential-calculus} for the calculus used here.

The parameter-dependent principal symbol of $p\in C^1S^2_{\lambda;1}$ is the equivalence class
$C^1S^2_{\lambda;1}\big/S^1_{\lambda;1}$. Since \(S^1_{\lambda;1}\subset C^1S^2_{\lambda;1}\) this is well-defined; for \(-\Delta_{g_\lambda}-\lambda^2\), it is represented by
\begin{equation}\label{eq:p-principal-symbol}
 p(x,\xi;\lambda):=g_\lambda^{11}(x)\xi_1^2+\xi_2^2-\lambda^2
       \in C^1S^2_{\lambda;1}.
\end{equation}
Lemma \ref{lem:composition and adjoint} yields
\[
 (-\Delta_{g_\lambda}-\lambda^2)-p(x,D;\lambda)\in OPS^1_{\lambda;1}.
\]
Since $g_\lambda^{11}$ is uniformly close to $1$, the characteristic
set $\{p=0\}$ is in a fixed narrow annulus $|\xi|\asymp\lambda$, and
$|\partial_\xi p|\gtrsim\lambda$ there.
Choose a real smooth partition of unity, independent of the base variable,
\begin{align}\label{def-partition-ell-char}
 1=\chi_{\rm ell}(\xi/\lambda)+\sum_{\nu=1}^2\sum_{\sigma\in\{-1,1\}}\chi_{\nu,\sigma}(\xi/\lambda),
\end{align}
with four charts intersecting the characteristic set and the remaining chart contained in the elliptic set where
\begin{equation}\label{eq:p-elliptic}
 |p(x,\xi;\lambda)|\gtrsim(\lambda+|\xi|)^2.
\end{equation}
The four characteristic charts in \eqref{def-partition-ell-char}
lie in the tangential cones $\sigma\xi_1\asymp\lambda$ for $\nu=1$
and the transverse cones $\sigma\xi_2\asymp\lambda$ for $\nu=2$.
We choose the cutoffs so that
$\chi_{\nu,-}(\xi/\lambda)=\chi_{\nu,+}(-\xi/\lambda)$, and write
\[
 \chi_{\rm tan}:=\chi_{1,+},\qquad
 \chi_{\rm tra}:=\chi_{2,+}.
\]
Complex conjugation $\mathcal C u=\overline u$ commutes with
$A_{g_\lambda}$ and reverses the Fourier variables. In particular,
\[
 \mathcal C(A_{g_\lambda}-(\lambda+\I)^2)^{-1}\mathcal C
 =(A_{g_\lambda}-(\lambda-\I)^2)^{-1},\qquad
 \mathcal C\chi_{\nu,+}(D/\lambda)\mathcal C
 =\chi_{\nu,-}(D/\lambda).
\]
Conjugation preserves singular values and commutes with $\mathbf1_E$.
It therefore suffices to prove the positive-cone estimates for each
of the two spectral signs. We are reduced to the three bounds
\begin{equation}\label{eq:three-local-resolvent-targets}
 \|\mathbf1_E\chi_j(D/\lambda)R_\lambda\|_{\mathfrak S^{4,\infty}(L^2(\R^2))}
 \lesssim\lambda^{-3/4}|E|^{3/8},
 \qquad j\in\{{\rm ell},{\rm tra},{\rm tan}\},
\end{equation}
for measurable $E\subset B_1(0)$, with $R_\lambda$ as in
\eqref{def:R-lambda}.

\subsection{Factorization}
The four characteristic
pieces have fixed enlarged supports on which either $\xi_1$ or
$\xi_2$ has a fixed sign and magnitude comparable to $\lambda$.
By taking $c_0$ small
enough, each piece admits
the real factorization
\begin{equation}\label{eq:factorization-of-p}
 p(x,\xi;\lambda)=e(x,\xi;\lambda)
             (\xi_{\nu}-a(x,\xi_{\nu}';\lambda)),\qquad |e|\gtrsim\lambda
\end{equation}
on the enlarged support of the cutoff.
Here $\xi_{\nu}'$ denotes the covariable with its $\nu$-th component
removed.

The locally defined functions $a,e$ may be extended as follows.
Fix
\[
  \frac{1}{\sqrt2}<r_0<r_1<1,
\]
and take $c_0$ sufficiently small so that
$r_1^2\sup_{x\in\R^2,\lambda\geq1}g_\lambda^{11}(x)<1$.
Choose real, even functions
$\psi_1,\psi_2\in C_c^\infty((-r_1,r_1))$ with
$0\leq\psi_\nu\leq1$ and $\psi_\nu=1$ on $[-r_0,r_0]$.
For $\sigma\in\{-1,1\}$, we set
\begin{equation}\label{eq:root-formulas}
\begin{split}
a_{1,\sigma}
&:=\sigma\lambda\Big[
 \psi_1(\xi_2/\lambda)(g_\lambda^{11})^{-1/2}
 \sqrt{1-(\xi_2/\lambda)^2}
 +1-\psi_1(\xi_2/\lambda)\Big],\\
a_{2,\sigma}
&:=\sigma\lambda\Big[
 \psi_2(\xi_1/\lambda)
 \sqrt{1-g_\lambda^{11}(x)(\xi_1/\lambda)^2}
 +1-\psi_2(\xi_1/\lambda)\Big].
 \end{split}
\end{equation}
The product of a cutoff and a square root is extended by zero outside the
regions where the square root is defined.
Each $a_{\nu,\sigma}$ is real and satisfies
$c\lambda\leq\sigma a_{\nu,\sigma}\leq C\lambda$
on the entire phase space.
We regard $a_{\nu,\sigma}$ as a symbol in
$(x_\nu',\xi_\nu')$, with $x_\nu$ as a parameter.
Uniformly in $x_\nu$, it belongs to
$\lambda C^1S^0_{\lambda;1}$ in these variables.

By taking $c_0$ sufficiently small and the annulus sufficiently narrow,
we may choose enlarged cutoffs $\widetilde\chi_{\nu,\sigma}$,
equal to one near $\supp\chi_{\nu,\sigma}$, with supports contained in
\[
  |\xi_\nu'|<r_0\lambda,
  \qquad \sigma\xi_\nu\gtrsim\lambda.
\]
On these supports the extensions agree with the corresponding roots
of $p$.

Choose smooth cutoffs
$0\leq\kappa_{\nu,\sigma}(\xi/\lambda)\leq1$ with compact support
in $\xi/\lambda$, equal to one on a neighborhood
of $\supp\widetilde\chi_{\nu,\sigma}$.
Their supports are contained in slightly larger cones where
$\sigma\xi_\nu\gtrsim\lambda$.
We define
\begin{align}\label{def-e1sigma}
e_{1,\sigma}
&:=\sigma\lambda+
 \kappa_{1,\sigma}(\xi/\lambda)
 \Big[g_\lambda^{11}(\xi_1+a_{1,\sigma})-\sigma\lambda\Big],\\
e_{2,\sigma}
&:=\sigma\lambda+
 \kappa_{2,\sigma}(\xi/\lambda)
 \Big[\xi_2+a_{2,\sigma}-\sigma\lambda\Big].
\end{align}
Then $c\lambda\leq\sigma e_{\nu,\sigma}\leq C\lambda$
everywhere, and
$e_{\nu,\sigma}\in\lambda C^1S^0_{\lambda;1}$
as a symbol in all variables.
On a neighborhood of $\supp\widetilde\chi_{\nu,\sigma}$,
we retain the factorization \eqref{eq:factorization-of-p}.

The cutoffs $\chi_{\rm ell}$, $\chi_{\nu,\sigma}$ and
$\widetilde\chi_{\nu,\sigma}$ can be chosen independent of $x$,
with fixed compact support in $\xi/\lambda$ for the characteristic
cutoffs; all these cutoffs belong to $S^0_{\lambda;0}$.
We make this choice throughout, and choose the enlarged cutoffs in
reflected pairs as well. Set
$\widetilde\chi_{\rm tan}=\widetilde\chi_{1,+}$ and
$\widetilde\chi_{\rm tra}=\widetilde\chi_{2,+}$.

\section{Elliptic region}\label{sec:elliptic-region}
We first deal with the elliptic estimate corresponding to $\chi_{\rm ell}$ in \eqref{eq:three-local-resolvent-targets}. We prove a slightly more general version than needed, where the cutoff may also depend on $x$.

\begin{proposition}
Let $A_{g_{\lambda}}, R_{\lambda}$ be given by \eqref{def-A_h}-\eqref{def:R-lambda}, $p$ by \eqref{eq:p-principal-symbol} , let $\chi_{\rm ell}\in S^0_{\lambda;0}$, and assume that \eqref{eq:p-elliptic} holds on $\supp\chi_{\rm ell}$. Then
\begin{align}\label{eq:estimate-elliptic-part}
\|\mathbf{1}_E\chi_{\rm ell}(x,D;\lambda)R_\lambda
  \|_{\mathfrak S^{4,\infty}(L^2(\R^2))}
\lesssim
\lambda^{-1}|E|^{1/2}
\lesssim
\lambda^{-3/4}|E|^{3/8}
\end{align}    
for all $E\subset B_1(0)$.
\end{proposition}

\begin{proof}
Set
\[
b_{\rm ell}(x,\xi;\lambda):=\frac{\chi_{\rm ell}(x,\xi;\lambda)}{p(x,\xi;\lambda)\mp 2\I\lambda+1}\in S^{-2}_{\lambda;1}.
\]
By Lemma \ref{lem:composition and adjoint} (ii) with $m_1=-2$, $m_2=2$ and $s=1$,
\begin{align}\label{eq:left_elliptic_parametrix}
b_{\rm ell}(x,D;\lambda)(-\Delta_{g_\lambda}-(\lambda\pm \I)^2)=\chi_{\rm ell}(x,D;\lambda)+E_{\rm ell},\qquad \|E_{\rm ell}\|_{H_{\lambda}^1\to H_{\lambda}^2}\lesssim 1,
\end{align}
where $H^{s}_{\lambda}:=J_{\lambda}^{-s}L^2(\R^2)$ and $J_{\lambda}:=(\lambda^2-\Delta)^{1/2}$. The error bound can thus be written as 
\[
\|J_\lambda^2E_{\rm ell}J_\lambda^{-1}\|_{2\to2}\lesssim1.
\]
Uniform ellipticity and the quadratic form identity \eqref{eq:quadratic-form-identity-1} imply
\[
\|J_\lambda u\|_{L^2(\R^2,\rd x)}
\asymp
\|(\lambda^2-\Delta_{\g_{\lambda}})^{1/2}u\|_{L^2(dV_{g_\lambda})},
\]
uniformly in \(\lambda\). The spectral theorem and the comparison of $L^2$ measures \eqref{eq:comparison_of_measures} yields
\begin{align}
\|J_\lambda R_\lambda\|_{L^2(\R^2,\rd x)\to L^2(\R^2,\rd x)}
&\lesssim
\sup_{t\ge0}
\frac{(\lambda^2+t)^{1/2}}
{|t-(\lambda\pm\I)^2|}\\
&=
\sup_{t\ge0}
\frac{(\lambda^2+t)^{1/2}}
{\big((t-\lambda^2+1)^2+4\lambda^2\big)^{1/2}}
\lesssim1.
\end{align}
Composing \eqref{eq:left_elliptic_parametrix} with $R_{\lambda}$ from the right gives
\[
\chi_{\rm ell}(x,D;\lambda)R_{\lambda}=b_{\rm ell}(x,D;\lambda)-E_{\rm ell}R_{\lambda}.
\]
For the principal term, Proposition \ref{prop:Hilbert-Schmidt norm} and \eqref{eq:p-elliptic} yield
\[
\|\mathbf{1}_E b_{\rm ell}(x,D;\lambda)\|_{\mathfrak{S}^2(L^2(\R^2))}^2\lesssim \int_{E\times\R^2}(\lambda+|\xi|)^{-4}\rd x\rd\xi\lesssim \lambda^{-2}|E|.
\]
For the remainder, we use the factorization
\[
\mathbf{1}_E E_{\rm ell}R_\lambda
=
\bigl(\mathbf{1}_E J_\lambda^{-2}\bigr)
\bigl(J_\lambda^2E_{\rm ell}J_\lambda^{-1}\bigr)
\bigl(J_\lambda R_\lambda\bigr).
\]
The ideal property and the preceding operator bounds imply
\[
\|\mathbf{1}_E E_{\rm ell}R_\lambda\|_{\mathfrak S^2}
\lesssim
\|\mathbf{1}_E J_\lambda^{-2}\|_{\mathfrak S^2}.
\]
Using Proposition \ref{prop:Hilbert-Schmidt norm} once more,
\begin{align}
\|\mathbf{1}_E J_\lambda^{-2}\|_{\mathfrak S^2}^2
&\lesssim
|E|
\int_{\R^2}(\lambda^2+|\xi|^2)^{-2}\,\rd\xi\lesssim\lambda^{-2}|E|.
\end{align}
Combining these estimates, we obtain
\begin{equation}\label{eq:elliptic-resolvent-hs}
\|\mathbf{1}_E\chi_{\rm ell}(x,D;\lambda)R_\lambda
  \|_{\mathfrak S^2(L^2(\R^2))}
\lesssim \lambda^{-1}|E|^{1/2}.
\end{equation}
Finally, since $\mathfrak S^2\hookrightarrow\mathfrak S^{4,\infty}$,
$\lambda\geq1$, and $E\subset B_1(0)$, the required estimate \eqref{eq:estimate-elliptic-part} follows.
\end{proof}

\section{Characteristic region}
\label{s:characteristic}

We fix $\Gamma\in\{\chi_{\rm tra},\chi_{\rm tan}\}$ and let
$\widetilde\Gamma$ be its enlarged cutoff, defined in the preceding
factorization. Both belong to $S^0_{\lambda;0}$ and have compact
support in $\xi/\lambda$.
Take $t=x_1$, $x=x_2$ in the tangential case and $t=x_2$, $x=x_1$
in the transverse case, with dual variables $(\tau,\xi)$.
Writing $\nu=1$ or $2$, respectively, we have
\[
 p=e(\tau-a),\qquad e=e_{\nu,+},\qquad a=a_{\nu,+},\qquad e\gtrsim\lambda
\]
on a neighborhood of $\supp\widetilde\Gamma$.
Here $a$ and $e$ are the positive root \eqref{eq:root-formulas}
and the elliptic factor \eqref{def-e1sigma}.
Their fixed-frequency bounds hold jointly in all variables:
$a\in\lambda C^1S_{\lambda,\lambda}$ and
$e\in\lambda C^1S^0_{\lambda;1}$.

By the partition \eqref{def-partition-ell-char} and the elliptic
estimate \eqref{eq:estimate-elliptic-part}, it remains to prove
\begin{equation}\label{eq:characteristic-second-order-target}
 \|\mathbf1_E\Gamma^wR_\lambda\|_{\mathfrak S^{4,\infty}(L^2(\R^2))}
 \lesssim\lambda^{-3/4}|E|^{3/8}
\end{equation}
for these two choices of $\Gamma$ and all measurable $E\subset B_1(0)$;
compare \eqref{ineq:resolvent for smoothed Lipschitz metric}.

\subsection{Operator dynamics}
We first construct the self-adjoint first-order operator
\eqref{def-L} and its resolvent in an abstract setting. In
Subsection~\ref{ss:resolvent-factorization} we will take $h=-a$,
so that $L=D_t-a^w$.

\label{ss:operator-dyn}
Let $I$ be a compact interval and let $h(t,x,\xi)$ be real-valued
and smooth in $(x,\xi)$. Suppose that
\[
 t\mapsto\partial_x^k\partial_\xi^j h(t,\cdot,\cdot)
 \quad\text{is continuous from }I\text{ to }L^\infty(\R^2)
\]
for all $k,j\geq0$. We set
\[
 \mathfrak h:=L^2(\R_x),\qquad H(t):=h^w(t,x,D_x).
\]

\begin{proposition}\label{prop.existence-propagator}
The operators $H(t)$, $t\in I$, are bounded and self-adjoint on
$\mathfrak h$. The family has a unique unitary propagator $U(t,s)$,
$t,s\in I$, satisfying
\[
 U(r,s)U(s,t)=U(r,t),\qquad U(t,t)=I_{\mathfrak h},\qquad
 \I\partial_tU(t,s)u=H(t)U(t,s)u,
\]
for every $u\in\mathfrak h$. Moreover, $U(t,s)$ is jointly strongly
continuous in $t,s$.
\end{proposition}

\begin{proof}
The symbol bounds and Proposition~\ref{prop: boundedness of order zero symbols},
with $\lambda=1$, give
\[
 M_I:=\sup_{t\in I}\|H(t)\|_{\mathcal B(\mathfrak h)}<\infty.
\]
Applying the same theorem to $h(t)-h(s)$ shows that
$t\mapsto H(t)$ is norm continuous. Since $h$ is real-valued,
$H(t)$ is symmetric and bounded, hence self-adjoint.
The existence and properties of the unitary propagator follow from
\cite[Theorem X.69]{MR493420}. Explicitly, $U(t,s)$ is constructed using
the Dyson series
\[
 U(t,s)=I_{\mathfrak h}+\sum_{n=1}^{\infty}(-\I)^n
 \int_s^t\int_s^{t_1}\cdots\int_s^{t_{n-1}}
 H(t_1)\cdots H(t_n)\,\rd t_n\cdots\rd t_1.
\]
The series converges in operator norm since the norm of the $n$-th
term is bounded by
\[
 \frac{(M_I|t-s|)^n}{n!}.\qedhere
\]
\end{proof}

\begin{lemma}[Schwartz continuity of the propagator]
\label{lem:schwartz-continuity}
The propagator in
Proposition~\ref{prop.existence-propagator} satisfies
\[
 U(\cdot,s)f\in C(I;\mathcal S(\R)),
 \qquad s\in I,\quad f\in\mathcal S(\R).
\]
More precisely, for every $N\geq0$ there is $C_N$ such that
\[
 \sum_{m+n\leq N}\|x^mD_x^nU(t,s)f\|_2^2
 \leq e^{C_N|t-s|}
       \sum_{m+n\leq N}\|x^mD_x^nf\|_2^2,
 \qquad s,t\in I.
\]
The constants depend only on finitely many of the symbol bounds
on $I$.
\end{lemma}

\begin{proof}
Let $X_N$ be the completion of $\mathcal S(\R)$ for the norm
\[
 \|f\|_{X_N}^2
 :=\sum_{m+n\leq N}\|x^mD_x^nf\|_2^2.
\]
The commutator identities
\[
 [x,H(t)]=\I(\partial_\xi h(t))^w,\qquad
 [D_x,H(t)]=-\I(\partial_x h(t))^w
\]
allow us to move each factor $x$ and $D_x$ past $H(t)$.
The resulting coefficients are Weyl quantizations of derivatives
of $h$ and are bounded on $L^2$. Thus
\[
 \|H(t)f\|_{X_N}\leq M_N\|f\|_{X_N},
 \qquad f\in\mathcal S(\R),
\]
uniformly in $t\in I$.
The same argument applied to $h(t)-h(s)$ shows that
$t\mapsto H(t)$ is norm continuous in $\mathcal B(X_N)$.

For $s<t$, submultiplicativity of the operator norm gives
\[
 \left\|
 \int_s^t\int_s^{t_1}\cdots\int_s^{t_{n-1}}
 H(t_1)\cdots H(t_n)\,\rd t_n\cdots\rd t_1
 \right\|_{\mathcal B(X_N)}
 \leq \frac{M_N^n(t-s)^n}{n!},
\]
since the integration simplex has volume $(t-s)^n/n!$.
The same estimate holds for $t<s$, with $t-s$ replaced by $|t-s|$.
Thus the Dyson series converges absolutely in $\mathcal B(X_N)$,
uniformly for $s,t\in I$. Termwise differentiation shows that its
sum solves the evolution equation on $X_N$, and its operator norm
is bounded by
\[
 \sum_{n=0}^{\infty}\frac{M_N^n|t-s|^n}{n!}
 =e^{M_N|t-s|}.
\]
By uniqueness on $L^2$, this evolution agrees
with $U(t,s)$. In particular,
\[
 U(\cdot,s)f\in C(I;X_N),\qquad f\in X_N.
\]
Since $\mathcal S(\R)=\bigcap_{N\geq0}X_N$, with its usual
topology, the asserted Schwartz continuity follows.
The norm estimate follows with $C_N=2M_N$.
\end{proof}

We now assume that $h$ is defined for all
$t\in\R$, satisfies the preceding assumptions on every compact interval,
and
\[
 \sup_{t\in\R}\|H(t)\|_{\mathcal B(\mathfrak h)}<\infty.
\]
By uniqueness, the local propagators define a global unitary propagator.

We set, in constant fiber direct integral notation,
\begin{align}\label{def-H-Hc}
 \Hc:=\int_{\R}^{\oplus}\mathfrak h\,\rd t
       =L^2(\R_t;\mathfrak h),\qquad
 H:=\int_{\R}^{\oplus}H(t)\,\rd t\in\mathcal B(\Hc).
\end{align}
The second direct integral notation means that
\[
 (Hu)(t)=H(t)u(t)\quad\mbox{for }u\in L^2(\R_t;\mathfrak h).
\]
Since $h$ is independent of $\tau$, this direct-integral operator
coincides with the Weyl quantization of $h$ in all variables.
We therefore also write $H=h^w$.

Finally, we define
\begin{align}\label{def-L}
 L:=D_t+H,\qquad \dom(L)=H^1(\R_t;\mathfrak h).
\end{align}
Here and in what follows, $D_t=-\I\partial_t$ also denotes its canonical
extension $D_t\otimes I_{\mathfrak h}$ to $\Hc$, with domain
$H^1(\R_t;\mathfrak h)$.

\begin{lemma}
$L$ is self-adjoint. For $z\in\C\setminus\R$, set
$R_L(z):=(L-z)^{-1}\in\mathcal B(\Hc)$. Then
\[
 \|R_L(z)\|\leq|\im z|^{-1}.
\]
If $\im z>0$, its resolvent satisfies
\begin{align}
 (R_L(z)f)(t)
 &=\I\int_{-\infty}^t e^{\I z(t-s)}U(t,s)f(s)\,\rd s,
 \label{eq:R_L}\\
 (R_L(z)^*f)(t)
 &=-\I\int_t^\infty e^{\I\bar z(t-s)}U(t,s)f(s)\,\rd s,
 \label{eq:R_L*}\\
 (R_L(z)R_L(z)^*f)(t)
 &=\frac{1}{2\im z}\int_\R
 e^{-(\im z)|t-s|}e^{\I(\re z)(t-s)}U(t,s)f(s)\,\rd s.
 \label{eq:R_LR_L*}
\end{align}
For $\im z<0$, the resolvent is given by
$R_L(z)=R_L(\bar z)^*$.
\end{lemma}

\begin{proof}
Since $D_t$ is self-adjoint on $H^1(\R_t;\mathfrak h)$ and $H$ is
symmetric and bounded, the Kato--Rellich theorem
\cite[Theorem X.12]{MR493420} implies that $L$ is self-adjoint.
The resolvent bound and the identity $R_L(z)^*=R_L(\bar z)$ follow
from the spectral theorem.

To obtain the integral formulas, set
\[
 \mathcal U:=\int_\R^\oplus U(t,0)\,\rd t.
\]
This is a unitary operator on $\Hc$. Moreover,
\[
 \partial_tU(t,0)=-\I H(t)U(t,0),\qquad
 \partial_tU(0,t)=\I U(0,t)H(t).
\]
Since $\sup_t\|H(t)\|<\infty$, the product rule shows that
$\mathcal U$ and $\mathcal U^*$ preserve $H^1(\R_t;\mathfrak h)$.
For $v\in H^1(\R_t;\mathfrak h)$,
\[
 D_t(\mathcal Uv)=-H\mathcal Uv+\mathcal U D_tv,
\]
so $L\mathcal Uv=\mathcal U D_tv$. Thus
$L=\mathcal U D_t\mathcal U^*$, including equality of domains.
Consequently,
\[
 R_L(z)=\mathcal U(D_t-z)^{-1}\mathcal U^*.
\]
For $\im z>0$, the scalar kernel of $(D_t-z)^{-1}$ is
$\I\mathbf1_{\{s<t\}}e^{\I z(t-s)}$, and that of
$((D_t-\re z)^2+(\im z)^2)^{-1}$ is
\[
 \frac{1}{2\im z}e^{-(\im z)|t-s|}e^{\I(\re z)(t-s)}.
\]
Conjugating these scalar kernels and using
$U(t,0)U(0,s)=U(t,s)$ gives \eqref{eq:R_L} and
\eqref{eq:R_LR_L*}. Taking adjoints gives \eqref{eq:R_L*}.
\end{proof}

In the following, we write
\begin{align}\label{def-R_L}
 R_L:=R_L(\I)=(L-\I)^{-1},\qquad \|R_L\|\leq1.
\end{align}

We have the following elementary energy estimate.

\begin{proposition}[Energy estimate]
Let $L$ be defined by \eqref{def-L} and set $R_L=(L-\I)^{-1}$ as in \eqref{def-R_L}.
For every interval $I\subset\R_t$,
\begin{equation}\label{ineq: energy estimate}
 \|\mathbf1_I R_L\|_{\mathcal B(\Hc)}\lesssim|I|^{1/2}.
\end{equation}
\end{proposition}

\begin{proof}
Unitarity of $U(t,s)$, the triangle inequality, \eqref{eq:R_L} with
$z=\I$, and Cauchy--Schwarz give
\[
 \|(R_Lf)(t)\|_{\mathfrak h}
 \leq\int_{-\infty}^t e^{-(t-s)}\|f(s)\|_{\mathfrak h}\,\rd s
 \leq\frac{1}{\sqrt2}\|f\|_{\Hc}.
\]
Squaring and integrating over $I$ gives
\[
 \|\mathbf1_I R_Lf\|_{\Hc}
 \leq\frac{|I|^{1/2}}{\sqrt2}\|f\|_{\Hc}.\qedhere
\]
\end{proof}

\subsection{Resolvent factorization}\label{ss:resolvent-factorization}
We return to the characteristic setting at the beginning of this
section. Take $h=-a$, so that $H(t)=-a^w(t)$ and $L=D_t-a^w$.
The fixed-frequency bounds for $a$ give
$\sup_t\|H(t)\|\lesssim\lambda$, so the preceding construction applies.

\begin{proposition}[Reduction to a first-order resolvent]
\label{prop:characteristic-resolvent-reduction}
Let $\Gamma$ be either $\chi_{\rm tra}$ or $\chi_{\rm tan}$, let
$\widetilde\Gamma$ be its enlarged cutoff, and let $a$ be the
corresponding positive root. On $\Hc=L^2(\R_t\times\R_x)$, set
$L=D_t-a^w$ with domain $H^1(\R_t;L^2(\R_x))$ and
$R_L=(L-\I)^{-1}$. Let
$R_\lambda=(A_{g_\lambda}-(\lambda\pm\I)^2)^{-1}$ as in
\eqref{def:R-lambda}. If
\begin{equation}\label{ineq: resolvent-first order-main}
 \|\mathbf1_E\widetilde\Gamma^wR_L\|_{\mathfrak S^{4,\infty}(\Hc)}
 \lesssim\lambda^{1/4}|E|^{3/8}
\end{equation}
for measurable sets $E$ in a sufficiently small fixed ball, then
\eqref{eq:characteristic-second-order-target} holds for the same
sets and either spectral sign. All constants are uniform in $\lambda$.
\end{proposition}

\begin{proof}
For a fixed spectral sign, abbreviate
$P_\lambda=A_{g_\lambda}-(\lambda\pm\I)^2$, on $H^2(\R^2)$,
and set $b=\Gamma/e$.
On $H^2(\R^2)$ we have
\begin{equation}\label{eq:characteristic-factorization}
 (L-\I)\Gamma^w=b^wP_\lambda+E_0,
 \qquad \|E_0\|\lesssim1.
\end{equation}

Since $a\in\lambda C^1S_{\lambda,\lambda}$ in all variables
$(t,x,\tau,\xi)$ and
$\Gamma\in C^1S_{\lambda,\lambda}$,
Lemma~\ref{lem:composition and adjoint} (iv), with $m_1=1$ and $m_2=0$, gives
\[
 \|a^w\Gamma^w-(a\Gamma)^w\|\lesssim1.
\]
Moreover, $b\in C^1S^{-1}_{\lambda;1}$ and
$p\in C^1S^2_{\lambda;1}$, so parts (i), (ii) of the same lemma give
\[
 \|b^wp^w-(bp)^w\|\lesssim1.
\]
Since $\Gamma$ is independent of $(t,x)$,
$D_t\Gamma^w=(\tau\Gamma)^w$. Together with
$(\tau-a)\Gamma=bp$, the two remainder estimates imply
\[
\begin{aligned}
 L\Gamma^w-b^wp^w
 &=-\big(a^w\Gamma^w-(a\Gamma)^w\big)\\
 &\quad-\big(b^wp^w-(bp)^w\big).
\end{aligned}
\]
Thus the difference, initially defined on $H^2$, extends to a
uniformly bounded operator on $\Hc$.
The remaining terms $-\I\Gamma^w$ and $b^w(P_\lambda-p^w)$ are
bounded as well. Indeed,
\[
 P_\lambda-p^w=Q_\lambda+c_\lambda I,
 \qquad Q_\lambda\in OPS^1_{\lambda;1},
 \qquad |c_\lambda|\lesssim\lambda,
\]
and Corollary~\ref{cor:Sobolev-boundedness} gives
$\|b^w Q_\lambda\|\lesssim1$ by composing the bounds
$L^2\to H^{-1}_\lambda$ and $H^{-1}_\lambda\to L^2$,
while $|c_\lambda|\|b^w\|\lesssim1$.
This proves \eqref{eq:characteristic-factorization}.

Composing \eqref{eq:characteristic-factorization} with $R_\lambda$
gives
\[ \Gamma^wR_\lambda=R_L F_\lambda,
 \qquad F_\lambda=b^w+E_0R_\lambda,
 \qquad \|F_\lambda\|\lesssim\lambda^{-1}
\]
as an identity on $L^2$, since $R_\lambda:L^2\to H^2$ and $\Gamma^w R_\lambda(L^2) \subset \dom(L)$. Multiplication by the enlarged cutoff $\widetilde\Gamma^w$
now yields the identity
\begin{equation}\label{eq:characteristic-resolvent-identity}
 \Gamma^wR_\lambda
 =\widetilde\Gamma^w R_L F_\lambda
      +(I-\widetilde\Gamma^w)\Gamma^wR_\lambda.
\end{equation}
Our cutoffs depend only on frequency and
$\widetilde\Gamma=1$ on $\supp\Gamma$, so
$(I-\widetilde\Gamma^w)\Gamma^w=0$ exactly. Multiplication by
$\mathbf1_E$ in \eqref{eq:characteristic-resolvent-identity}, the ideal
property and $\|F_\lambda\|\lesssim\lambda^{-1}$ now prove the
asserted implication.
\end{proof}

The first-order estimate \eqref{ineq: resolvent-first order-main}
will be proved in Sections~\ref{ss:transverse} and~\ref{s:tangential}.

\section{Wave packet propagation}
\label{s:wave-packet-propagation}
\subsection{Unit scale estimates}

In this section $Z=(x,\xi)\in\R^2$ denotes the phase space variable.
Fix $\psi_0\in\mathcal S(\R)$ with
$\|\psi_0\|_2^2=(2\pi)^{-1}$, and set
\[
 \psi_Z(y)=e^{\I\xi(y-x)}\psi_0(y-x),\qquad
 Tf(Z)=\langle\psi_Z,f\rangle.
\]
Plancherel gives
\begin{equation}\label{eq:mmt-frame}
\|Tf\|_{L^2(\R^2)}=\|f\|_{L^2(\R)},\qquad T^*T=I_{L^2(\R)}.
\end{equation}
The operator \(T:L^2(\mathbb R)\to L^2(\mathbb R^2)\) is known under various names: wave-packet transform, coherent-state transform or short-time Fourier transform, with conventions differing by normalization and phase factors. For a Gaussian window \(\psi_0\), it is also called the Gabor transform or a phase-space FBI transform.

Let \(h(t,Z)\) be real and smooth in \(Z\), with all \(Z\)-derivatives continuous on \(I\times\mathbb R^2\), where \(I\) is a compact time interval. Assume that
\begin{align}\label{eq:qualitative-derivative-bounds}
\sup_{(t,Z)\in I\times\mathbb R^2}|\partial_Z^\alpha h(t,Z)|<\infty,
\qquad |\alpha|\geq2.
\end{align}
If $h$ depends on additional parameters, these qualitative bounds need not be uniform in the parameters.

Suppose further that the
unitary propagator $U(t,s)$ of $h^w(t)$ exists and
that
\begin{equation}\label{eq:propagator-preserves-S-continuously}
 U(\cdot,s)f\in C(I;\mathcal S(\R)),\quad \mbox{for every }s\in I \mbox{ and }f\in\mathcal S(\R),
\end{equation}
where $\mathcal S(\R)$ carries its usual Schwartz topology.
A direct calculation shows that the kernel of $TU(t,s)T^*$ is given by
\begin{align}
(TU(t,s)T^*)(Z,W)=\langle\psi_Z,U(t,s)\psi_W\rangle.
\end{align}

Write $\chi(t,s)$ for the Hamilton flow of $h$. It solves
 \[
\frac{d}{dt}\chi(t,s)Z
=J_0\nabla_Zh\bigl(t,\chi(t,s)Z\bigr),
\qquad \chi(s,s)Z=Z,  \qquad J_0:=\begin{pmatrix}0&1\\-1&0\end{pmatrix}
\]
and preserves phase space volume, since $\operatorname{tr}(J_0h'')=0$. It
is defined globally on $I$ since its vector field \(X_h=J_0\nabla_Zh\) is Lipschitz and has at most linear growth in $Z$. This is a standard Gronwall argument, similar to the quantitative one used below.

For an interval $J\subset I$ and a reference time $s_0\in I$, set
\begin{equation}\label{eq:packet-ray-seminorms}
 \kappa_j(J)=\sup_{Z\in\R^2}\int_J
       \sum_{2\leq|\alpha|\leq j}
       |\partial_Z^\alpha h(t,\chi(t,s_0)Z)|\dd t,\qquad j\geq 2.\end{equation}
This is well-defined by \eqref{eq:qualitative-derivative-bounds}.       
By the flow property and the bijectivity of \(\chi(s_1,s_0)\), these quantities are independent of the reference time \(s_0\).

The following is a one-dimensional version of the theorem of
Marzuola--Metcalfe--Tataru
\cite[Theorem 2]{MarzuolaMetcalfeTataru-2010}. Their proof is based on the FBI transform. We include a proof
for arbitrary windows $\psi_0\in \mathcal{S}(\R)$ at the end of this subsection.

\begin{proposition}[Phase-space localization]\label{prop:packet-localization}
Suppose that the
unitary propagator $U(t,s)$ of $h^w(t)$ exists and that \eqref{eq:propagator-preserves-S-continuously} holds. For every integer $N\geq8$ there is $\eta_N>0$ such that
$\kappa_2(I)\kappa_{4N}(I)\leq\eta_N$ implies 
\begin{equation}\label{eq:packet-graph-bound}
 |(TU(t,s)T^*)(Z,W)|
 \leq C_N\langle Z-\chi(t,s)W\rangle^{-N},\qquad s,t\in I,\quad Z,W\in\R^2.
\end{equation}
The constants depend only on $N$ and finitely many seminorms of $\psi_0$.
More generally, the same conclusion holds if $I$ has a uniformly bounded
finite subdivision on whose members this smallness condition holds, and
$\kappa_2(I)$ is uniformly bounded. Its constant then also depends on
these bounds and the number of subintervals.
\end{proposition}

We shall also use a weighted consequence. 

\begin{corollary}
Assume the hypotheses of Proposition~\ref{prop:packet-localization}
for an integer $N\geq8$. Let $m:\R^2\to(0,\infty)$ be measurable
and satisfy
\[
 m(Z)\leq C_m m(W)\langle Z-W\rangle^k,
 \qquad Z,W\in\R^2,
\]
for some $C_m>0$ and $0<k<N-2$. Then, for all $s,t\in I$,
\begin{equation}\label{eq:packet-weighted-schur}
 \|mTU(t,s)f\|_{L^2(\R^2)}
 \lesssim
 \|(m\circ\chi(t,s))Tf\|_{L^2(\R^2)}.
\end{equation}
The implicit constant depends only on $C_m$, $k$ and the constants
in Proposition~\ref{prop:packet-localization}.
\end{corollary}

\begin{proof}
Fix $s,t\in I$ and abbreviate $\chi=\chi(t,s)$. Write
\[
 K(Z,W):=(TU(t,s)T^*)(Z,W),
 \qquad
 L(Z,W):=\frac{m(Z)}{m(\chi W)}K(Z,W).
\]
The weight assumption and \eqref{eq:packet-graph-bound} give
\[
 |L(Z,W)|
 \lesssim \langle Z-\chi W\rangle^{-N+k}.
\]
Since $N-k>2$ and $\chi$ preserves phase-space volume,
\[
 \sup_Z\int_{\R^2}|L(Z,W)|\dd W
 +\sup_W\int_{\R^2}|L(Z,W)|\dd Z
 \lesssim
 \int_{\R^2}\langle V\rangle^{-N+k}\dd V
 <\infty.
\]
Schur's test therefore shows that the integral operator $L$ is
bounded on $L^2(\R^2)$, uniformly in $s,t$.

Set $g=(m\circ\chi)Tf$ and
\[
 f_R=T^*(\mathbf1_{\{|W|\leq R\}}Tf),
 \qquad
 g_R=\mathbf1_{\{|W|\leq R\}}g,
\]
where the cutoff is in the phase-space variable $W\in\R^2$.
Direct calculation shows
\[
 mTU(t,s)f_R=Lg_R.
\]
As $R\to\infty$, the identity $T^*T=I$ gives $f_R\to f$
in $L^2(\R)$, while $g_R\to g$ in $L^2(\R^2)$.
By boundedness of $T,U(t,s),L$ and since multiplication
by $m$ is a closed operator, it follows that
\[
 mTU(t,s)f=Lg.
\]
Taking norms proves \eqref{eq:packet-weighted-schur}.
\end{proof}

\begin{lemma}[Quantitative bilipschitz flow]
\label{lem:packet-flow-bilipschitz}
There is an absolute constant $C>0$ such that, for every interval
$J\subset I$ and all $s,t\in J$,
\begin{equation}\label{eq:packet-flow-lipschitz}
 B_J^{-1}|Z-W|
 \leq |\chi(t,s)Z-\chi(t,s)W|
 \leq B_J|Z-W|,
 \qquad B_J:=\exp(C\kappa_2(J)).
\end{equation}
\end{lemma}

\begin{proof}
Differentiating the flow equation with respect to $Z$ gives
\[
 \partial_t D_Z\chi(t,s)Z
 =J_0h''(t,\chi(t,s)Z)D_Z\chi(t,s)Z,
 \qquad D_Z\chi(s,s)Z=\mathrm{Id}.
\]
For $s\leq t$, the corresponding integral equation implies
\[
 \|D_Z\chi(t,s)Z\|
 \leq 1+C\int_s^t
 \sum_{|\alpha|=2}
 |\partial_Z^\alpha h(r,\chi(r,s)Z)|
 \,\|D_Z\chi(r,s)Z\|\,\dd r.
\]
Gronwall's inequality therefore gives
\[
 \|D_Z\chi(t,s)Z\|
 \leq \exp\left(
 C\int_s^t\sum_{|\alpha|=2}
 |\partial_Z^\alpha h(r,\chi(r,s)Z)|\,\dd r
 \right)
 \leq B_J.
\]
Here we used the independence of the reference time in the definition
of $\kappa_2(J)$. Reversing time gives the same bound when $t<s$.
Integrating the derivative along the line segment joining $W$ to $Z$,
we obtain
\[
 |\chi(t,s)Z-\chi(t,s)W|
 \leq \int_0^1
 \|D_Z\chi(t,s)(W+\rho(Z-W))\|\,|Z-W|\,\dd\rho
 \leq B_J|Z-W|.
\]
Finally, applying this upper bound to the inverse map
$\chi(s,t)=\chi(t,s)^{-1}$ yields
\[
 |Z-W|\leq B_J|\chi(t,s)Z-\chi(t,s)W|,
\]
which proves the lower bound.
\end{proof}

\begin{lemma}\label{lem:packet-weyl-remainder}
Let $p$ be a smooth symbol on $\R^2$ whose derivatives have at most
polynomial growth. Then, for every integer $l\geq0$,
\begin{equation}\label{eq:packet-weyl-matrix}
 |\langle\psi_Z,p^w\psi_W\rangle|
 \leq C_l\langle Z-W\rangle^{-2l}
 \int_{\R^2}\left\langle V-\frac{Z+W}{2}\right\rangle^{-5}
       \sum_{|\alpha|\leq2l}|\partial^\alpha p(V)|\dd V.
\end{equation}
Define
\[
 p_Z(V)=p(Z)+\nabla p(Z)\cdot(V-Z),
 \qquad
 A_j(V)=\sum_{2\leq|\alpha|\leq j}|\partial^\alpha p(V)|,
 \quad j\geq2,
\]
and
\[
 k(V)=|V|^{-1}\langle V\rangle^{-2},
 \qquad F_j=k*A_j.
\]
Then, for every integer $N\geq1$,
\begin{equation}\label{eq:packet-remainder-bound}
 |\langle\psi_Z,(p^w-p_Z^w)\psi_W\rangle|
 \leq C_N\langle Z-W\rangle^{-2N+5}
       \bigl(F_2(Z)F_{4N}(Z)\bigr)^{1/2}.
\end{equation}
The constant depends only on $N$ and finitely many Schwartz
seminorms of $\psi_0$.
\end{lemma}

\begin{proof}
For $f,g\in\mathcal S(\R)$, define the cross-Wigner function by
\[
 W_{g,f}(x,\xi)=\frac1{2\pi}\int_{\R}
 e^{-\I v\xi}
 g\left(x+\frac v2\right)
 \overline{f\left(x-\frac v2\right)}\dd v,
\]
and write $W_f=W_{f,f}$. With the inner product conjugate linear
in the first variable, the Wigner--Weyl correspondence gives
\[
 \langle f,p^wg\rangle
 =\int_{\R^2}p(V)W_{g,f}(V)\dd V.
\]
The left-hand side is understood as a distributional pairing when
necessary. The integral is absolutely convergent since
$W_{g,f}\in\mathcal S(\R^2)$.

For $Z=(z,\zeta)$ and $W=(w,\omega)$, a change of variables gives
\[
 W_{\psi_W,\psi_Z}(V)
 =
 e^{\frac{\I}{2}(\zeta-\omega)(z+w)}
 e^{\I\sigma(Z-W,V)}
 W_{\psi_0}\left(V-\frac{Z+W}{2}\right),
\]
where $\sigma((x,\xi),(y,\eta))=x\eta-\xi y$. Consequently,
\[
 \langle\psi_Z,p^w\psi_W\rangle
 =
 e^{\frac{\I}{2}(\zeta-\omega)(z+w)}
 \int_{\R^2}e^{\I\sigma(Z-W,V)}
 p(V)W_{\psi_0}\left(V-\frac{Z+W}{2}\right)\dd V.
\]
Since
\[
 (1-\Delta_V)^l e^{\I\sigma(Z-W,V)}
 =\langle Z-W\rangle^{2l}e^{\I\sigma(Z-W,V)},
\]
integration by parts and the Schwartz decay of $W_{\psi_0}$ prove
\eqref{eq:packet-weyl-matrix}. The polynomial growth assumptions
justify the integration by parts.

Put $r_Z=p-p_Z$. Taylor's formula gives
\[
 |r_Z(Z+U)|
 \lesssim |U|^2\int_0^1A_2(Z+tU)\dd t,
 \qquad
 |\nabla r_Z(Z+U)|
 \lesssim |U|\int_0^1A_2(Z+tU)\dd t.
\]
Moreover, $\partial^\alpha r_Z=\partial^\alpha p$ for
$|\alpha|\geq2$. Thus, for every integer $L\geq0$, 
\[
 \sum_{|\alpha|\leq L}|\partial^\alpha r_Z(Z+U)|
 \leq C_L\left[
 (|U|^2+|U|)\int_0^1A_2(Z+tU)\dd t
 +A_{\max(2,L)}(Z+U)\right].
\]
By Tonelli's theorem and the change of variables $Y=tU$,
\begin{align*}
 &\int_{\R^2}\langle U\rangle^{-5}(|U|^2+|U|)
       \int_0^1A_2(Z+tU)\dd t\dd U\\
 &\qquad=\int_{\R^2}K(Y)A_2(Z+Y)\dd Y,
\end{align*}
where,
\begin{align*}
 K(Y)
 &=
 |Y|^2\int_0^1t^{-4}\langle Y/t\rangle^{-5}\dd t
 +|Y|\int_0^1t^{-3}\langle Y/t\rangle^{-5}\dd t\\
 &=
|Y|^{-1}\int_{|Y|}^\infty(r^2+r)\langle r\rangle^{-5}\dd r\\
 &\lesssim |Y|^{-1}\langle Y\rangle^{-2}=k(Y).
\end{align*}
Since $k$ is even and $\langle U\rangle^{-5}\lesssim k(U)$,
we obtain
\[
 \int_{\R^2}\langle V-Z\rangle^{-5}
       \sum_{|\alpha|\leq L}|\partial^\alpha r_Z(V)|\dd V
 \leq C_LF_{\max(2,L)}(Z).
\]

Applying \eqref{eq:packet-weyl-matrix} to $r_Z$ and using
\[
 \left\langle V-\frac{Z+W}{2}\right\rangle^{-5}
 \lesssim \langle Z-W\rangle^5\langle V-Z\rangle^{-5},
\]
we conclude that
\[
 |\langle\psi_Z,r_Z^w\psi_W\rangle|
 \leq C_l\langle Z-W\rangle^{5-2l}
       F_{\max(2,2l)}(Z).
\]
Taking the geometric mean of this bound with $l=0$ and $l=2N$
proves \eqref{eq:packet-remainder-bound}.
\end{proof}

\begin{proof}[Proof of Proposition \ref{prop:packet-localization}]
Write
\[
 A_j(t,V)=\sum_{2\leq|\alpha|\leq j}|\partial_Z^\alpha h(t,V)|,
 \qquad F_j(t,\cdot)=k*A_j(t,\cdot),
 \qquad B=\exp(C\kappa_2(I)).
\]
Fix $s\in I$ and put $\Phi_t=\chi(t,s)$. By
Lemma~\ref{lem:packet-flow-bilipschitz}, $\Phi_t$ and its inverse
are $B$-Lipschitz. Since $k(V)=|V|^{-1}\langle V\rangle^{-2}$,
\[
 k(\Phi_tP-\Phi_tQ)\leq B^3k(P-Q).
\]
Changing variables $V=\Phi_tQ$ and using volume preservation,
Tonelli's theorem and~\eqref{eq:packet-ray-seminorms}, we obtain
\begin{align*}
 \int_I F_j(t,\Phi_tP)\dd t
 &=\int_I\int_{\R^2}
       k(\Phi_tP-\Phi_tQ)A_j(t,\Phi_tQ)\dd Q\dd t\\
 &\leq B^3\int_{\R^2}k(P-Q)
       \int_I A_j(t,\Phi_tQ)\dd t\dd Q\\
 &\leq B^3\|k\|_1\kappa_j(I).
\end{align*}
Here we observe that $k\in L^1(\R^2)$. Cauchy--Schwarz in $t$ therefore gives
\begin{equation}\label{eq:packet-integrated-remainder}
 \sup_P\int_I (F_2F_{4N})^{1/2}(t,\Phi_tP)\dd t
 \leq B^3\|k\|_1
       \bigl(\kappa_2(I)\kappa_{4N}(I)\bigr)^{1/2}.
\end{equation}

For $W\in\R^2$, set $u(t)=U(t,s)\psi_W$ and $w(t)=Tu(t)$, so
that $\I\partial_tu=h^w(t)u$. For each $t$ and $Z=(x,\xi)$, let
\[
 h_{t,Z}(V)=h(t,Z)+\nabla_Zh(t,Z)\cdot(V-Z),
 \qquad
 E(t;Z,V)=\langle\psi_Z,(h^w(t)-h_{t,Z}^w)\psi_V\rangle.
\]
By Lemma~\ref{lem:packet-weyl-remainder},
\begin{equation}\label{eq:packet-transport-remainder}
 |E(t;Z,V)|\leq C_N\langle Z-V\rangle^{-2N+5}
                  (F_2F_{4N})^{1/2}(t,Z).
\end{equation}

Since $h_{t,Z}$ is affine in the phase-space variables, its Weyl
quantization is 
\[
 h_{t,Z}^w=h(t,Z)+h_x(t,Z)(y-x)+h_\xi(t,Z)(D_y-\xi).
\]
Differentiating the packet definition and integrating by parts give
\[
 T(yu)=xw+\I\partial_\xi w,
 \qquad T(D_yu)=-\I\partial_xw.
\]
Thus, 
\[
 \langle\psi_Z,h_{t,Z}^wu\rangle
 =(h-\xi h_\xi)w+\I h_x\partial_\xi w-\I h_\xi\partial_xw,
\]
where the coefficients are evaluated at $(t,Z)$. For the remainder,
the reconstruction formula $u=T^*w$ gives
\[
 \langle\psi_Z,(h^w(t)-h_{t,Z}^w)u\rangle
 =\int_{\R^2}E(t;Z,V)w(t,V)\dd V.
\]
Applying $T$ to $\I\partial_tu=h^w(t)u$ and combining these identities,
we obtain
\begin{equation}\label{eq:packet-transport-equation}
 \bigl(\partial_t+h_\xi\partial_x-h_x\partial_\xi
              +\I(h-\xi h_\xi)\bigr)w(t,Z)
 =-\I\int_{\R^2}E(t;Z,V)w(t,V)\dd V.
\end{equation}
These identities hold on $\mathcal S(\R)$. The qualitative symbol
bounds \eqref{eq:qualitative-derivative-bounds} and the assumed
Schwartz continuity \eqref{eq:propagator-preserves-S-continuously}
of $u$ justify differentiation and the reconstruction formula.

Write $\Phi_tP=(X_t(P),\Xi_t(P))$ and define
\[
 S(t,P)=\int_s^t
 \bigl[h(r,\Phi_rP)-\Xi_r(P)h_\xi(r,\Phi_rP)\bigr]\dd r.
\]
Since $\Phi_tP$ follows the Hamilton flow, the chain rule and
\eqref{eq:packet-transport-equation} give
\[
 \frac{\dd}{\dd t}\bigl[\exp(\I S(t,P))w(t,\Phi_tP)\bigr]
 =-\I \exp(\I S(t,P))\int_{\R^2}E(t;\Phi_tP,V)w(t,V)\dd V.
\]
The symbol $h$ is real, so $|\exp(\I S(t,P))|=1$, and $\exp(\I S(s,P))=1$.
Integrating from $s$ to $t$ and taking absolute values therefore gives
\begin{align}\label{eq:w(t,PhitP)}
     |w(t,\Phi_tP)|\leq |w(s,P)|+
 \int_{[s,t]}\int_{\R^2}
       |E(r;\Phi_rP,V)|\,|w(r,V)|\dd V\dd r.
\end{align}
Here $[s,t]$ denotes the unoriented interval with endpoints $s,t$,
so the estimate applies in both time directions. Put
\[
 \mathcal X_W(w)=\sup_{t\in I,\,P\in\R^2}
             \langle P-W\rangle^N|w(t,\Phi_tP)|.
\]
For each fixed $W$, assumption
\eqref{eq:propagator-preserves-S-continuously} and continuity of
$T:\mathcal S(\R)\to\mathcal S(\R^2)$ imply that
$\{w(t):t\in I\}$ is bounded in $\mathcal S(\R^2)$.
By Lemma~\ref{lem:packet-flow-bilipschitz},
\[
 |P|\leq B|\Phi_tP|+|\chi(s,t)0|.
\]
Since $t\mapsto\chi(s,t)0$ is continuous on the compact interval $I$,
we obtain
\[
 \langle P-W\rangle\leq C_W\langle\Phi_tP\rangle,
 \qquad t\in I.
\]
Consequently, $\mathcal X_W(w)<\infty$.
The constant used here may depend on $W$ and the qualitative symbol
bounds \eqref{eq:qualitative-derivative-bounds}.
For $V=\Phi_rQ$, the bilipschitz bound in Lemma \ref{lem:packet-flow-bilipschitz} implies
\[
 \frac{\langle P-W\rangle^N}{\langle Q-W\rangle^N}
 \leq C_N\langle P-Q\rangle^N
 \leq C_NB^N\langle\Phi_rP-V\rangle^N.
\]
Consequently, \eqref{eq:packet-transport-remainder} and $N>7$ give the weighted remainder estimate
\begin{align*}
 &\langle P-W\rangle^N
   \int_{\R^2}|E(r;\Phi_rP,V)|\,|w(r,V)|\dd V\\
 &\qquad\leq C_NB^N\mathcal X_W(w)
       (F_2F_{4N})^{1/2}(r,\Phi_rP)
       \int_{\R^2}\langle\Phi_rP-V\rangle^{-N+5}\dd V\\
 &\qquad\leq C_NB^N\mathcal X_W(w)
       (F_2F_{4N})^{1/2}(r,\Phi_rP).
\end{align*}
Also, $w(s,P)=\langle\psi_P,\psi_W\rangle$, whose Schwartz decay
in $P-W$ gives
\[
 \sup_{P,W}\langle P-W\rangle^N|w(s,P)|\leq C_N.
\]
Multiplying~\eqref{eq:w(t,PhitP)} by \(\langle P-W\rangle^N\), using the preceding weighted remainder estimate, and taking the supremum over \(t,P\), we obtain, by~\eqref{eq:packet-integrated-remainder},
\[
 \mathcal X_W(w)\leq C_N+
 C_NB^{N+3}\bigl(\kappa_2(I)\kappa_{4N}(I)\bigr)^{1/2}
                \mathcal X_W(w).
\]
Since $\kappa_2(I)\leq\kappa_{4N}(I)$, the smallness assumption
implies $\kappa_2(I)\leq\eta_N^{1/2}$. Choosing $\eta_N$ sufficiently
small bounds $B$ by an absolute constant and gives \(
\mathcal X_W(w)\leq 2C_N
\). Plugging this back into~\eqref{eq:w(t,PhitP)} and using the weighted remainder estimate and~\eqref{eq:packet-integrated-remainder} once more,
\[
 |w(t,\Phi_tP)|\leq C_N\langle P-W\rangle^{-N}
 \leq C_NB^N\langle\Phi_tP-\Phi_tW\rangle^{-N}.
\]
Taking $P=\Phi_t^{-1}Z=\chi(s,t)Z$ proves \eqref{eq:packet-graph-bound}, since
\[
 (TU(t,s)T^*)(Z,W)=\langle\psi_Z,U(t,s)\psi_W\rangle=w(t,Z).
\]
The choice of $s$ was arbitrary, and all constants are independent of
$s,t,Z,W$ and of the qualitative symbol bounds.

Finally, suppose that $I$ is subdivided into $M$ intervals on each of
which the smallness condition holds. The preceding argument gives
\eqref{eq:packet-graph-bound} whenever $s,t$ belong to the same
subinterval, with a common constant $A_N$. We show that these bounds
can be composed.

Write
\[
 K(t,s;Z,W)=(TU(t,s)T^*)(Z,W).
\]
By $T^*T=I$ and $U(t,r)U(r,s)=U(t,s)$,
\[
 K(t,s;Z,W)
 =\int_{\R^2}K(t,r;Z,V)K(r,s;V,W)\dd V.
\]
Suppose that the two kernels on the right satisfy \eqref{eq:packet-graph-bound} 
with constants $A_1,A_2$. Their composition is then bounded by

\[
A_1A_2 \int_{\R^2}\langle Z-\chi(t,r)V\rangle^{-N}
       \langle V-\chi(r,s)W\rangle^{-N}\dd V.
\]
Set $Y=\chi(t,r)V$. Volume preservation gives $\dd Y=\dd V$,
while the flow property $\chi(t,r)\chi(r,s)=\chi(t,s)$ and the Lipschitz estimate in Lemma \ref{lem:packet-flow-bilipschitz} give
\[
 |Y-\chi(t,s)W|
 =|\chi(t,r)V-\chi(t,r)\chi(r,s)W|
 \leq B|V-\chi(r,s)W|.
\]
Since $B\geq1$, it follows that
\[
 \langle V-\chi(r,s)W\rangle^{-N}
 \leq B^N\langle Y-\chi(t,s)W\rangle^{-N}.
\]
For $N>2$, we also have
\[
 \int_{\R^2}\langle Z-Y\rangle^{-N}
                 \langle Y-X\rangle^{-N}\dd Y
 \leq C_N\langle Z-X\rangle^{-N}.
\]
Combining these observations,
we obtain
\begin{align*}
 &\int_{\R^2}\langle Z-\chi(t,r)V\rangle^{-N}
       \langle V-\chi(r,s)W\rangle^{-N}\dd V\\
 &\qquad\leq B^N\int_{\R^2}\langle Z-Y\rangle^{-N}
       \langle Y-\chi(t,s)W\rangle^{-N}\dd Y\\
 &\qquad\leq C_NB^N\langle Z-\chi(t,s)W\rangle^{-N}.
\end{align*}
Thus the composed kernel satisfies \eqref{eq:packet-graph-bound} with constant
$A_1A_2C_NB^N$. Given arbitrary $s,t\in I$, split the interval
between them at the subdivision points and iterate this estimate in
the direction from $s$ to $t$. If $m\leq M$ subintervals are needed,
the resulting constant is at most
\[
 A_N^m(C_NB^N)^{m-1},
\]
where \(A_N\) denotes the common constant in \eqref{eq:packet-graph-bound} for every individual subdivision interval.
Since $M$ and $\kappa_2(I)$ are uniformly bounded, this proves the
final assertion with the stated dependence of the constant.
\end{proof}

\subsection{Rescaled estimates}
\label{ss:rescaled-estimates}
Let \(h(t,Z)\) be real and smooth in \(Z\). Suppose that all of its
\(Z\)-derivatives are continuous on \([s,s+\delta]\times\mathbb R^2\), where $\delta>0$.

For $r>0$ define
\begin{equation}\label{eq:scaled-packet-frame}
 \begin{gathered}
 \psi^r_{z,\zeta}(y)=r^{-1/2}e^{\I\zeta(y-z)}\psi_0((y-z)/r),
 \qquad T_rf(z,\zeta)=\langle\psi^r_{z,\zeta},f\rangle,\\
 d_r(Z,W)=r^{-1}|z-w|+r|\zeta-\omega|,
 \qquad Z=(z,\zeta),\quad W=(w,\omega).
 \end{gathered}
\end{equation}
Again, we have the identity $T_r^*T_r=I_{L^2(\R)}$.

Suppose that the
unitary propagator $U(t,s)$ of $h^w(t)$ exists and that \eqref{eq:propagator-preserves-S-continuously} holds.
 Assume that the qualitative derivative bounds
\eqref{eq:qualitative-derivative-bounds} hold on
$I=[s,s+\delta]$. Fix $s_0\in I$, and for every interval
$J\subset I$, define
\begin{align}\label{def-kappajrJ}
 \kappa_j^r(J)
 :=\sup_{Z\in\R^2}\int_J
 \sum_{\substack{a,b\geq0\\2\leq a+b\leq j}}
 r^{a-b}
 \left|
 \partial_x^a\partial_\xi^b h
 \bigl(t,\chi(t,s_0)Z\bigr)
 \right|\dd t,
\end{align}
where $\chi(t,s)$ is the Hamilton flow of $h$. As before, $\kappa_j^r(J)$ are independent of $s_0$.

\begin{proposition}[Rescaled packet localization]
\label{prop:rescaled-packet-localization}
Fix an integer $N\geq8$. Suppose that $I=[s,s+\delta]$ admits a subdivision
into at most $M_0$ intervals $J$ such that
\begin{align}\label{eq:subdivision-hypothesis}
 \kappa_2^r(J)\kappa_{4N}^r(J)\leq\eta_N,
 \qquad
 \kappa_2^r(I)\leq K_0.
\end{align}
Then, for $s\leq t\leq s+\delta$,
\begin{equation}\label{eq:scaled-packet-graph}
 |(T_rU(t,s)T_r^*)(Z,W)|
 \leq C_N
 \bigl(1+d_r(Z,\chi(t,s)W)\bigr)^{-N}.
\end{equation}
Moreover, writing
\[
 \chi(t,s)(z,\zeta)
 =\bigl(X(t;s,z,\zeta),\Xi(t;s,z,\zeta)\bigr),
\]
we have, for every $L\geq0$ with $L<N-1$,
\begin{equation}\label{eq:propagated-packet-envelope}
 |U(t,s)\psi^r_{z,\zeta}(y)|
 \leq C_{N,L}r^{-1/2}
 \left\langle
 \frac{y-X(t;s,z,\zeta)}{r}
 \right\rangle^{-L}.
\end{equation}
The constants depend only on $N,L,M_0,K_0$ and finitely many
Schwartz seminorms of $\psi_0$. In particular, they are uniform
in $r,\delta,s$ whenever $M_0$ and $K_0$ are uniform.
\end{proposition}

\begin{proof}
Fix $\xi_c\in\R$.
Define the unitary operator
\[
 (\mathcal D_{r,\xi_c}f)(x)
 =r^{-1/2}e^{\I\xi_c x}f(x/r),
\]
and the affine phase-space map
\[
 S_r(y,\eta)=(ry,\xi_c+\eta/r).
\]
Writing $\mathcal D=\mathcal D_{r,\xi_c}$, define
\[
 V(u,v)
 =\mathcal D^*U(s+\delta u,s+\delta v)\mathcal D,
 \qquad u,v\in[0,1].
\]
The covariance of Weyl quantization under dilation and modulation
gives
\[
 \mathcal D^*h^w(t)\mathcal D
 =\bigl[h(t,ry,\xi_c+\eta/r)\bigr]^w.
\]
Consequently, if
\begin{equation}\label{eq:packet-normalization}
 H(u,y,\eta):=\delta h(s+\delta u,ry,\xi_c+\eta/r),
 \qquad 0\leq u\leq1,
\end{equation}
then
\[
 \I\partial_uV(u,v)=H^w(u)V(u,v),
 \qquad V(v,v)=I.
\]
Thus $V$ is the propagator of the normalized Hamiltonian $H$.

For $Z=(z,\zeta)$, direct substitution gives
\[
 \mathcal D^*\psi_Z^r
 =e^{-\I\xi_c z}\psi_{S_r^{-1}Z},
 \qquad
 S_r^{-1}Z=(z/r,r(\zeta-\xi_c)).
\]
Indeed,
\[
\begin{aligned}
 (\mathcal D^*\psi_Z^r)(y)
 &=e^{-\I\xi_c ry}
   e^{\I\zeta(ry-z)}\psi_0(y-z/r)\\
 &=e^{-\I\xi_c z}
   e^{\I r(\zeta-\xi_c)(y-z/r)}\psi_0(y-z/r).
\end{aligned}
\]
Hence, for $Z=(z,\zeta)$, $W=(w,\omega)$ and
$u=(t-s)/\delta$,
\[
\begin{aligned}
 (T_rU(t,s)T_r^*)(Z,W)
 &=\langle\psi_Z^r,U(t,s)\psi_W^r\rangle\\
 &=e^{\I\xi_c(z-w)}
   \langle\psi_{S_r^{-1}Z},
       V(u,0)\psi_{S_r^{-1}W}\rangle.
\end{aligned}
\]

The Hamilton flow of $H$ satisfies
\[
 \chi_H(u,v)
 =S_r^{-1}\chi(s+\delta u,s+\delta v)S_r.
\]
The chain rule gives
\[
 \partial_y^a\partial_\eta^b H(u,y,\eta)
 =\delta r^{a-b}
 (\partial_x^a\partial_\xi^b h)
 (s+\delta u,S_r(y,\eta)).
\]
Consequently, writing $\kappa_j^H$ for the seminorms \eqref{eq:packet-ray-seminorms} of $H$ in place of $h$,
the change of variables $t=s+\delta u$ gives
\[
 \kappa_j^H\bigl((J-s)/\delta\bigr)=\kappa_j^r(J),
 \qquad J\subset[s,s+\delta].
\]
Thus the assumed subdivision gives a subdivision of $[0,1]$
satisfying the hypotheses of
Proposition~\ref{prop:packet-localization}.
Moreover, dilation and modulation preserve $\mathcal S(\R)$
continuously, so the required Schwartz continuity of $V$
follows from that of $U$.
Applying Proposition~\ref{prop:packet-localization} to $V$
therefore yields
\[
 |(T_rU(t,s)T_r^*)(Z,W)|
 \leq C_N
 \left\langle
 S_r^{-1}Z-S_r^{-1}\chi(t,s)W
 \right\rangle^{-N}.
\]
For any $Z_1=(z_1,\zeta_1)$ and $Z_2=(z_2,\zeta_2)$,
\[
 |S_r^{-1}Z_1-S_r^{-1}Z_2|
 =\left(
 r^{-2}|z_1-z_2|^2+r^2|\zeta_1-\zeta_2|^2
 \right)^{1/2}.
\]
This is equivalent, with absolute constants, to
$d_r(Z_1,Z_2)$, proving \eqref{eq:scaled-packet-graph}.

Fix $W=(z,\zeta)$ and write
$(X,\Xi)=\chi(t,s)W$. The identity $T_r^*T_r=I_{L^2(\R)}$ gives
\[
 (U(t,s)\psi_W^r)(y)
 =\int_{\R^2}\psi_Z^r(y)
       (T_rU(t,s)T_r^*)(Z,W)\,\rd Z.
\]
For every $A>0$, Schwartz decay of $\psi_0$ and
\eqref{eq:scaled-packet-graph} therefore imply
\[
\begin{aligned}
 |U(t,s)\psi_W^r(y)|
 &\lesssim r^{-1/2}
 \int_{\R^2}
 \left\langle\frac{y-x}{r}\right\rangle^{-A}
 \left(1+\frac{|x-X|}{r}+r|\xi-\Xi|\right)^{-N}
 \,\rd x\,\rd\xi\\
 &\lesssim r^{-1/2}
 \int_{\R}
 \left\langle\frac{y-x}{r}\right\rangle^{-A}
 \left\langle\frac{x-X}{r}\right\rangle^{-N+1}
 \frac{\rd x}{r}.
\end{aligned}
\]
Choosing $A>L+1$ and using $N-1>L$ bounds the last integral
by
\[
 C_{N,L}\left\langle\frac{y-X}{r}\right\rangle^{-L}.
\]
This proves \eqref{eq:propagated-packet-envelope}.
\end{proof}

\begin{corollary}\label{cor:rescaled-weighted-schur}
Assume the hypotheses of
Proposition~\ref{prop:rescaled-packet-localization}.
Let $q:\R^2\to(0,\infty)$ satisfy
\[
 q(Z)\leq C_q q(W)(1+d_r(Z,W))^k,
 \qquad Z,W\in\R^2,
\]
for some $0<k<N-2$. Then
\begin{equation}\label{eq:rescaled-weighted-schur}
 \|qT_rU(t,s)f\|_{L^2(\R^2)}
 \lesssim
 \|(q\circ\chi(t,s))T_rf\|_{L^2(\R^2)}.
\end{equation}
The constant depends only on $C_q,k$ and the constants in
Proposition~\ref{prop:rescaled-packet-localization}.
\end{corollary}

\begin{proof}
Apply \eqref{eq:packet-weighted-schur} to the normalized
evolution used in the proof of
Proposition~\ref{prop:rescaled-packet-localization}, with weight
$m=q\circ S_r$, where $S_r(y,\eta)=(ry,\xi_c+\eta/r)$.
The conjugated flow is $S_r^{-1}\chi(t,s)S_r$, and $S_r$ has
Jacobian one. Changing variables back therefore gives~\eqref{eq:rescaled-weighted-schur}.
\end{proof}

The following lemma compares multiplication by a spatial weight with
the corresponding weighted packet coefficients. It will allow us to
use the integrability of a weight along Hamilton trajectories in
Subsection~\ref{ss:tan-weighted-estimates}.

\begin{lemma}\label{lem:rescaled-weighted-estimates}
Let $r>0$, and let $T_r$ and $d_r$ be defined by
\eqref{eq:scaled-packet-frame}.
Let $m:\R\to(0,\infty)$ be smooth and bounded, with
\[
 m(x)\leq C_m m(y)
       \left(1+\frac{|x-y|}{r}\right)^k,
 \qquad x,y\in\R,
\]
for some $k\geq0$, and suppose that
\[
 r^j|\partial_x^jm(x)|\leq C_jm(x),\qquad j\geq1.
\]
Then, for every $f\in L^2(\R)$,
\begin{equation}\label{eq:rescaled-weighted-norm}
 \|mf\|_2^2
 \asymp\int_{\R^2}m(z)^2|T_rf(z,\zeta)|^2\dd z\dd\zeta.
\end{equation}
Moreover, for every $L>0$,
\begin{equation}\label{eq:rescaled-weight-matrix}
 |(T_rmT_r^*)(Z,W)|
 \leq C_Lm(z)(1+d_r(Z,W))^{-L},
 \qquad Z=(z,\zeta),\quad W=(w,\omega).
\end{equation}
The same bound holds with $m(w)$ in place of $m(z)$.
The constants depend only on $C_m,k$ and the window,
and, for \eqref{eq:rescaled-weight-matrix}, on $L$ and
finitely many of the derivative constants $C_j$.
In particular, they are independent of $r$.
\end{lemma}

\begin{proof}
Plancherel in $\zeta$, followed by integration in $z$, gives
\[
 \int_{\R^2}m(z)^2|T_rf(z,\zeta)|^2\dd z\dd\zeta
 =2\pi\int_\R |f(x)|^2
       \left(\int_\R m(x-ru)^2|\psi_0(u)|^2\dd u\right)\dd x.
\]
The weight assumption, applied in both directions, gives
\[
 C_m^{-2}(1+|u|)^{-2k}m(x)^2
 \leq m(x-ru)^2
 \leq C_m^2(1+|u|)^{2k}m(x)^2.
\]
Since $\psi_0$ is a nonzero Schwartz function,
\[
 \int_\R m(x-ru)^2|\psi_0(u)|^2\dd u
 \asymp m(x)^2.
\]
Together with the Plancherel identity above, this proves
\eqref{eq:rescaled-weighted-norm}.

The kernel of $T_rmT_r^*$ is
$\langle\psi_Z^r,m\psi_W^r\rangle$.
Set
\[
 v=\frac{z-w}{r},\qquad \eta=r(\omega-\zeta),\quad
 \mbox{so that}\quad d_r(Z,W)=|v|+|\eta|.
\]
Changing variables $x=z+ru$ gives
\[
 (T_rmT_r^*)(Z,W)
 =e^{\I\omega(z-w)}
   \int_\R e^{\I\eta u}
   m(z+ru)\overline{\psi_0(u)}\psi_0(u+v)\dd u.
\]
The assumptions on $m$ imply
\[
 |\partial_u^jm(z+ru)|
 \lesssim_j m(z)(1+|u|)^k,\qquad j\geq0.
\]
Consequently, the Leibniz rule and Schwartz decay give,
for every integer $a\geq0$ and every $M>0$,
\[
 \int_\R
 \left|
 \partial_u^a
 \bigl(m(z+ru)\overline{\psi_0(u)}\psi_0(u+v)\bigr)
 \right|\dd u
 \lesssim_{a,M}m(z)\langle v\rangle^{-M}.
\]
Integrating by parts in $u$ therefore yields
\[
 |(T_rmT_r^*)(Z,W)|
 \lesssim_L
 m(z)\langle v\rangle^{-L}\langle \eta\rangle^{-L}
 \lesssim_L m(z)(1+|v|+|\eta|)^{-L}.
\]
This proves
\eqref{eq:rescaled-weight-matrix}.
Finally, multiplication by the real function $m$ is
self-adjoint, so interchanging $Z,W$ gives the bound with
$m(w)$.
\end{proof}

\section{Dispersive estimates}\label{s:dispersion}

The following proposition converts packet localization and separation
of Hamilton trajectories into a dispersive estimate. We will use it
for both the transverse root and the smoothed tangential root.

\begin{proposition}
\label{prop:common-dispersion}
Let $U(t,s)$ be the unitary propagator of $h^w(t)$.
Let $\nu\geq1$ and $\Lambda>0$. Let $J_\xi$ be a frequency
interval of length $O(\Lambda)$, and let $J_\xi^+$ contain it
with margins $c\Lambda$.
Consider spatial Weyl cutoffs
$B_l(t)=b_l^w(t,x,D_x)$, $l=0,1$, whose frequency supports
have length $O(\Lambda)$, with
$\supp_\xi b_0\subset J_\xi$.

Fix $s<t$, and set  
\[
\delta:=t-s,\qquad
 I:=[s,t],\qquad r:=\sqrt{\delta/\nu},\qquad K:=r\Lambda.
\]
Assume the qualitative symbol and propagator hypotheses of
Subsection~\ref{ss:rescaled-estimates} on $I$.

Fix an integer $N\geq8$ sufficiently large.
\begin{itemize}
    \item  When $K\geq1$, assume that $I$ admits a subdivision
into at most $M_0$ intervals $J$ such that
\[
 \kappa_2^r(J)\kappa_{4N}^r(J)\leq\eta_N,
 \qquad
 \kappa_2^r(I)\leq K_0,
\]
where $M_0$ and $K_0$ are uniform over the permitted pairs $s,t$, and $\kappa^r_j(J)$ are given by \eqref{def-kappajrJ}.
Suppose also that, for every $z\in\R$, the map
$\zeta\mapsto X(t;s,z,\zeta)$ is monotone on $J_\xi^+$ and
\begin{equation}\label{eq:common-separation}
 |\partial_\zeta X(t;s,z,\zeta)|
 \geq c\delta/\nu,
 \qquad \zeta\in J_\xi^+.
\end{equation}
Assume, to sufficiently high finite order, that
\begin{equation}\label{eq:common-cutoff-bounds}
 |\partial_x^k\partial_\xi^j b_l|
 \leq C_{kj}r^{-k}\Lambda^{-j},
 \qquad l=0,1.
\end{equation}
\item When $K<1$, assume only, to sufficiently high finite order, that 
\[
 |\partial_\xi^j b_l|\leq C_j\Lambda^{-j},
 \qquad l=0,1.
\]
\end{itemize}

Then
\begin{equation}\label{eq:common-dispersion}
 \|B_1(t)U(t,s)B_0(s)^*\|_{L^1(\R)\to L^\infty(\R)}
 \lesssim
 \Lambda(1+\delta\Lambda^2/\nu)^{-1/2}.
\end{equation}
The implicit constant depends only on $N,M_0,K_0,\psi_0$, finitely many constants in the derivative bounds of $b_0,b_1$, the constants appearing in their support assumptions, and the constant $c$ in \eqref{eq:common-separation}. It is uniform over intervals of length $\delta$ and in the parameters $\nu$ and
$\Lambda$.
\end{proposition}

\begin{proof}
The frequency support and derivative bounds give
\begin{equation}\label{eq:IBP-Bj}
 |B_l(\tau)(x,y)|
 \lesssim_A\Lambda\langle\Lambda(x-y)\rangle^{-A},
 \qquad l=0,1,\qquad s\leq \tau\leq t.
\end{equation}
For $K<1$, this implies
\[
 \|B_l(\tau)\|_{2\to\infty}
 =\|B_l(\tau)^*\|_{1\to2}
 \lesssim\Lambda^{1/2}.
\]
Unitarity of $U(t,s)$ then gives the bound 
\[
\|B_1(t)U(t,s)B_0(s)^*\|_{L^1(\R)\to L^\infty(\R)}
 \lesssim
 \Lambda,
\]
which proves the claim since $\delta\Lambda^2/\nu<1$ for $K<1$.

For $K\geq1$, 
\[
\begin{aligned}
 (B_0(s)\psi^r_{z,\zeta})(z+ry)
 &=\frac{e^{\I r\zeta y}}{2\pi\sqrt{r}}
 \iint e^{\I(y-v)\eta}\\
 &\qquad{}\times
 b_0\left(s,z+\frac r2(y+v),\zeta+\frac{\eta}{r}\right)
 \psi_0(v)\,\dd v\,\dd\eta.
\end{aligned}
\]
The support assumption on $b_0$ implies that  \(
|\eta|\geq r\,\operatorname{dist}(\zeta,J_\xi)
\) on the support of the integrand.
Integration by parts in $v,\eta$ and Schwartz decay of \(\psi_0(v)\) then give 
\begin{equation}\label{eq:common-cutoff-packet}
 |B_0(s)\psi^r_{z,\zeta}(y)|\lesssim_L r^{-1/2}
       \langle(y-z)/r\rangle^{-L}
       \langle r\,\dist(\zeta,J_\xi)\rangle^{-L}.
\end{equation}
We also used \eqref{eq:common-cutoff-bounds} and $r\Lambda\geq1$, which imply that derivatives falling on $b_0$ are bounded. Using 
\[
U(t,s)B_0^*(s)=U(t,s)T_r^*T_rB_0^*(s),
\]
the kernel of $U(t,s)B_0^*(s)$ can be expressed as
\[
[U(t,s)B_0^*(s)](x,y)=
 \iint (U(t,s)\psi^r_{z,\zeta})(x)
                   \overline{(B_0(s)\psi^r_{z,\zeta})(y)}\dd z\dd\zeta.
\]
Fix \(2<L<N-1\) in
Proposition~\ref{prop:rescaled-packet-localization}.
The hypotheses on $\kappa_j^r$ allow us to apply that proposition
on $I=[s,t]$. By \eqref{eq:propagated-packet-envelope},
\[
 |(U(t,s)\psi^r_{z,\zeta})(x)|
 \lesssim_L r^{-1/2}
 \left\langle
 \frac{x-X(t;s,z,\zeta)}r
 \right\rangle^{-L}.
\]
Combining this with \eqref{eq:common-cutoff-packet}, we obtain
\[
\begin{aligned}
 |[U(t,s)B_0(s)^*](x,y)|
 &\lesssim_L r^{-1}
 \iint_{\R^2}
 \left\langle\frac{x-X(t;s,z,\zeta)}r\right\rangle^{-L}\\
 &\qquad{}\times
 \left\langle\frac{y-z}r\right\rangle^{-L}
 \left\langle r\,\dist(\zeta,J_\xi)\right\rangle^{-L}
 \,\dd z\,\dd\zeta.
\end{aligned}
\]
We split the $\zeta$ integral into $J_\xi^+$ and its
complement. For each fixed $z$, monotonicity,
\eqref{eq:common-separation}, and a change of variables yield
\[
 \int_{J_\xi^+}
 \left\langle\frac{x-X(t;s,z,\zeta)}r\right\rangle^{-L}
 \dd\zeta
 \lesssim_L r^{-1}.
\]
Discarding the factor $ \left\langle r\,\dist(\zeta,J_\xi)\right\rangle^{-L}\leq 1$ therefore gives a contribution of $\mathcal{O}(r^{-1})$.

On the complement of $J_\xi^+$, we instead discard the
propagated spatial weight. Since $J_\xi^+$ contains
$J_\xi$ with margins $c\Lambda$,
\[
\begin{aligned}
 \int_{\R\setminus J_\xi^+}
 \langle r\,\dist(\zeta,J_\xi)\rangle^{-L}\dd\zeta
 \lesssim_L r^{-1}.
\end{aligned}
\]
This bounds the complementary contribution by $\mathcal{O}(r^{-1})$ as well. The $z$ integral yields a factor of size $\mathcal{O}(r)$. The combined bounds give
\[
\|U(t,s)B_0(s)^*\|_{1\to\infty}\lesssim r^{-1}.
\]

Finally, \eqref{eq:IBP-Bj} shows that
$\|B_1(t)\|_{\infty\to\infty}\lesssim1$. Hence
\[
 \|B_1(t)U(t,s)B_0(s)^*\|_{1\to\infty}
 \lesssim r^{-1}
 \asymp \Lambda(1+\delta\Lambda^2/\nu)^{-1/2},
\]
where the last comparison uses $K^2=\delta\Lambda^2/\nu\geq1$.
\end{proof}

The following lemma gives a sufficient condition for \eqref{eq:common-separation} to hold.

\begin{lemma}
\label{lem:common-separation}
Let $s<t$, $\delta=t-s$, and $\nu\geq1$.
For $z\in\R$ and $\zeta\in J_\xi^+$, write
\[
 (X(\tau),\Xi(\tau))
 =\chi(\tau,s)(z,\zeta),
 \qquad \tau\in[s,t].
\]
Suppose that there exist $T\in(0,1]$,
$\sigma\in\{-1,1\}$ and constants $c_0,C_0,C_1,C_2>0$
such that, uniformly along all these rays,
\[
 c_0\nu^{-1}
 \leq \sigma h_{\xi\xi}(\tau,X(\tau),\Xi(\tau))
 \leq C_0\nu^{-1},
 \qquad
 |h_{x\xi}(\tau,X(\tau),\Xi(\tau))|
 \leq C_1/T,
\]
and
\[
 \int_s^t
 |h_{xx}(\tau,X(\tau),\Xi(\tau))|\dd\tau
 \leq C_2\nu/T.
\]
There exists $\varepsilon>0$, depending only on
$c_0,C_0,C_1,C_2$, such that, if $\delta\leq\varepsilon T$,
then
\begin{equation}\label{eq:common-separation-expansion}
 \partial_\zeta X(t;s,z,\zeta)
 =\int_s^t
 h_{\xi\xi}(\tau,X(\tau),\Xi(\tau))\dd\tau
 +O\left(\frac{\delta^2}{\nu T}\right),
\end{equation}
uniformly in $z\in\R$ and $\zeta\in J_\xi^+$.
In particular,
\begin{align}
 \sigma\partial_\zeta X(t;s,z,\zeta)
 \geq \frac{c_0}{2}\frac{\delta}{\nu}.
\end{align}
Thus $\zeta\mapsto X(t;s,z,\zeta)$ is monotone on
$J_\xi^+$ and satisfies \eqref{eq:common-separation}.
\end{lemma}

\begin{proof}
Fix $z,\zeta$ and put
\[
 u(\tau)=\partial_\zeta X(\tau;s,z,\zeta),
 \qquad
 w(\tau)=\partial_\zeta\Xi(\tau;s,z,\zeta).
\]
Differentiating Hamilton's equations gives
\[
 \dot u=h_{x\xi}u+h_{\xi\xi}w,
 \qquad
 \dot w=-h_{xx}u-h_{x\xi}w,
 \qquad
 u(s)=0,\quad w(s)=1,
\]
where the coefficients are evaluated along the ray.
Write
\[
 U_*=\sup_{\tau\in[s,t]}|u(\tau)|,
 \qquad
 W_*=\sup_{\tau\in[s,t]}|w(\tau)|.
\]
An integrating factor in the first equation yields
\[
 u(\tau)
 =\int_s^\tau
 \exp\left(\int_\rho^\tau
 h_{x\xi}(q,X(q),\Xi(q))\dd q\right)
 h_{\xi\xi}(\rho,X(\rho),\Xi(\rho))w(\rho)\dd\rho.
\]
For $\delta\leq T$, it follows that
\[
 U_*\leq C\frac{\delta}{\nu}W_*.
\]
The integral equation for $w$ gives
\[
 \sup_{\tau\in[s,t]}|w(\tau)-1|
 \leq \frac{C_2\nu}{T}U_*
       +\frac{C_1\delta}{T}W_*
 \leq C\frac{\delta}{T}W_*.
\]
Consequently,
\[
 W_*\leq1+C\frac{\delta}{T}W_*.
\]
Choosing $\varepsilon$ sufficiently small allows us to
absorb the second term, giving
\[
 W_*\leq2,\qquad
 U_*\lesssim\frac{\delta}{\nu},\qquad
 \sup_{\tau\in[s,t]}|w(\tau)-1|
 \lesssim\frac{\delta}{T}.
\]

Returning to the first variational equation, we obtain
\[
 u(t)-\int_s^t h_{\xi\xi}(\tau,X(\tau),\Xi(\tau))\dd\tau
 =\int_s^t
 \bigl[h_{x\xi}u+h_{\xi\xi}(w-1)\bigr]\dd\tau.
\]
The preceding bounds imply
\[
 \left|
 u(t)-\int_s^t h_{\xi\xi}(\tau,X(\tau),\Xi(\tau))\dd\tau
 \right|
 \lesssim
 \frac{\delta}{T}U_*
 +\frac{\delta}{\nu}\sup_{\tau\in[s,t]}|w(\tau)-1|
 \lesssim\frac{\delta^2}{\nu T}.
\]
This proves \eqref{eq:common-separation-expansion}.
The integral on the left is at least $c_0\delta/\nu$ in modulus.
Decreasing $\varepsilon$ once more makes the error at most
$c_0\delta/(2\nu)$, proving the final assertion.
\end{proof}

\section{Schatten estimates for first-order operators}
\label{s:common-schatten}

We now pass from bounds for the propagator to weighted Schatten
estimates for the first-order resolvent. The proposition below gives
the Hilbert--Schmidt and Schatten-six estimates used in the transverse
and tangential regions.

\begin{proposition}\label{prop:common-resolvent-schatten}
Let $\mathfrak h=L^2(\R_x)$ and let $U(t,s)$ be a strongly continuous unitary propagator on
$\mathfrak h$, defined for all $s,t\in\R$.
Let $I$ be a bounded interval, let $\Lambda>0$, and let $B(t)$
be a strongly measurable family of bounded operators on
$\mathfrak h$ such that
\begin{equation}\label{eq:common-cutoff-row-bounds}
 \sup_{t\in I}\|B(t)\|_{2\to2}\leq C_B,\qquad
 \sup_{t\in I}\|B(t)\|_{2\to\infty}\leq C_B\Lambda^{1/2}.
\end{equation}
On $\mathcal H=L^2(\R_t;\mathfrak h)$, write
$(Bf)(t)=B(t)f(t)$ and set
\[
 (\mathcal Uf)(t)=U(t,0)f(t),\qquad
 L=\mathcal U D_t\mathcal U^*,\qquad
 \dom(L)=\mathcal U H^1(\R;\mathfrak h).
\]
Then $L$ is self-adjoint. For $R_L=(L-\I)^{-1}$ and
$W\in L^2(I\times\R)$, extended by zero outside $I\times\R$,
we have
\begin{equation}\label{eq:common-resolvent-hs}
 \|WB R_L\|_{\mathfrak S^2(\mathcal H)}
       \lesssim\Lambda^{1/2}\|W\|_2.
\end{equation}
If, in addition, for some $\nu>0$,
\begin{equation}\label{eq:common-dispersive-bound}
 \|B(t)U(t,s)B(s)^*\|_{1\to\infty}
 \leq C_D\nu^{1/2}|t-s|^{-1/2},
 \qquad s,t\in I,\quad s\ne t,
\end{equation}
then, for $W\in L^3(I\times\R)$ extended by zero, we have
\begin{equation}\label{eq:common-resolvent-six}
 \|WB R_L\|_{\mathfrak S^6(\mathcal H)}
       \lesssim\nu^{1/6}\|W\|_3.
\end{equation}
The implicit constants depend only on $C_B,C_D$; in particular,
they are uniform over intervals $I$ for which these constants
are uniform.
\end{proposition}

We first prove a weighted estimate for the associated extension operator.

\begin{lemma}\label{lem:common-extension-schatten}
Let $I$, $U(t,s)$, $B(t)$ and $\Lambda$ be as in
Proposition~\ref{prop:common-resolvent-schatten}, and assume
\eqref{eq:common-dispersive-bound} for some $\nu>0$.
For $a\in I$, define
\[
 \mathcal E:\mathfrak h\to
       \mathcal H_I:=L^2(I;\mathfrak h),
 \qquad (\mathcal Ef)(t)=B(t)U(t,a)f.
\]
Then, for every $W\in L^3(I\times\R)$,
\begin{equation}\label{eq:common-extension-six}
 \|W\mathcal E\|_{\mathfrak S^6(\mathfrak h,\mathcal H_I)}
       \lesssim\nu^{1/6}\|W\|_3.
\end{equation}
The constant depends only on $C_B,C_D$ and is independent of $a$.
\end{lemma}

\begin{proof}
Write $\mathcal H_I=L^2(I;\mathfrak h)$.
Initially suppose that $W$ is bounded and compactly supported.
Write $W(t)$ for multiplication by $W(t,\cdot)$, and set
\[
 A=W\mathcal E:\mathfrak h\to\mathcal H_I,
 \qquad
 A_t=W(t)B(t)U(t,a):\mathfrak h\to\mathfrak h.
\]
Thus $(Af)(t)=A_tf$.

We first prove that $A$ is Hilbert--Schmidt.
Let $(e_n)$ be an orthonormal basis of~$\mathfrak h$.
Applying the $L^2\to L^\infty$ bound of $B(t)$ to finite linear
combinations of the $e_n$ gives, for every $m$,
\[
 \sum_{n=1}^m |(B(t)e_n)(x)|^2\lesssim\Lambda
\]
for almost every $x$. Multiplication by $|W(t,x)|^2$,
integration and monotone convergence therefore yield
\[
\begin{aligned}
 \|W(t)B(t)\|_{\mathfrak S^2(\mathfrak h)}^2
 &=\sum_n\|W(t)B(t)e_n\|_2^2\\
 &=\int_\R |W(t,x)|^2
       \sum_n|(B(t)e_n)(x)|^2\dd x\\
 &\lesssim\Lambda\|W(t,\cdot)\|_2^2.
\end{aligned}
\]
Right unitary invariance of the Hilbert--Schmidt norm now gives
\[
 \|A_t\|_{\mathfrak S^2(\mathfrak h)}
 =\|W(t)B(t)\|_{\mathfrak S^2(\mathfrak h)}
 \lesssim\Lambda^{1/2}\|W(t,\cdot)\|_2.
\]
By Tonelli's theorem,
\[
\begin{aligned}
 \|A\|_{\mathfrak S^2(\mathfrak h,\mathcal H_I)}^2
 &=\sum_n\int_I\|A_te_n\|_{\mathfrak h}^2\dd t\\
 &=\int_I\|A_t\|_{\mathfrak S^2(\mathfrak h)}^2\dd t
 \lesssim\Lambda\|W\|_{L^2(I\times\R)}^2.
\end{aligned}
\]
In particular, $Q:=AA^*$ is positive trace class on
$\mathcal H_I$.

We next estimate the operator-valued kernel $Q(t,s)$ of $Q$.
Set
\[
 T(t,s)=B(t)U(t,s)B(s)^*.
\]
Uniform $L^2$ boundedness of $B(t)$ and unitarity give
$\|T(t,s)\|_{\mathfrak h\to\mathfrak h}\lesssim1$.
Consequently, for multiplication operators $V_1,V_2$,
\begin{align}\label{eq:WE-interpolation-1}
 \|V_1T(t,s)V_2\|_{\mathfrak h\to\mathfrak h}
 \lesssim\|V_1\|_\infty\|V_2\|_\infty.
\end{align}
On the other hand, the dispersive bound gives
\begin{align}\label{eq:WE-interpolation-2}
 \|V_1T(t,s)V_2\|_{\mathfrak S^2(\mathfrak h)}
 \lesssim\nu^{1/2}|t-s|^{-1/2}
          \|V_1\|_2\|V_2\|_2.
\end{align}
Indeed, by the Dunford--Pettis kernel representation theorem,
$T(t,s)$ has a measurable kernel $k_{t,s}$ satisfying
\[
 \|k_{t,s}\|_{L^\infty(\R^2)}
 =\|T(t,s)\|_{L^1\to L^\infty}
 \lesssim\nu^{1/2}|t-s|^{-1/2}.
\]
Thus, the last estimate follows by integrating
$|V_1(x)k_{t,s}(x,y)V_2(y)|^2$.

Apply \cite[Proposition~1]{FrankSabin-2017rest} with
$\lambda_0=3/2$ to the constant analytic family
$\mathcal T_z=T(t,s)$ on $-3/2\leq\Re z\leq0$, using the bounds
\eqref{eq:WE-interpolation-1} and \eqref{eq:WE-interpolation-2}.
This gives
\[
 \|V_1T(t,s)V_2\|_{\mathfrak S^3(\mathfrak h)}
 \lesssim\nu^{1/3}|t-s|^{-1/3}
          \|V_1\|_3\|V_2\|_3.
\]
Since
\[
 Q(t,s)=A_tA_s^*
       =W(t)B(t)U(t,s)B(s)^*\overline W(s),
\]
we obtain
\begin{equation}\label{eq:common-spatial-schatten}
 \|Q(t,s)\|_{\mathfrak S^3(\mathfrak h)}
 \lesssim\nu^{1/3}|t-s|^{-1/3}
          \|W(t,\cdot)\|_3\|W(s,\cdot)\|_3.
\end{equation}

Put $R=A^*A$. The preceding Hilbert--Schmidt calculation
shows that
\[
 R=\int_I A_t^*A_t\dd t
\]
as an integral in the trace class. Indeed,
\[
 \int_I\|A_t^*A_t\|_{\mathfrak S^1(\mathfrak h)}\dd t
 =\int_I\|A_t\|_{\mathfrak S^2(\mathfrak h)}^2\dd t<\infty.
\]
Writing $g(t)=\|A_t\|_{\mathfrak S^2(\mathfrak h)}^2$, we have
\[
 \|A_t^*A_tA_s^*A_sA_u^*A_u\|_{\mathfrak S^1(\mathfrak h)}
 \leq g(t)g(s)g(u).
\]
Thus we may expand $R^3$ and interchange trace and
integration. The nonzero eigenvalues of $AA^*$ and
$A^*A$ agree, so cyclicity of trace gives
\[
\begin{aligned}
 \Tr_{\mathcal H_I}Q^3
 &=\Tr_{\mathfrak h}R^3\\
 &=\iiint_{I^3}
   \Tr_{\mathfrak h}(A_t^*A_tA_s^*A_sA_u^*A_u)
   \dd t\dd s\dd u\\
 &=\iiint_{I^3}
   \Tr_{\mathfrak h}\bigl(Q(t,s)Q(s,u)Q(u,t)\bigr)
   \dd t\dd s\dd u.
\end{aligned}
\]
By Schatten H\"older and
\eqref{eq:common-spatial-schatten}, setting
$F(t)=\|W(t,\cdot)\|_3^2$, we conclude that
\begin{equation}\label{eq:transverse-cubic-trace}
 \Tr Q^3
 \lesssim\nu\iiint_{I^3}
 \frac{F(t)F(s)F(u)}
 {|t-s|^{1/3}|s-u|^{1/3}|u-t|^{1/3}}
 \dd t\dd s\dd u.
\end{equation}

Extend $F$ by zero outside $I$ and divide the integral
into the six time orderings. By symmetry it suffices
to consider $t<s<u$. Put $d=s-t$ and $e=u-s$.
Since $\sqrt{de}\leq d+e$,
\[
 \frac1{(de(d+e))^{1/3}}
 \leq\frac1{d^{1/2}e^{1/2}}.
\]
The contribution from this ordering is therefore at most
\[
\begin{aligned}
 &\int_\R F(s)
 \left(\int_{t<s}\frac{F(t)}{(s-t)^{1/2}}\dd t\right)
 \left(\int_{u>s}\frac{F(u)}{(u-s)^{1/2}}\dd u\right)
 \dd s\\
 &\qquad\leq\int_\R F(s)(I_{1/2}F(s))^2\dd s,
\end{aligned}
\]
where
\[
 I_{1/2}F(s)
 =\int_\R |s-t|^{-1/2}F(t)\dd t.
\]
H\"older's inequality and the one-dimensional
Hardy--Littlewood--Sobolev inequality give
\[
 \int_\R F(I_{1/2}F)^2
 \leq\|F\|_{3/2}\|I_{1/2}F\|_6^2
 \lesssim\|F\|_{3/2}^3.
\]
Summing over the six orderings in
\eqref{eq:transverse-cubic-trace}, we obtain
\[
 \|A\|_{\mathfrak S^6(\mathfrak h,\mathcal H_I)}^6
 =\Tr Q^3
 \lesssim\nu\|F\|_{3/2}^3
 =\nu\|W\|_{L^3(I\times\R)}^6.
\]
Taking sixth roots proves
\eqref{eq:common-extension-six} for bounded compactly
supported weights.

For general $W\in L^3(I\times\R)$, set
\[
 W_n=W\mathbf1_{\{|W|\leq n\}}
       \mathbf1_{\{|t|\leq n\}}\mathbf1_{\{|x|\leq n\}}.
\]
Then $W_n\to W$ almost everywhere and in $L^3(I\times\R)$.
Applying the estimate to $W_n-W_m$ shows that
$W_n\mathcal E$ converges in $\mathfrak S^6$.
For each $f\in\mathfrak h$, convergence in $\mathfrak S^6$ implies
$W_n\mathcal Ef\to Af$ in $\mathcal H_I$.
A subsequence converges almost everywhere to $Af$.
Since $W_n\to W$ almost everywhere, the same subsequence
converges pointwise almost everywhere to $W\mathcal Ef$.
Thus $Af=W\mathcal Ef$, identifying $A=W\mathcal E$.
\end{proof}

\begin{proof}[Proof of Proposition~\ref{prop:common-resolvent-schatten}]
The operator $L$ is self-adjoint by unitary conjugation. For the bounded
Hamiltonians $H(t)$ of Section~\ref{ss:operator-dyn}, it agrees with the
realization there. Conjugating the scalar resolvent of $D_t$ gives the kernel
\[
 R_L(t,s)=\I\mathbf1_{\{s<t\}}e^{-(t-s)}U(t,s).
\]
The Hilbert--Schmidt calculation in the proof of
Lemma~\ref{lem:common-extension-schatten} uses only
\eqref{eq:common-cutoff-row-bounds} and gives
\[
 \|W(t)B(t)\|_{\mathfrak S^2}^2
 \lesssim\Lambda\|W(t,\cdot)\|_2^2.
\]
Unitary invariance of the Hilbert--Schmidt norm and integration in $s$ give
\begin{align}
 \|WB R_L\|_{\mathfrak S^2(\mathcal H)}^2
 &=
 \int_I\int_{s<t}e^{-2(t-s)}
 \|W(t)B(t)U(t,s)\|_{\mathfrak S^2(\mathfrak h)}^2
 \dd s\dd t\\
 &=\frac12\int_I\|W(t)B(t)\|_{\mathfrak S^2}^2\dd t,
\end{align}
which proves \eqref{eq:common-resolvent-hs}.

To prove \eqref{eq:common-resolvent-six}, first take $W$ bounded and
compactly supported. Fix $a\in I$ and regard $A=W\mathcal E$
as an operator from $\mathfrak h$ to $\mathcal H$, extending its
output by zero outside $I$. Put $Q=AA^*$.
By Lemma~\ref{lem:common-extension-schatten},
\[
 \|Q\|_{\mathfrak S^3}=\|A\|_{\mathfrak S^6}^2
 \lesssim\nu^{1/3}\|W\|_3^2.
\]
The product $R_LR_L^*$ has kernel
$\tfrac12 e^{-|t-s|}U(t,s)$, as in \eqref{eq:R_LR_L*}.
Using
\[
 e^{-|t-s|}=\frac1\pi\int_\R
                  \frac{e^{\I\tau(t-s)}}{1+\tau^2}\dd\tau,
 \qquad (M_\tau f)(t)=e^{\I\tau t}f(t),
\]
we therefore have
\[
 (WB R_L)(WB R_L)^*
 =\frac1{2\pi}\int_\R
       \frac{M_\tau Q M_\tau^*}{1+\tau^2}\dd\tau.
\]
The integral converges in $\mathfrak S^3$. The triangle inequality and
unitary invariance give
\[
 \|WB R_L\|_{\mathfrak S^6}^2
 \leq\frac12\|Q\|_{\mathfrak S^3}
 \lesssim\nu^{1/3}\|W\|_3^2.
\]
General $L^3$ weights follow from the truncation argument in the
lemma.
\end{proof}

\begin{remark}\label{rem:fourier-cutoff-hilbert-schmidt}
For the spatial cutoff $B=\beta(D_x)$ with
$\beta\in L^2\cap L^\infty$, Plancherel's theorem yields the exact identity
\begin{equation}\label{eq:tangential-hilbert-schmidt}
 \|W\beta(D_x)R_L\|_{\mathfrak S^2(\mathcal H)}^2
 =\frac1{4\pi}\|\beta\|_2^2\|W\|_2^2,
 \qquad W\in L^2(\R^2).
\end{equation}
\end{remark}

To verify the assumptions \eqref{eq:common-cutoff-row-bounds}, the following simple lemma will be convenient.

\begin{lemma}\label{lem:cutoff-operator-bounds}
Let $B_0,B_1$ be bounded operators on $L^2(\R)$ with
measurable kernels $K_0,K_1$, and suppose that
\[
 M_j:=\operatorname*{ess\,sup}_{x\in\R}
       \left(\int_\R|K_j(x,y)|^2\dd y\right)^{1/2}<\infty,
 \qquad j=0,1.
\]
Then
\begin{align}
 \|B_j\|_{L^2\to L^\infty}&\leq M_j,
                                      \label{eq:cutoff-two-infinity}\\
 \|wB_j\|_{\mathfrak S^2}&\leq M_j\|w\|_2,
 \qquad w\in L^2(\R).                  \label{eq:cutoff-weighted-hs}
\end{align}
For every bounded operator $V$ on $L^2(\R)$,
\begin{equation}\label{eq:cutoff-composition-bound}
 \|B_1VB_0^*\|_{L^1\to L^\infty}
 \leq M_1M_0\|V\|_{L^2\to L^2}.
\end{equation}

If $B_j=\beta_j(D_x)$ with $\beta_j\in L^2\cap L^\infty$,
then
\[
 M_j=(2\pi)^{-1/2}\|\beta_j\|_2.
\]
In particular, if $\|\beta_j\|_\infty\lesssim1$ and
$\supp\beta_j$ is contained in an interval of length
$O(\Lambda)$, then $M_j\lesssim\Lambda^{1/2}$.
\end{lemma}

\begin{proof}
Cauchy--Schwarz gives
\[
 |B_jf(x)|
 \leq\left(\int_\R|K_j(x,y)|^2\dd y\right)^{1/2}\|f\|_2,
\]
which proves \eqref{eq:cutoff-two-infinity}. The kernel of
$wB_j$ is $w(x)K_j(x,y)$, so
\[
 \|wB_j\|_{\mathfrak S^2}^2
 =\int_{\R^2}|w(x)|^2|K_j(x,y)|^2\dd x\dd y
 \leq M_j^2\|w\|_2^2.
\]
By duality, $\|B_0^*\|_{L^1\to L^2}\leq M_0$.
Composition gives \eqref{eq:cutoff-composition-bound}.

For a Fourier multiplier,
$K_j(x,y)=\check\beta_j(x-y)$, and Plancherel gives
\[
 \int_\R|K_j(x,y)|^2\dd y
 =(2\pi)^{-1}\|\beta_j\|_2^2.
\]
Finally,
$\|\beta_j\|_2^2\leq
\|\beta_j\|_\infty^2|\supp\beta_j|\lesssim\Lambda$.
\end{proof}

For the applications of Proposition \ref{prop:common-resolvent-schatten} in the following sections, we also need to allow space-time cutoffs. These will be dealt with using the following lemma.

\begin{lemma}
\label{lem:spacetime-cutoff}
Let $\mathcal T$ be bounded on $\mathcal H=L^2(\R^2)$,
fix a bounded interval $I$, and let $1\leq p<\infty$ and
$1\leq r<\infty$. Suppose that
\[
 \|W\mathcal T\|_{\mathfrak S^r}\leq A\|W\|_p
\]
for all weights whose time supports are contained in a translate
of $I$, with the same constant $A$ for every translate.
Let $\gamma=\gamma(y,\zeta;\lambda)$ be smooth, supported in
$\zeta/\lambda\in K$ for a fixed compact set $K\subset\R^2$,
and satisfy
\[
 \sup_{y,\zeta}|\partial_\zeta^\alpha\gamma(y,\zeta;\lambda)|
 \leq C_\alpha\lambda^{-|\alpha|}.
\]
Then, for the same weights,
\begin{equation}\label{eq:spacetime-cutoff-strong}
 \|W\gamma^w\mathcal T\|_{\mathfrak S^r}
 \lesssim A\|W\|_p.
\end{equation}
The same assertion holds without time-support restrictions if the
initial estimate holds for all $W\in L^p(\R^2)$.

We also have the following restricted weak version. Assume that
\[
 \|\mathbf1_E\mathcal T\|_{\mathfrak S^{r,\infty}}
 \leq A|E|^{1/p},\qquad r>1,
\]
for measurable sets $E$ with $|E|\leq1$ whose time projections
are contained in a translate of $I$, uniformly in the translate. Then
\begin{equation}\label{eq:spacetime-cutoff-weak}
 \|\mathbf1_E\gamma^w\mathcal T\|_{\mathfrak S^{r,\infty}}
 \lesssim A|E|^{1/p}
\end{equation}
for the same sets. The implicit constants depend on $K$ and finitely
many of the constants $C_\alpha$.
\end{lemma}

\begin{proof}
For $y=(t,x)$, a change of variables gives
\begin{equation}\label{eq:common-spacetime-cutoff-kernel}
 \begin{gathered}
 (\gamma^wf)(y)=\int_{\R^2}c_v(y)f(y-v/\lambda)\dd v,\\
 c_v(y)=(2\pi)^{-2}\int_{\R^2}e^{\I v\cdot\eta}
             \gamma(y-v/(2\lambda),\lambda\eta;\lambda)\dd\eta.
 \end{gathered}
\end{equation}
Integration by parts in $\eta$ yields
$\sup_y|c_v(y)|\lesssim_N\langle v\rangle^{-N}$.
Let $S_vf(y)=f(y-v/\lambda)$ and
$W_v(y)=W(y+v/\lambda)$. Then $S_v$ is unitary and
\[
\begin{aligned}
 W\gamma^w\mathcal T f
 &=\int_{\R^2}Wc_vS_v\mathcal T f\,\dd v\\
 &=\int_{\R^2}S_v\bigl(
     W_v c_v(\cdot+v/\lambda)\mathcal T f
   \bigr)\,\dd v.
\end{aligned}
\]
The weight $W_v c_v(\cdot+v/\lambda)$ has $L^p$ norm at most
$C_N\langle v\rangle^{-N}\|W\|_p$, and its time-support is contained in a translate of $I$. Apply the assumed bound and the triangle inequality in $\mathfrak{S}^r$ to obtain \eqref{eq:spacetime-cutoff-strong}.
The argument applies first to bounded compactly supported weights;
approximation gives the assertion for general $L^p$ weights.

For the restricted weak assertion, the ideal property instead gives
\[
 \|\mathbf1_Ec_vS_v\mathcal T\|_{\mathfrak S^{r,\infty}}
 \lesssim_N\langle v\rangle^{-N}
       \|\mathbf1_{E-v/\lambda}\mathcal T\|_{\mathfrak S^{r,\infty}}.
\]
Translation of $E$ preserves both its measure and the length of the interval containing its
time-support. The triangle inequality in the equivalent Banach norm of
$\mathfrak S^{r,\infty}$ proves \eqref{eq:spacetime-cutoff-weak}.
\end{proof}

The bounds in Proposition~\ref{prop:common-resolvent-schatten} and
Remark~\ref{rem:fourier-cutoff-hilbert-schmidt}, together with
Lemma~\ref{lem:spacetime-cutoff}, will be used in the transverse and
tangential regions.

For the perturbation argument in the remaining tangential cases,
we also need inverses on a short interval with zero initial condition.
The following lemma gives an additional factor $|I|^{1/2}$ and
also allows a weighted version.

\begin{lemma}[Finite-interval inverses]\label{lem:common-volterra}
Let $I=[a,b]$ have length $\leq1$, and put
\[
 (G_If)(t)=\I\int_a^t e^{-(t-s)}U(t,s)f(s)\dd s.
\]
Assume \eqref{eq:common-cutoff-row-bounds} and \eqref{eq:common-extension-six}, and let $W\in L^3(I\times\R)$. If a real positive weight $m$
satisfies
$\int_I\|mU(t,a)f\|_2^2\dd t\lesssim\|f\|_2^2$, then
\begin{equation}\label{eq:common-volterra-six}
 \|WB G_I\|_{\mathfrak S^6}
 \lesssim|I|^{1/2}\nu^{1/6}\|W\|_3,
 \qquad
 \|WB G_Im\|_{\mathfrak S^6}
 \lesssim\nu^{1/6}\|W\|_3.
\end{equation}
\end{lemma}

\begin{proof}
Put $\mathfrak h=L^2(\R_x)$ and $\mathcal H_I=L^2(I;\mathfrak h)$.
Initially take $W$ bounded and compactly supported and $m$ bounded. Define
\[
 \mathcal A:\mathfrak h\to\mathcal H_I,\qquad
 (\mathcal Af)(t)
 =W(t)e^{-(t-a)}B(t)U(t,a)f,
\]
and
\[
 \mathcal C_m:\mathcal H_I\to\mathfrak h,\qquad
 \mathcal C_mF
 =\I\int_I e^{s-a}U(a,s)mF(s)\dd s.
\]
By the composition law of $U(t,s)$,
\[
 (\mathcal A\mathcal C_mF)(t)
 =\I W(t)B(t)\int_I
       e^{-(t-s)}U(t,s)mF(s)\dd s.
\]
Restricting this integral to $a<s<t$ gives $WB G_Im$.

By \eqref{eq:common-extension-six},
\[
 \|\mathcal A\|_{\mathfrak S^6(\mathfrak h,\mathcal H_I)}
 \lesssim\nu^{1/6}\|W\|_3.
\]
The assumed weighted estimate and duality give
$\|\mathcal C_m\|\lesssim1$; the exponential factors are uniformly
bounded since $|I|\leq1$. When $m$ is replaced by $1$, unitarity
of $U(t,s)$ gives
$\|\mathcal C_1\|\lesssim|I|^{1/2}$.
The Schatten ideal property therefore gives the required
bounds for $\mathcal A\mathcal C_m$ and
$\mathcal A\mathcal C_1$.
Since $\mathcal A$ is Hilbert--Schmidt by the proof of
Lemma~\ref{lem:common-extension-schatten}, so are both products. Thus
Theorem~\ref{thm:Gohberg-Krein} gives the same bounds after truncation to $s<t$.
For general $m$, replace it by $\min(m,R)$. The estimates are uniform in $R$
and the operators stabilize on inputs supported where $m$ is bounded.
Such inputs are dense, so the bounds follow by weak
compactness in $\mathfrak S^6$. Finally use density in $L^3$ for $W$.
\end{proof}

\section{Transverse region}\label{ss:transverse}

Here $t=x_2$ and $x=x_1$. Fix the positive root $a=a_{2,+}$ from
\eqref{eq:root-formulas}, and put $h=-a$, $H(t)=h^w(t)$.
Let $U(t,s)$ be the unitary propagator of $H(t)$. We use
\[
 L=D_t+H=D_t-a^w,\qquad R_L=(L-\I)^{-1},
\]
with the realization of Section~\ref{ss:operator-dyn}.

Choose fixed radii
\[
 0<r_0'<r_1'<r_2'<r_0
\]
so that the projection of $\supp\widetilde\Gamma$ onto the
$\xi$ axis is contained in $(-r_0'\lambda,r_0'\lambda)$.
Let $B(t)=b^w(t,x,D_x)$, where
\begin{equation}\label{eq:transverse-cutoff}
 \supp_\xi b\subset[-r_0'\lambda,r_0'\lambda],\qquad
 |\partial_x^k\partial_\xi^j b(t,x,\xi)|
 \leq C_{kj}\lambda^{-j}.
\end{equation}
Below, $(Bf)(t)=B(t)f(t)$.

\begin{proposition}\label{prop:transverse-resolvent}
Let $W\in L^{8/3}(\R^2)$ have its time support in an interval of
length~$\varepsilon$. For the cutoff $B$ in
\eqref{eq:transverse-cutoff}, we have
\begin{equation}\label{eq:transverse-strong-resolvent}
 \|WB R_L\|_{\mathfrak S^4}
 \lesssim\lambda^{1/4}\|W\|_{8/3}.
\end{equation}
For the enlarged transverse characteristic cutoff
$\widetilde\Gamma=\widetilde\chi_{\rm tra}$, we also have
\begin{align}\label{eq:transverse-strong-resolvent-fullspacetime}
\|W\widetilde\Gamma^wR_L\|_{\mathfrak S^4}
 \lesssim\lambda^{1/4}\|W\|_{8/3}.
\end{align}
The constants are uniform in $\lambda$ and the interval location.
\end{proposition}

\begin{proof}
Since $x$ is tangential to the boundary, reflection preserves smoothness
in this variable. Therefore,
\begin{equation}\label{eq:transverse-symbol}
 |\partial_x^k\partial_\xi^j a(t,x,\xi)|
 \lesssim_{kj}\lambda^{1-j},\qquad k,j\geq0,
\end{equation}
uniformly in $t$. For each fixed $\lambda$,
Lemma~\ref{lem:schwartz-continuity} applies to $h=-a$.
Thus the qualitative hypotheses of
Subsection~\ref{ss:rescaled-estimates} hold.

On $|\xi|\leq r_2'\lambda$, the root is
$a=\sqrt{\lambda^2-g^{11}_\lambda(x,t)\xi^2}$, and
\begin{equation}\label{eq:transverse-curvature}
 c\lambda^{-1}\leq h_{\xi\xi}
 =\frac{g^{11}_\lambda\lambda^2}
        {(\lambda^2-g^{11}_\lambda\xi^2)^{3/2}}
 \leq C\lambda^{-1}.
\end{equation}

Integration by parts in $\xi$ gives
\[
 |B(t)(x,y)|\lesssim_N
 \lambda\langle\lambda(x-y)\rangle^{-N}.
\]
Consequently,
\[
 \sup_t\|B(t)\|_{2\to2}\lesssim1,\qquad
 \sup_t\|B(t)\|_{2\to\infty}\lesssim\lambda^{1/2}.
\]

We verify the hypotheses of
Proposition~\ref{prop:common-resolvent-schatten}:
Suppose first that $s<t$ and
$\lambda^{-1}\leq\delta=t-s\leq\varepsilon$, and put
$r=\sqrt{\delta/\lambda}$. For $k+j\geq2$,
\[
 \delta r^{k-j}|\partial_x^k\partial_\xi^j h|
 \lesssim_{kj}\delta r^{k-j}\lambda^{1-j}
 =\delta^k(\lambda\delta)^{1-(k+j)/2}\lesssim1.
\]
Thus, for every fixed $M$ and every $J\subset[s,t]$,
\[
 \kappa_M^r(J)\lesssim_M |J|/\delta.
\]
A subdivision into a fixed number of intervals of equal length satisfies the
smallness condition in Proposition~\ref{prop:rescaled-packet-localization},
uniformly in $s,t$ and $\lambda$.
Moreover, $|\dot\Xi|\lesssim\lambda$, so rays starting in
$[-r_1'\lambda,r_1'\lambda]$ remain in
$[-r_2'\lambda,r_2'\lambda]$ when $\varepsilon$ is sufficiently small.
On these rays, \eqref{eq:transverse-symbol} gives
\[
 |h_{x\xi}|\lesssim1,\qquad |h_{xx}|\lesssim\lambda.
\]
Together with \eqref{eq:transverse-curvature},
Lemma~\ref{lem:common-separation} with $T=1$ and $\nu=\lambda$
therefore gives the required separation \eqref{eq:common-separation}.
The cutoff bounds \eqref{eq:common-cutoff-bounds} follow from
\eqref{eq:transverse-cutoff}, since $r\leq1$.
Proposition~\ref{prop:common-dispersion}, with
$\nu=\Lambda=\lambda$, now gives
\begin{equation}\label{eq:transverse-dispersion}
 \|B(t)U(t,s)B(s)^*\|_{1\to\infty}
 \lesssim\min\{\lambda,\lambda^{1/2}|t-s|^{-1/2}\},
 \qquad 0<|t-s|\leq\varepsilon.
\end{equation}
For $|t-s|<\lambda^{-1}$, the same bound follows from unitarity and the $L^2\to L^\infty$ estimate for the cutoffs $B$. Taking adjoints gives the case $t<s$. This concludes the verification.

The preceding estimates verify the hypotheses of
Proposition~\ref{prop:common-resolvent-schatten} on the given interval,
with $\nu=\Lambda=\lambda$. Hence
\begin{equation}\label{eq:transverse-two-schatten-bounds}
 \|WB R_L\|_{\mathfrak S^2}
 \lesssim\lambda^{1/2}\|W\|_2,
 \qquad
 \|WB R_L\|_{\mathfrak S^6}
 \lesssim\lambda^{1/6}\|W\|_3.
\end{equation}
Complex interpolation gives \eqref{eq:transverse-strong-resolvent}.
Alternatively, we can also use the real interpolation Theorem~\ref{thm: Marcinkiewicz interpolation}: The strong bounds in \eqref{eq:transverse-two-schatten-bounds}
imply the restricted weak bounds required by
that theorem.
Apply it on $I\times\R$ to the linear map
$W\mapsto WB R_L$, with
\[
 (p_0,q_0)=(2,2),\qquad
 (p_1,q_1)=(3,6),\qquad
 \theta=\frac34.
\]
The interpolated exponents are $p=8/3$ and $q=4$.
Since $p\leq q$, the strong conclusion of the theorem gives
\[
 \|WB R_L\|_{\mathfrak S^4}
 \lesssim
 (\lambda^{1/2})^{1/4}(\lambda^{1/6})^{3/4}
 \|W\|_{8/3}
 =\lambda^{1/4}\|W\|_{8/3}.
\]
Approximation by bounded compactly supported weights gives the
estimate for every $W\in L^{8/3}$ with the stated time support.

It remains to insert the spacetime cutoff $\widetilde\Gamma^w$.
Recall that $\widetilde\Gamma$ is independent of $(t,x)$.
Choose $B=\beta(D_x)$ satisfying \eqref{eq:transverse-cutoff}, with
$\beta=1$ on a neighborhood of the spatial-frequency projection of
$\supp\widetilde\Gamma$. Then
\begin{equation}\label{eq:transverse-full-cutoff}
 \widetilde\Gamma^wR_L=\widetilde\Gamma^wBR_L.
\end{equation}
The estimate just proved is uniform in the location
of the weight's time interval. Lemma~\ref{lem:spacetime-cutoff} therefore gives
\eqref{eq:transverse-strong-resolvent-fullspacetime}.
For $W=\mathbf1_E$, with $E$ contained in a sufficiently small fixed
ball, this proves \eqref{ineq: resolvent-first order-main}, since
$\|\mathbf1_E\|_{8/3}=|E|^{3/8}$ and
$\mathfrak S^4\subset\mathfrak S^{4,\infty}$.
\end{proof}

\section{Tangential region}\label{s:tangential}

In this section we prove \eqref{eq:three-local-resolvent-targets} for $\chi_{\rm tan}$.
Here $t=x_1$ and $x=x_2$. We use the angular decomposition of Smith--Sogge \cite{MR2316270}, adapted to the stationary setting considered here. Contrary to their approach, we do not use square functions for the wave equation, and we keep the stationary boundary problem in the original $(t,x)$ variables. 

Write $b_\lambda=(g^{11}_\lambda)^{-1/2}$. With $\psi_1$ from
\eqref{eq:root-formulas}, put
\begin{align}\label{def-flambda-klambda}
 f_\lambda(\xi)
 =\psi_1(\xi/\lambda)\sqrt{\lambda^2-\xi^2},
 \qquad
 k_\lambda(\xi)=\lambda\bigl(1-\psi_1(\xi/\lambda)\bigr),
\end{align}
where the product defining $f_\lambda$ is extended by zero
outside $|\xi|<\lambda$.
Thus the positive root already fixed in
Section~\ref{s:characteristic} is
$a=b_\lambda f_\lambda+k_\lambda$.
The characteristic cutoff $\widetilde\Gamma$ fixed in
Section~\ref{s:characteristic} is supported where
$|\xi|<\kappa\lambda$ for some fixed $\kappa<r_0$.
Since $\psi_1=1$ on $[-r_0,r_0]$, we have
\[
 f_\lambda(\xi)=\sqrt{\lambda^2-\xi^2},
 \qquad k_\lambda(\xi)=0
\]
on this support.

\subsection{Angular decomposition}\label{ss:angular-decomposition}
Let $\theta_0$ be dyadic with $\theta_0\asymp\lambda^{-1/3}$.
Decompose a cutoff equal to one on the required frequency support,
using real smooth cutoffs, as
\[
 \beta_{\rm tan}(\xi/\lambda)=\beta_0(\xi)+
 \sum_{\theta_0<\theta\leq1}
       (\beta_{\theta,+}(\xi)+\beta_{\theta,-}(\xi)).
\]
The bottom band, corresponding to $\beta_0$, has width $O(\lambda\theta_0)$; we will treat this case separately in Subsection \ref{ss:gliding}.

For all $\theta>\theta_0$, put $\Lambda=\lambda\theta$. The cutoffs $\beta_{\theta,\pm}$
are supported where $\pm\xi\asymp\lambda\theta$, with derivatives
$O((\lambda\theta)^{-j})$.
For each band choose an enlarged cutoff $\widetilde\beta_{\theta,\pm}$
equal to one near $\supp\beta_{\theta,\pm}$, and an interval
$J_{\theta,\pm}$ containing its support with margins $c\lambda\theta$.
Set
\[
 B_{\theta,\pm}=\beta_{\theta,\pm}(D_x),\qquad
 \widetilde B_{\theta,\pm}=\widetilde\beta_{\theta,\pm}(D_x).
\]
For
$\theta\leq1/32$, we may arrange
\[ \supp\beta_{\theta,+}\subset[\Lambda/2,2\Lambda],\quad
 \supp\widetilde\beta_{\theta,+}\subset[3\Lambda/8,5\Lambda/2],\quad
 J_{\theta,+}=[\Lambda/4,4\Lambda].
\]
For $\theta>1/32$, write
\[
 \supp\beta_{\theta,+}
 =[\xi_{\theta,\min},\xi_{\theta,\max}],
 \qquad
 c\lambda\leq\xi_{\theta,\min}
 <\xi_{\theta,\max}\leq\kappa\lambda,
\]
where $c>0$ is independent of $\lambda,\theta$ and
$\kappa<r_0$ is fixed as above.
Choose a fixed $c_*>0$ sufficiently small, so that
\begin{align}\label{eq:ximin-ximax}
[\xi_{\theta,\min}-3c_*\Lambda,\xi_{\theta,\max}+3c_*\Lambda]
 \subset(0,r_0\lambda).
\end{align}
This choice can be made uniformly in $\lambda,\theta$, since
$\xi_{\theta,\min}\gtrsim\Lambda$,
$\xi_{\theta,\max}\leq\kappa\lambda$ and $\kappa<r_0$.
Choose $\widetilde\beta_{\theta,+}=1$ near
$\supp\beta_{\theta,+}$, and
\[
 \supp\widetilde\beta_{\theta,+}
 \subset(\xi_{\theta,\min}-c_*\Lambda,
\xi_{\theta,\max}+c_*\Lambda),\quad
 J_{\theta,+}
 =[\xi_{\theta,\min}-2c_*\Lambda,
   \xi_{\theta,\max}+2c_*\Lambda].
\]
Thus the support of $\widetilde\beta_{\theta,+}$ has distance
at least $c_*\Lambda$ from the endpoints of $J_{\theta,+}$.

The enlarged cutoffs may be chosen with derivative bounds
\[
|\partial_\xi^j\widetilde\beta_{\theta,+}|
\lesssim_j\Lambda^{-j}.
\]
For negative bands, we use the reflected cutoffs and intervals.
We use reflection in the normal variable to reduce to the positive
angular bands. Indeed, $\mathcal Rf(t,x)=f(t,-x)$ sends
$\beta_{\theta,+}(D_x)$ to $\beta_{\theta,-}(D_x)$ and sends the
positive-root symbol to the one with coefficient $b_\lambda(t,-x)$.
The coefficient hypotheses and the relevant norms are unchanged.
It therefore suffices to prove the band estimates for
$\beta_{\theta,+}$, uniformly over this class of coefficients.
The positive root was fixed in Section~\ref{s:characteristic}; we use
$L=D_t-a^w$ and $R_L=(L-\I)^{-1}$ throughout this section.

We take $\lambda$ sufficiently large for the angular partition.
For $\lambda$ in a fixed bounded range, the Hilbert--Schmidt
identity \eqref{eq:tangential-hilbert-schmidt}, together with
$\mathfrak S^2\subset\mathfrak S^{4,\infty}$ and $|E|\leq1$,
gives \eqref{eq:tangential-angular-endpoint} directly.

The parameters used below are as follows.
\begin{center}
\renewcommand{\arraystretch}{1.15}
\begin{tabular}{@{}ll@{}}
\hline
Quantity & Meaning\\
\hline
$\theta_0\asymp\lambda^{-1/3}$ & Bottom angular scale\\
$\Lambda=\lambda\theta$ & Frequency band width\\
$|I|\leq\varepsilon\theta$ & Short time interval\\
\hline
\multicolumn{2}{@{}l@{}}{\emph{Packet scale for dispersion over time $\delta$}}\\
$r_\delta=\sqrt{\delta/\lambda}$ & Packet width\\
$K_\delta=r_\delta\Lambda=\theta\sqrt{\delta\lambda}$
 & Band width in units of $r_\delta^{-1}$\\
\hline
\multicolumn{2}{@{}l@{}}{\emph{Additional smoothing}}\\
$r_\theta=\sqrt{\theta/\lambda}$ & Smoothing and packet width\\
$K_\theta=r_\theta\Lambda=\sqrt{\lambda\theta^3}$
 & Band width in units of $r_\theta^{-1}$\\
$m^2=(\theta/r_\theta)\langle x/r_\theta\rangle^{-2}$
 & Squared crossing weight\\
\hline
\end{tabular}
\end{center}

\subsection{Gliding modes}\label{ss:gliding}
We start with the bottom bands, corresponding to $\beta_0$. As is customary in the literature, we refer to these as gliding modes.
\begin{proposition}\label{prop:gliding-resolvent}
Let $\beta_0$ be the bottom-band cutoff from
Subsection~\ref{ss:angular-decomposition}, and let
$\widetilde\Gamma=\widetilde\chi_{\rm tan}$.
For every $W\in L^{8/3}(\R^2)$, we have
\begin{equation}\label{eq:gliding-strong-four}
 \|W\beta_0(D_x)R_L\|_{\mathfrak S^4}
 \lesssim\lambda^{1/4}\|W\|_{8/3}.
\end{equation}
\begin{equation}\label{eq:gliding-full-cutoff}
 \|W\widetilde\Gamma^w\beta_0(D_x)R_L\|_{\mathfrak S^4}
 \lesssim\lambda^{1/4}\|W\|_{8/3}.
\end{equation}
The constants are independent of $\lambda$.
\end{proposition}

\begin{proof}
The Hilbert--Schmidt identity
\eqref{eq:tangential-hilbert-schmidt}, applied to
$B=\beta_0(D_x)$, gives
\begin{equation}\label{ineq:resolvent-bd-small-angular}
 \|W\beta_0(D_x)R_L\|_{\mathfrak S^2}
 \lesssim(\lambda\theta_0)^{1/2}\|W\|_2.
\end{equation}
On the other hand, $\|R_L\|\leq1$ and the uniform boundedness
of $\beta_0$ give
\[
 \|W\beta_0(D_x)R_L\|\lesssim\|W\|_\infty.
\]
Applying Theorem~\ref{thm: Marcinkiewicz interpolation}
to the linear map $W\mapsto W\beta_0(D_x)R_L$, with
$(p_0,q_0)=(\infty,\infty)$, $(p_1,q_1)=(2,2)$,
interpolation parameter $3/4$ and Lorentz index $8/3$, gives
\[
 \|W\beta_0(D_x)R_L\|_{\mathfrak S^{8/3}}
 \lesssim(\lambda\theta_0)^{3/8}\|W\|_{8/3}.
\]
Since $\theta_0\asymp\lambda^{-1/3}$ and
$\mathfrak S^{8/3}\subset\mathfrak S^4$, we obtain
\eqref{eq:gliding-strong-four}.
Lemma~\ref{lem:spacetime-cutoff} gives the same bound after insertion
of the full spacetime cutoff, proving \eqref{eq:gliding-full-cutoff}.
\end{proof}

\subsection{Additional smoothing}

For a positive band $\theta>\theta_0$, set
\begin{equation}\label{eq:tan-q}
 b_{\lambda,\theta}=S_{\sqrt{\lambda/\theta}}(D_x)b_\lambda,
 \qquad a_\theta=b_{\lambda,\theta}f_\lambda+k_\lambda.
\end{equation}
Here $S_s(D_x)$ denotes the multiplier with symbol $S(\xi/s)$,
where $S\in C_c^\infty(\R)$ is real and even and equals one near
zero. Only the normal variable is smoothed. The corresponding convolution kernel has spatial scale
\(r_\theta=\sqrt{\theta/\lambda}\). The following lemma gives the coefficient estimates needed below.

\begin{lemma}\label{lem:tan-coefficient-smoothing}
For $\theta_0<\theta\leq1$, the coefficient $b_\lambda$ satisfies
\begin{equation}\label{eq:tan-raw-coefficient}
 c\leq b_\lambda\leq C,\quad
 |(b_\lambda)_x|\lesssim c_0,\quad
 |(b_\lambda)_{xx}|\lesssim_N
       c_0(1+\lambda\langle\lambda x\rangle^{-N}).
\end{equation}
The additionally smoothed coefficient satisfies
\begin{gather}
 c\leq b_{\lambda,\theta}\leq C,\qquad
 \supp\mathcal F_x b_{\lambda,\theta}
       \subset[-C_b/r_\theta,C_b/r_\theta],
 \label{eq:tan-b-band}\\
 |(b_{\lambda,\theta})_x|\lesssim c_0,\label{eq:tan-b-first}\\
 |\partial_x^k b_{\lambda,\theta}|\lesssim_{k,N}c_0
    \bigl(r_\theta^{2-k}+r_\theta^{1-k}
                         \langle x/r_\theta\rangle^{-N}\bigr),
 \qquad k\geq2.\label{eq:tan-b-higher}
\end{gather}
For $d=b_\lambda-b_{\lambda,\theta}$, we have
\begin{equation}\label{eq:tan-smoothing-difference}
 |d|\lesssim_N c_0\bigl(r_\theta^2
           +r_\theta\langle x/r_\theta\rangle^{-N}\bigr),
 \qquad |d_x|\lesssim c_0.
\end{equation}
The constants are uniform in $t,\lambda,\theta$, with dependence on
$k,N$, the fixed smoothing cutoffs and the fixed constant $c$ in
$g_\lambda^{11}=\phi(D/(c\lambda))g^{11}$.
\end{lemma}

\begin{proof}
The even reflection of $g^{11}$ is smooth on each side of $x=0$.
Its second distributional normal derivative is
\[
 \partial_x^2g^{11}=R(t,x)+j(t)\delta_0(x),\qquad
 \|R\|_\infty+\|j\|_\infty\lesssim c_0,
\]
where $R$ is the piecewise second derivative and
$j(t)=\partial_xg^{11}(t,0+)-\partial_xg^{11}(t,0-)$.
Let $K=\mathcal F^{-1}\phi$ on $\R^2$.
The multiplier $\phi(D/(c\lambda))$ defining $g_\lambda^{11}$
has convolution kernel
\[
 K_\lambda(t,x)=(c\lambda)^2K(c\lambda t,c\lambda x).
\]
The convolution of $R$ with $K_\lambda$ is bounded by $Cc_0$.
For the singular part, integration in the tangential variable gives
\[
 \left|\int_\R K_\lambda(t-s,x)j(s)\dd s\right|
 \lesssim_N c_0(c\lambda)\langle c\lambda x\rangle^{-N}
 \lesssim_{N,c}c_0\lambda\langle\lambda x\rangle^{-N}.
\]
Consequently,
\[
 |\partial_x^2g_\lambda^{11}|
 \lesssim_N c_0(1+\lambda\langle\lambda x\rangle^{-N}),
 \qquad |\partial_xg_\lambda^{11}|\lesssim c_0.
\]
Also $\|g_\lambda^{11}-1\|_\infty\lesssim c_0$.
Taking $c_0$ small ensures uniform ellipticity. Since
$b_\lambda=(g_\lambda^{11})^{-1/2}$, the chain rule gives
\[
 (b_\lambda)_{xx}
 =-\tfrac12(g_\lambda^{11})^{-3/2}(g_\lambda^{11})_{xx}
  +\tfrac34(g_\lambda^{11})^{-5/2}
                         ((g_\lambda^{11})_x)^2.
\]
This proves \eqref{eq:tan-raw-coefficient}, as well as
$\|b_\lambda-1\|_\infty\lesssim c_0$.

For the remaining estimates put $s=\sqrt{\lambda/\theta}$, so that
$s=r_\theta^{-1}$ and $1\leq s\lesssim\lambda$.
Let $P_s(x)=sP(sx)$ be the convolution kernel of $S_s(D_x)$.
For every $k\geq2$,
\[
 \partial_x^k b_{\lambda,\theta}
 =(\partial_x^{k-2}P_s)*(b_\lambda)_{xx},
 \qquad
 |\partial_x^{k-2}P_s(x)|
 \lesssim_{k,M}s^{k-1}\langle sx\rangle^{-M}.
\]
Applying \eqref{eq:tan-raw-coefficient} with exponent $M$ therefore gives
\[
\begin{aligned}
 |\partial_x^k b_{\lambda,\theta}(t,x)|
 &\lesssim_{k,M}c_0
 \int_\R s^{k-1}\langle s(x-y)\rangle^{-M}
       \bigl(1+\lambda\langle\lambda y\rangle^{-M}\bigr)\dd y\\
 &\lesssim_{k,M}c_0\bigl(s^{k-2}+I_M(x)\bigr),
\end{aligned}
\]
where
\[
 I_M(x)=\int_\R s^{k-1}\langle s(x-y)\rangle^{-M}
                 \lambda\langle\lambda y\rangle^{-M}\dd y.
\]
To estimate this contribution from the boundary concentration,
use $s\lesssim\lambda$ to obtain
\[
 \langle sx\rangle^N
 \lesssim_N\langle s(x-y)\rangle^N
             \langle\lambda y\rangle^N.
\]
Hence, choosing $M>N+1$,
\[
\begin{aligned}
 \langle sx\rangle^N I_M(x)
 &\lesssim_N s^{k-1}
 \int_\R\langle s(x-y)\rangle^{N-M}
          \lambda\langle\lambda y\rangle^{N-M}\dd y\\
 &\leq s^{k-1}
 \int_\R\lambda\langle\lambda y\rangle^{N-M}\dd y
 \lesssim_{M,N}s^{k-1}.
\end{aligned}
\]
Consequently,
\[
 |\partial_x^k b_{\lambda,\theta}(t,x)|
 \lesssim_{k,N}c_0
 \bigl(s^{k-2}+s^{k-1}\langle sx\rangle^{-N}\bigr).
\]
Substituting $s=r_\theta^{-1}$ proves
\eqref{eq:tan-b-higher}.
The first-derivative bound follows from $\|P_s\|_1=\|P\|_1$,
and the Fourier-support assertion follows from the support of $S$.
Since $S_s(D_x)1=1$, we also have
$\|b_{\lambda,\theta}-1\|_\infty\lesssim c_0$.
This proves positivity for small~$c_0$ and hence
\eqref{eq:tan-b-band}--\eqref{eq:tan-b-first}.

Finally, define the kernel $J_s$ by
\[
 \widehat J_s(\xi)=-\frac{1-S(\xi/s)}{\xi^2}.
\]
The quotient vanishes near zero. At scale $s=1$, it and all its
frequency derivatives are integrable, so Fourier inversion and
integration by parts give
\[
 J_s(x)=s^{-1}J_1(sx),\qquad
 |J_s(x)|\lesssim_N s^{-1}\langle sx\rangle^{-N},\qquad
 \|J_s\|_1\lesssim s^{-2}.
\]
In the sense of tempered distributions,
\[
 d=(1-S_s(D_x))b_\lambda=J_s*(b_\lambda)_{xx}.
\]
The $x$-independent part of \eqref{eq:tan-raw-coefficient} contributes
$Cc_0s^{-2}$. The same convolution estimate as above bounds the
$x$-dependent part by $C_Nc_0s^{-1}\langle sx\rangle^{-N}$.
Finally,
$\|d_x\|_\infty\leq(1+\|P\|_1)\|(b_\lambda)_x\|_\infty
\lesssim c_0$. Substituting $s=r_\theta^{-1}$ proves
\eqref{eq:tan-smoothing-difference}.
\end{proof}

\subsection{Global extension}\label{ss:global-extension}
We construct a global extension $a_{\theta,e}$ of $a_\theta$
whose Hamiltonian $h_{\theta,e}=-a_{\theta,e}$ has normal velocity
$\dot X_{\theta,e}=\partial_\xi h_{\theta,e}$ of one sign and
magnitude comparable to $\theta$ throughout phase space.
Here $X_{\theta,e}$ denotes the normal coordinate of a Hamilton
trajectory, and $\partial_\xi h_{\theta,e}$ is evaluated along
that trajectory.
This bound will be used to control the integrals of coefficient
derivatives along Hamilton trajectories that occur in the
wave-packet estimates of Section~\ref{s:wave-packet-propagation}.
Each trajectory spends at most $O(r_\theta/\theta)$ in the
boundary layer $|x|\lesssim r_\theta$.
This crossing estimate will also be used to control the part of
the smoothing error concentrated near the boundary.

Take the positive root and a positive band with $\theta>\theta_0$ and
$\lambda\theta^3\gtrsim1$. Write
$B=B_{\theta,+}$ and $\widetilde B=\widetilde B_{\theta,+}$, as defined at the
beginning of this section. For $\theta\leq1/32$, choose
$0\leq\rho\leq1$ supported in $(1/8,8)$ and equal to one on
$[1/4,4]$, and put
\[
 \rho_\theta(\xi)=\rho(\xi/\Lambda),\qquad \xi_c=3\Lambda/2,\qquad \Lambda=\lambda\theta.
\]
For the upper bands, meaning $\theta>1/32$, choose
$\xi_c\in J_{\theta,+}$ and a smooth cutoff $0\leq\rho_\theta\leq1$
equal to one near $J_{\theta,+}$, with support in the interval
in \eqref{eq:ximin-ximax}. The distance from $J_{\theta,+}$ to
each endpoint of that interval is $c_*\Lambda$. We can therefore
choose this cutoff with
\[
 |\partial_\xi^j\rho_\theta|\lesssim_j\Lambda^{-j}.
\]
For all these bands, $\xi\asymp\Lambda$ on $\supp\rho_\theta$,
and this support lies in $0<\xi<r_0\lambda$.
With $f_\lambda$ from \eqref{def-flambda-klambda}, define
\begin{align}
 f_{\lambda,\theta}(\xi)
 &=f_\lambda(\xi_c)+\int_{\xi_c}^\xi
                   \rho_\theta(\eta)f_\lambda'(\eta)\dd\eta,
                   \label{eq:tan-g}\\
 k_{\lambda,\theta}(\xi)
 &=-\theta\int_{\xi_c}^\xi(1-\rho_\theta(\eta))\dd\eta,\nonumber\\
 a_{\theta,e}(t,x,\xi)
 &=b_{\lambda,\theta}(t,x)f_{\lambda,\theta}(\xi)
                   +k_{\lambda,\theta}(\xi),
                   \label{eq:tan-extension}
\end{align}
and put $h_{\theta,e}=-a_{\theta,e}$.

\begin{lemma}\label{lem:tan-extension-bounds}
The extension satisfies $a_{\theta,e}=a_\theta$ on $J_{\theta,+}$.
Globally in $(t,x,\xi)$,
\begin{align}
 c\theta\leq\partial_\xi h_{\theta,e}&\leq C\theta,
 &|\partial_x h_{\theta,e}|&\lesssim c_0\lambda,
                                      \label{eq:tan-crossing-speed}\\
 |f_{\lambda,\theta}|&\lesssim\lambda,
 &|\partial_\xi^j f_{\lambda,\theta}|
      &\lesssim_j\lambda\theta^2\Lambda^{-j},\quad j\geq1,
                                      \label{eq:tan-g-derivatives}\\
 &&|\partial_\xi^j k_{\lambda,\theta}|
      &\lesssim_j\lambda\theta^2\Lambda^{-j},\quad j\geq2.
                                      \label{eq:tan-ell-derivatives}
\end{align}
The constants are uniform over the bands and in $\lambda$.
\end{lemma}

\begin{proof}
Since $\rho_\theta=1$ on the interval joining $\xi_c$ to any
$\xi\in J_{\theta,+}$, the defining integrals give
$f_{\lambda,\theta}=f_\lambda$ and $k_{\lambda,\theta}=0$ there.
Also $k_\lambda=0$ on this interval, so $a_{\theta,e}=a_\theta$.

On $\supp\rho_\theta$ we have
$f_\lambda(\xi)=\sqrt{\lambda^2-\xi^2}$ and
$\xi\asymp\Lambda$, with $\xi<r_0\lambda$. Consequently,
\[
 -f_\lambda'(\xi)\asymp\theta,\qquad
 |\partial_\xi^j f_\lambda(\xi)|
       \lesssim_j\lambda\theta^2\Lambda^{-j},\quad j\geq1.
\]
Differentiating the defining integrals and using the derivative
bounds for $\rho_\theta$ proves the derivative estimates in
\eqref{eq:tan-g-derivatives}--\eqref{eq:tan-ell-derivatives}.
The integral defining $f_{\lambda,\theta}$ has absolute value
at most $C\theta\Lambda$, so $|f_{\lambda,\theta}|\lesssim\lambda$.
The bound for $\partial_x h_{\theta,e}$ now follows from
$|(b_{\lambda,\theta})_x|\lesssim c_0$.
Finally,
\[
 \partial_\xi h_{\theta,e}
 =-b_{\lambda,\theta}\rho_\theta(\xi)f_\lambda'(\xi)
        +\theta(1-\rho_\theta(\xi)).
\]
Both terms are nonnegative. Uniform positivity of
$b_{\lambda,\theta}$ and $-f_\lambda'\asymp\theta$ on
$\supp\rho_\theta$ show that their sum is comparable to $\theta$.
\end{proof}

\begin{lemma}\label{lem:tan-extension-propagator}
For fixed $\lambda,\theta$ and each $t\in\R$, the operator
$h_{\theta,e}^w(t)$ is self-adjoint on $L^2(\R_x)$
with domain $H^1(\R_x)$.
The family $h_{\theta,e}^w(t)$ generates a unique strongly
continuous unitary propagator $U_{\theta,e}(t,s)$.
For every compact time interval $I$, every $s\in I$ and
$f\in\mathcal S(\R)$,
\begin{equation}\label{eq:tan-schwartz-continuity}
 U_{\theta,e}(\cdot,s)f\in C(I;\mathcal S(\R)).
\end{equation}
The same Schwartz-continuity assertion holds for the propagator
$U(t,s)$ of $-a^w(t)$.
\end{lemma}

\begin{proof}
Put
\[
 H_0=\theta D_x,\qquad
 r_{\theta,e}(t,x,\xi)=h_{\theta,e}(t,x,\xi)-\theta\xi
=-b_{\lambda,\theta}f_{\lambda,\theta}
-\bigl(k_{\lambda,\theta}+\theta\xi\bigr).
\]
Both terms in $r_{\theta,e}$ are bounded: The function $f_{\lambda,\theta}$ is bounded, while $k_{\lambda,\theta}(\xi)+\theta\xi$ has derivative
$\theta\rho_\theta(\xi)$ of compact support and is therefore also bounded.
For fixed $\lambda,\theta$, the symbol $r_{\theta,e}$ is real,
all its $(x,\xi)$ derivatives are bounded, and these derivatives
depend continuously on $t$ in $L^\infty$ on compact time intervals.
By Proposition~\ref{prop: boundedness of order zero symbols}, $r_{\theta,e}^w(t)$ is bounded and self-adjoint. By the
Kato--Rellich theorem \cite[Theorem~X.12]{MR493420},
$h_{\theta,e}^w(t)=H_0+r_{\theta,e}^w(t)$ is self-adjoint on
$H^1(\R_x)$.

In the interaction representation relative to $H_0$, the generator is
\[
 \begin{gathered}
 e^{\I tH_0}r_{\theta,e}^w(t)e^{-\I tH_0}
       =\widetilde r_{\theta,e}^w(t),\\
 \widetilde r_{\theta,e}(t,x,\xi)
       =r_{\theta,e}(t,x+\theta t,\xi).
 \end{gathered}
\]
This is a bounded self-adjoint generator satisfying the hypotheses
of Proposition~\ref{prop.existence-propagator}.
Its unitary propagator $\widetilde U_{\theta,e}$ is therefore
constructed by the Dyson series; see also
\cite[Theorem~X.69]{MR493420}.
Conjugating back gives
\[
 U_{\theta,e}(t,s)
 =e^{-\I tH_0}\widetilde U_{\theta,e}(t,s)e^{\I sH_0}.
\]
The Dyson series converges on $H^1(\R_x)$, since
$[D_x,\widetilde r_{\theta,e}^w]
=-\I(\partial_x\widetilde r_{\theta,e})^w$ is bounded.
Differentiating the previous display therefore gives
\[
 \I\partial_tU_{\theta,e}(t,s)f
 =h_{\theta,e}^w(t)U_{\theta,e}(t,s)f,\quad f\in H^1.
\]
The interaction representation also gives uniqueness and the composition law.

The translated symbol $\widetilde r_{\theta,e}$ satisfies
Lemma~\ref{lem:schwartz-continuity}. Hence
$\widetilde U_{\theta,e}$ preserves $\mathcal S(\R)$ continuously.
Since $e^{-\I tH_0}$ is translation by $\theta t$, it also acts
continuously on $\mathcal S(\R)$, proving
\eqref{eq:tan-schwartz-continuity}.
All symbol bounds in this argument are for fixed $\lambda,\theta$.
The propagator $U(t,s)$ for $-a^w(t)$ has the same property
by Lemma~\ref{lem:schwartz-continuity}, applied to $h=-a$.
\end{proof}

\begin{lemma}\label{lem:tan-crossing}
Let $\chi_{\theta,e}$ be the Hamilton flow of $h_{\theta,e}$, and write
\[
 \chi_{\theta,e}(t,s)Z
 =\bigl(X_{\theta,e}(t;s,Z),\Xi_{\theta,e}(t;s,Z)\bigr).
\]
This flow exists globally. Every trajectory is strictly increasing
in its normal coordinate $X_{\theta,e}$, with
$c\theta\leq\dot X_{\theta,e}\leq C\theta$.
For every $\delta>0$ and $N>1$,
\begin{align}
 \int_s^{s+\delta}
       \langle X_{\theta,e}(\tau;s,Z)/r_\theta\rangle^{-N}\dd\tau
       &\lesssim_N\min\{\delta,r_\theta/\theta\},
                                      \label{eq:tan-layer-integral}\\
 \int_s^{s+\delta}
       |\partial_x^k b_{\lambda,\theta}
          (\tau,X_{\theta,e}(\tau;s,Z))|\dd\tau
       &\lesssim_k c_0r_\theta^{2-k}(\delta+\theta^{-1}),
       \qquad k\geq2.\label{eq:tan-bk-integral}
\end{align}
Here we recall $b_\lambda=(g^{11}_\lambda)^{-1/2}$ and $b_{\lambda,\theta}=S_{\sqrt{\lambda/\theta}}(D_x)b_\lambda$.
The constants are independent of the initial point $Z$, $s$, and
$\delta$. 
\end{lemma}

\begin{proof}
By \eqref{eq:tan-crossing-speed}, the Hamilton vector field
$(\partial_\xi h_{\theta,e},-\partial_x h_{\theta,e})$
is bounded for fixed $\lambda,\theta$, so its flow exists globally. The first bound there gives monotonicity, upper and lower bounds on the normal velocity $\dot X_{\theta,e}$.
Changing variables from $\tau$ to $X_{\theta,e}(\tau;s,Z)$ yields
\[
 \int_s^{s+\delta}
       \langle X_{\theta,e}(\tau;s,Z)/r_\theta\rangle^{-N}\dd\tau
 \lesssim\theta^{-1}\int_\R\langle x/r_\theta\rangle^{-N}\dd x
 \lesssim_N r_\theta/\theta.
\]
The integrand is also bounded by one, proving
\eqref{eq:tan-layer-integral}.
By \eqref{eq:tan-b-higher} and \eqref{eq:tan-layer-integral},
the second integral is at most
\[
 C_kc_0\left(r_\theta^{2-k}\delta
       +r_\theta^{1-k}\frac{r_\theta}{\theta}\right)
 =C_kc_0r_\theta^{2-k}(\delta+\theta^{-1}).
\]
This proves \eqref{eq:tan-bk-integral}.
\end{proof}

\begin{lemma}\label{lem:tan-integrated}
Let $I=[s,s+\delta]$, where $0<\delta\leq\varepsilon\theta$
and $0<\varepsilon\leq1$. Put
\[
 r_\delta=\sqrt{\delta/\lambda},\qquad K_\delta=r_\delta\Lambda=\theta\sqrt{\delta\lambda},
\]
and assume $K_\delta\geq1$.
For $h=h_{\theta,e}$, let $\kappa_M^{r_\delta}$ be defined by
\eqref{def-kappajrJ}. Then, for every fixed integer $M\geq2$
and every interval $J\subset I$,
\begin{equation}\label{eq:tan-kappa-bound}
 \kappa_M^{r_\delta}(J)
 \lesssim_M \frac{|J|}{\delta}+c_0\frac{\delta}{\theta}.
\end{equation}
The constants are uniform in $s,\lambda,\theta,\delta$.
\end{lemma}

\begin{proof}
All derivatives in the integrals below are evaluated along
Hamilton trajectories of $h_{\theta,e}$.

For pure frequency derivatives, the bounds for the extended
symbol give, for $2\leq j\leq M$,
\begin{equation}\label{eq:tan-pure-frequency}
 \sup_{\rm rays}\int_J
 r_\delta^{-j}|\partial_\xi^j h_{\theta,e}|\dd t
 \lesssim_j |J|r_\delta^{-j}\lambda\theta^2\Lambda^{-j}
 =\frac{|J|}{\delta}K_\delta^{2-j}.
\end{equation}
Since $K_\delta\geq1$, this is bounded by $C_j|J|/\delta$.

For pure spatial derivatives of order $k\geq2$,
\eqref{eq:tan-bk-integral} gives
\[
\begin{aligned}
 \sup_{\rm rays}\int_J
 r_\delta^k|\partial_x^k h_{\theta,e}|\dd t
 &\lesssim_k
 c_0\lambda r_\delta^k r_\theta^{2-k}
                  (\delta+\theta^{-1})\\
 &=c_0(\delta/\theta)^{k/2}(1+\theta\delta)
 \lesssim_k c_0\delta/\theta.
\end{aligned}
\]
Here we enlarged the integration interval to $I$ and used
$\delta/\theta\leq1$.
For $k\geq2$ and $j\geq1$, the estimate for
$\partial_x^k\partial_\xi^j h_{\theta,e}$ has the additional
factor $\theta^2K_\delta^{-j}\leq1$ after multiplication by
$r_\delta^{k-j}$.

It remains to consider $k=1$, $j\geq1$.
Using $|(b_{\lambda,\theta})_x|\lesssim c_0$ and the
frequency-derivative bounds gives
\[
 \sup_{\rm rays}\int_J
 r_\delta^{1-j}|\partial_x\partial_\xi^j h_{\theta,e}|\dd t
 \lesssim_j c_0\delta\theta K_\delta^{1-j}
 \lesssim_j c_0\delta/\theta.
\]
Consequently,
\begin{equation}\label{eq:tan-spatial-integrated}
 \sup_{\rm rays}\int_J
 r_\delta^{k-j}|\partial_x^k\partial_\xi^j h_{\theta,e}|\dd t
 \lesssim_M c_0\delta/\theta,
 \qquad k\geq1,\quad 2\leq k+j\leq M.
\end{equation}
Summing these estimates and
\eqref{eq:tan-pure-frequency} proves
\eqref{eq:tan-kappa-bound}.
\end{proof}

\begin{lemma}\label{lem:tan-extended-dispersion}
For sufficiently small $\varepsilon>0$, the propagator
$U_{\theta,e}(t,s)$ satisfies
\begin{equation}\label{eq:tan-extended-dispersion}
 \|B_1U_{\theta,e}(t,s)B_0^*\|_{1\to\infty}
 \lesssim\lambda\theta
       (1+\lambda\theta^2|t-s|)^{-1/2},
 \qquad |t-s|\leq\varepsilon\theta,
\end{equation}
where $B_0,B_1$ may each be
$B=\beta_{\theta,+}(D_x)$ or
$\widetilde B=\widetilde\beta_{\theta,+}(D_x)$.
The constant is uniform in $s,t,\lambda,\theta$ and over the bands.
\end{lemma}

\begin{proof}
It suffices to treat $s<t$; taking adjoints then treats $t<s$.
Put $\delta=t-s$, $I=[s,t]$ and
$r_\delta=\sqrt{\delta/\lambda}$, $K_\delta=r_\delta\Lambda$ as above.
Unitarity of $U_{\theta,e}(t,s)$ and Lemma \ref{lem:cutoff-operator-bounds} give
\eqref{eq:tan-extended-dispersion} when $K_\delta<1$, including
$t=s$ by the same cutoff bound.

Assume $K_\delta\geq1$.
 We check the hypotheses of Proposition~\ref{prop:common-dispersion}
with $\nu=\lambda$ and the bandwidth $\Lambda=\lambda\theta$.
Lemma~\ref{lem:tan-extension-propagator} gives the required
Schwartz continuity of the propagator. The qualitative symbol bounds of
Subsection~\ref{ss:rescaled-estimates} hold because the remainder $r_{\theta,e}$ and all its derivatives with respect
to $(x,\xi)$ are bounded for fixed $\lambda,\theta$.
For a fixed decay order $N\geq8$, subdivide $I$ into $M$ subintervals
of equal length. On each subinterval $J$, Lemma~\ref{lem:tan-integrated} gives
\[
 \kappa_2^{r_\delta}(J)\kappa_{4N}^{r_\delta}(J)
 \lesssim_N(M^{-1}+c_0\varepsilon)^2,
 \qquad
 \kappa_2^{r_\delta}(I)\lesssim1+c_0\varepsilon.
\]
Choosing $M$ sufficiently large and then $\varepsilon$
sufficiently small gives
\[
 \kappa_2^{r_\delta}(J)\kappa_{4N}^{r_\delta}(J)\leq\eta_N
\]
on each subinterval, while $\kappa_2^{r_\delta}(I)\leq K_0$
for a uniform constant $K_0$.
Thus the subdivision hypotheses \eqref{eq:subdivision-hypothesis} of
Proposition~\ref{prop:rescaled-packet-localization}, as required in
Proposition~\ref{prop:common-dispersion}, hold with $r=r_\delta$
and $M_0=M$, uniformly in $s,t,\lambda,\theta$.

By the support properties established in
Subsection~\ref{ss:angular-decomposition}, we may choose
frequency intervals
\[
 \supp\widetilde\beta_{\theta,+}
 \subset J_\xi\subset J_\xi^+\subset J_{\theta,+},
\]
of length $O(\Lambda)$, such that each endpoint of $J_\xi$
is separated from the corresponding endpoint of $J_\xi^+$
by a distance comparable to $\Lambda$, and likewise for
$J_\xi^+$ and $J_{\theta,+}$.
In particular, $J_\xi$ contains the frequency supports of
both $B$ and $\widetilde B$.

Hamilton's equation $\dot\Xi_{\theta,e}=-\partial_x h_{\theta,e}$
and \eqref{eq:tan-crossing-speed} give
\[
 |\Xi_{\theta,e}(\tau;s,z,\zeta)-\zeta|
 \leq Cc_0\lambda(\tau-s)
 \leq Cc_0\lambda\delta
 \leq Cc_0\varepsilon\Lambda,
 \qquad s\leq\tau\leq s+\delta.
\]
Since $J_\xi^+$ lies inside $J_{\theta,+}$ with margins
comparable to $\Lambda$, rays starting with
$\zeta\in J_\xi^+$ remain in $J_{\theta,+}$ throughout
$[s,s+\delta]$ when $c_0\varepsilon$ is sufficiently small.

On these rays,
\[
 h_{\theta,e}=-b_{\lambda,\theta}\sqrt{\lambda^2-\xi^2},
 \qquad
 c\lambda^{-1}\leq\partial_\xi^2h_{\theta,e}
                   \leq C\lambda^{-1},
 \qquad
 |\partial_x\partial_\xi h_{\theta,e}|\lesssim c_0\theta.
\]
Also \eqref{eq:tan-bk-integral} with $k=2$ gives
\[
 \int_s^t|\partial_x^2h_{\theta,e}
       (\tau,\chi_{\theta,e}(\tau,s)Z)|\dd\tau
 \lesssim c_0\lambda(\delta+\theta^{-1})
 \lesssim c_0\lambda/\theta.
\]
Lemma~\ref{lem:common-separation}, with $\nu=\lambda$,
$T=\theta$ and $\sigma=1$, now gives
\[
 \partial_\zeta X_{\theta,e}(t;s,z,\zeta)
 \geq c\delta/\lambda,
 \qquad z\in\R,\quad \zeta\in J_\xi^+.
\]
Thus the map $\zeta\mapsto X_{\theta,e}(t;s,z,\zeta)$ is
increasing on $J_\xi^+$ and satisfies the separation
condition \eqref{eq:common-separation}.
Finally, the Fourier cutoffs $B,\widetilde B$ satisfy
\eqref{eq:common-cutoff-bounds}, since their frequency derivatives
are $O_j(\Lambda^{-j})$ and their spatial derivatives vanish.
Proposition~\ref{prop:common-dispersion} now proves
\eqref{eq:tan-extended-dispersion}.
\end{proof}

\subsection{Weighted estimates}\label{ss:tan-weighted-estimates}

Fix $I=[a,b]$ with $|I|\leq\varepsilon\theta$, and put
\[
 m(x)=(\theta/r_\theta)^{1/2}\langle x/r_\theta\rangle^{-1},
 \qquad \mathcal H_I=L^2(I\times\R).
\]
We also set $T:=T_{r_\theta}$, where $T_r$ is the wave-packet
transform defined in \eqref{eq:scaled-packet-frame}.

\begin{lemma}\label{lem:tan-smoothing-scale-packets}
Fix an integer $N\geq8$. If $c_0,\varepsilon$ are sufficiently
small, then, uniformly for $s,t\in I$,
\begin{equation}\label{eq:tan-fixed-matrix}
 |(TU_{\theta,e}(t,s)T^*)(Z,W)|
 \lesssim_N
 \bigl(1+d_{r_\theta}(Z,\chi_{\theta,e}(t,s)W)\bigr)^{-N}.
\end{equation}
The distance $d_{r_\theta}$ is defined in
\eqref{eq:scaled-packet-frame}. The flow satisfies
\begin{equation}\label{eq:tan-flow-lipschitz}
 d_{r_\theta}(\chi_{\theta,e}(t,s)Z,\chi_{\theta,e}(t,s)W)
 \asymp d_{r_\theta}(Z,W).
\end{equation}
Moreover, for every initial point $Z$,
\begin{equation}\label{eq:tan-weight-ray}
 \int_I m(X_{\theta,e}(t;a,Z))^2\dd t\lesssim1.
\end{equation}
The constants are independent of $\lambda,\theta$, the interval
location and the initial points.
\end{lemma}

\begin{proof}
We apply Proposition~\ref{prop:rescaled-packet-localization} at packet
width $r=r_\theta$. Since
$K_\theta=r_\theta\Lambda=\sqrt{\lambda\theta^3}\gtrsim1$,
the pure frequency derivatives satisfy, for $j\geq2$,
\[
 \sup_{\rm rays}\int_I
 r_\theta^{-j}|\partial_\xi^j h_{\theta,e}|\dd t
 \lesssim_j |I|\lambda\theta^2K_\theta^{-j}
 \lesssim_j\varepsilon K_\theta^{2-j}
 \lesssim_j\varepsilon.
\]
For $k\geq2$, \eqref{eq:tan-bk-integral} gives
\[
 \sup_{\rm rays}\int_I
 r_\theta^k|\partial_x^k h_{\theta,e}|\dd t
 \lesssim_k c_0\lambda r_\theta^2(|I|+\theta^{-1})
 \lesssim_k c_0(1+\varepsilon\theta^2).
\]
Mixed derivatives with $k\geq2$ and $j\geq1$ have the additional
factor $\theta^2K_\theta^{-j}$, which is uniformly bounded at
any fixed order. For $k=1,j\geq1$, the bound is
$C_jc_0\varepsilon\theta^2K_\theta^{1-j}$.
Consequently, for every fixed $M$,
\[
 \kappa_M^{r_\theta}(I)\lesssim_M\varepsilon+c_0.
\]
Taking $M=4N$ and choosing $c_0,\varepsilon$ small verifies the
hypotheses of Proposition~\ref{prop:rescaled-packet-localization} with
$r=r_\theta$ and without subdivision of $I$. For any $s<t$ in $I$,
the same bounds hold on $[s,t]$, so the proposition gives
\eqref{eq:tan-fixed-matrix} for this pair of times.
Moreover, Lemma~\ref{lem:packet-flow-bilipschitz}, applied
in the rescaled coordinates of
Subsection~\ref{ss:rescaled-estimates}, gives
\eqref{eq:tan-flow-lipschitz}, since
$\kappa_2^{r_\theta}(I)$ is uniformly bounded.
Taking adjoints and using \eqref{eq:tan-flow-lipschitz}
gives \eqref{eq:tan-fixed-matrix} for $t<s$.
The case $t=s$ follows by continuity.
Finally, multiplying \eqref{eq:tan-layer-integral}, with $N=2$,
by $\theta/r_\theta$ proves \eqref{eq:tan-weight-ray}.
\end{proof}

For $I=[a,b]$, define
\[
 (G_If)(t)
 =\I\int_a^t e^{-(t-s)}U_{\theta,e}(t,s)f(s)\dd s,
 \qquad f\in\mathcal H_I,\quad t\in I.
\]
Thus $u=G_If$ solves
\[
 (D_t+h_{\theta,e}^w-\I)u=f,\qquad u(a)=0.
\]
This is the operator of Lemma~\ref{lem:common-volterra}
with $U=U_{\theta,e}$.

\begin{lemma}\label{lem:tan-weighted}
Uniformly in the parameters,
\begin{align}
 &\int_I\|mU_{\theta,e}(t,a)f\|_2^2\dd t\lesssim\|f\|_2^2,
                                    \label{eq:tan-homogeneous-smoothing}\\
& \|G_I\|\lesssim|I|,\quad
 \|mG_I\|+\|G_Im\|\lesssim|I|^{1/2},\quad
 \|mG_Im\|\lesssim1.\label{eq:tan-weighted-volterra}
\end{align}
\end{lemma}

\begin{proof}
The weight $m$ satisfies the hypotheses of
Lemma~\ref{lem:rescaled-weighted-estimates} at scale
$r=r_\theta$, with $k=1$.
By \eqref{eq:rescaled-weighted-norm} and
Corollary~\ref{cor:rescaled-weighted-schur}, applied with
$q(z,\zeta)=m(z)$,
\[
 \|mU_{\theta,e}(t,a)f\|_2^2
 \lesssim
 \int_{\R^2}
 m(X_{\theta,e}(t;a,W))^2|Tf(W)|^2\dd W.
\]
Integration in $t$, followed by \eqref{eq:tan-weight-ray}
and $T^*T=I$, gives
\[
 \int_I\|mU_{\theta,e}(t,a)f\|_2^2\dd t
 \lesssim\int_{\R^2}|Tf(W)|^2\dd W
 =\|f\|_2^2.
\]
This proves \eqref{eq:tan-homogeneous-smoothing}.

For the remaining bounds, let $p,q\in\{0,1\}$, with $m^0=1$. Using $T^*T=I$, write
\[
m^pU_{\theta,e}(t,s)m^q=T^*(Tm^pT^*)(TU_{\theta,e}(t,s)T^*)(Tm^qT^*)T,
\]
and denote the kernel of the product of the three operators in parentheses by $K_{p,q}(t,s;Z,W)$. Combining \eqref{eq:rescaled-weight-matrix} with
\eqref{eq:tan-fixed-matrix}, and using
\eqref{eq:tan-flow-lipschitz} to integrate the resulting
decaying kernels, gives
\[
 \left|K_{p,q}(t,s;Z,W)\right|
 \lesssim
 m(z)^pm(w)^q
 (1+d_{r_\theta}(Z,\chi_{\theta,e}(t,s)W))^{-4}.
\]
To use the trajectory estimate \eqref{eq:tan-weight-ray}, we pull
both phase variables back to time $a$. Write
\[
Z_t=\chi_{\theta,e}(t,a)Z,\qquad
W_s=\chi_{\theta,e}(s,a)W,
\]
and define
\[
 \widehat K_{p,q}(t,s;Z,W)
 =\I\mathbf1_{a<s<t<b}e^{-(t-s)}
       K_{p,q}(t,s;Z_t,W_s).
\]
Since the Hamilton flow preserves phase-space volume, the operator
with kernel $\widehat K_{p,q}$ is unitarily equivalent to
$Tm^pG_Im^qT^*$, where $T$ acts at each time.
The flow composition law and \eqref{eq:tan-flow-lipschitz} give
\begin{align}\label{eq:tan-weighted-phase-majorant}
|\widehat K_{p,q}(t,s;Z,W)|&\lesssim \mathbf1_{a<s<t<b}
 (1+d_{r_\theta}(Z,W))^{-4}\nonumber\\
&\times  m(X_{\theta,e}(t;a,Z))^p
 m(X_{\theta,e}(s;a,W))^q.
\end{align}
We have used $e^{-(t-s)}\leq1$ for $s<t$.
For fixed $Z,W$, Cauchy--Schwarz bounds the norm of the
corresponding operator on $L^2(I)$ by
\[
 C(1+d_{r_\theta}(Z,W))^{-4}
 \|m(X_{\theta,e}(\cdot;a,Z))^p\|_{L^2(I)}
 \|m(X_{\theta,e}(\cdot;a,W))^q\|_{L^2(I)}.
\]
By \eqref{eq:tan-weight-ray}, each $L^2(I)$ norm is bounded
uniformly when its exponent is $1$; when its exponent is $0$,
it is bounded by $|I|^{1/2}$.
The preceding bound is therefore at most
\[
 C|I|^{1-(p+q)/2}(1+d_{r_\theta}(Z,W))^{-4}.
\]
The integrals of $(1+d_{r_\theta}(Z,W))^{-4}$ in either variable $Z$ or $W$ are bounded independently of $r_\theta$ since the change of variables $(z,\zeta)\mapsto (r_\theta z,\zeta/r_\theta)$ has Jacobian $1$.
Schur's test in phase space and $T^*T=I$ consequently give
\[
 \|m^pG_Im^q\|_{\mathcal H_I\to\mathcal H_I}
 \lesssim |I|^{1-(p+q)/2}.
\]
Taking the four choices of $p,q$ proves
\eqref{eq:tan-weighted-volterra}.
\end{proof}

\begin{lemma}\label{lem:tan-extension-schatten}
For $W\in L^3(I\times\R)$, the cutoff
$\widetilde B=\widetilde\beta_{\theta,+}(D_x)$ satisfies
\begin{equation}\label{eq:tan-extension-six}
 \|W\widetilde B U_{\theta,e}(\cdot,a)\|
       _{\mathfrak S^6(L^2_x,\mathcal H_I)}
       \lesssim\lambda^{1/6}\|W\|_3.
\end{equation}
\begin{equation}\label{eq:tan-volterra-six}
\begin{aligned}
 \|W\widetilde B G_I\|_{\mathfrak S^6(\mathcal H_I)}
       &\lesssim|I|^{1/2}\lambda^{1/6}\|W\|_3,\\
 \|W\widetilde B G_Im\|_{\mathfrak S^6(\mathcal H_I)}
       &\lesssim\lambda^{1/6}\|W\|_3.
\end{aligned}
\end{equation}
The constants are uniform in $\lambda,\theta$ and the interval location.
\end{lemma}

\begin{proof}
Plancherel and Lemma~\ref{lem:cutoff-operator-bounds} give
\[
 \|\widetilde B\|_{2\to2}\lesssim1,\qquad
 \|\widetilde B\|_{2\to\infty}
 \lesssim\|\widetilde\beta_{\theta,+}\|_2
 \lesssim\Lambda^{1/2}.
\]
Here we use the uniform boundedness of
$\widetilde\beta_{\theta,+}$ and its support in an interval
of length $O(\Lambda)$.
Moreover, Lemma~\ref{lem:tan-extended-dispersion} gives,
for distinct $s,t\in I$,
\[
 \|\widetilde B U_{\theta,e}(t,s)\widetilde B^*\|_{1\to\infty}
 \lesssim
 \lambda\theta(1+\lambda\theta^2|t-s|)^{-1/2}
 \leq\lambda^{1/2}|t-s|^{-1/2}.
\]
Thus Lemma~\ref{lem:common-extension-schatten} applies with
$B(t)=\widetilde B$ and $\nu=\lambda$, proving
\eqref{eq:tan-extension-six}.

The cutoff bounds above, \eqref{eq:tan-extension-six},
the weighted estimate \eqref{eq:tan-homogeneous-smoothing}
and $|I|\leq1$ verify the assumptions of
Lemma~\ref{lem:common-volterra}, with
$U=U_{\theta,e}$, $B=\widetilde B$ and $\nu=\lambda$.
This proves \eqref{eq:tan-volterra-six}.

All constants used above are uniform in $\lambda,\theta$
and the interval location.
\end{proof}

\subsection{Smoothing error}

Recall from Subsection~\ref{ss:global-extension}, especially
Lemma~\ref{lem:tan-extension-bounds}, that
$a_{\theta,e}=b_{\lambda,\theta}f_{\lambda,\theta}+k_{\lambda,\theta}$
and $a_{\theta,e}=a_\theta$ on $J_{\theta,+}$.
We also define the extension with the original coefficient,
\[
 a_e=b_\lambda f_{\lambda,\theta}+k_{\lambda,\theta}.
\]
Thus $a_e=a$ on $J_{\theta,+}$ and
$a_e-a_{\theta,e}=(b_\lambda-b_{\lambda,\theta})f_{\lambda,\theta}$.
We will use the following elementary quantization estimate.

\begin{lemma}\label{lem:quantization-bound}
Let $I\subset\R$ be an interval, and let $c=c(t,x)$ be
bounded and smooth in $x$, with
$\|\partial_xc\|_{L^\infty(I\times\R)}<\infty$.
Let $\varphi\in C^\infty(\R)\cap L^\infty(\R)$ be a Fourier multiplier, and put
$k_\varphi=\mathcal F^{-1}\varphi$.
Suppose that \(q_\varphi(z):=zk_\varphi(z)\in L^1(\R)\),
where the product is understood in the sense of tempered distributions. Then
\begin{equation}\label{eq:tan-quantization-bound}
 \|(c\varphi)^w-c\varphi(D_x)\|_{\mathcal B(L^2(I\times\R))}
 \leq\tfrac12\|\partial_xc\|_\infty
       \int_\R|q_\varphi(z)|\dd z.
\end{equation}
Here the symbol being quantized is $c(t,x)\varphi(\xi)$, with $t$ considered fixed.
\end{lemma}

\begin{proof}
For fixed $t$, the kernel of the difference can be written as
\[
 K_t(x,y)
 =\frac{c(t,(x+y)/2)-c(t,x)}{x-y}
   q_\varphi(x-y),
\]
where the quotient is extended continuously to the diagonal.
The mean value theorem gives
\[
 |K_t(x,y)|
 \leq\tfrac12\|\partial_xc\|_\infty
       |q_\varphi(x-y)|.
\]
Schur's test proves the bound on $L^2(\R_x)$ uniformly
in $t$. Integration in $t$ proves the claimed bound
\eqref{eq:tan-quantization-bound}.
\end{proof}

For the multiplier symbols used below, we have
 \begin{equation}\label{eq:tan-kernel-moments}
 \int|zk_{f_\lambda}(z)|\dd z\lesssim1,\quad
 \int|zk_{f_{\lambda,\theta}}(z)|\dd z\lesssim\theta,\quad
 \int|zk_{\beta_{\theta,+}}(z)|\dd z\lesssim\Lambda^{-1}.
\end{equation}
These estimates follow from
\[
 zk_\varphi=\I\mathcal F^{-1}(\varphi')
\]
and scaling. Indeed, the rescaled functions
$f_\lambda'(\lambda\,\cdot)$,
$\theta^{-1}f_{\lambda,\theta}'(\Lambda\,\cdot)$
and $\partial_\eta[\beta_{\theta,+}(\Lambda\eta)]$ have uniformly bounded derivatives and supports
in fixed compact intervals.

\begin{lemma}\label{lem:tan-error-factor}
The difference $E=(a_e-a_{\theta,e})^w$ factors on $\mathcal H_I$ as
\begin{equation}\label{eq:tan-error-factor}
 E=E_0+c_0m\mathcal Q_\theta m,\qquad \|E_0\|+\|\mathcal Q_\theta\|\lesssim1.
\end{equation}

For $B=\beta_{\theta,+}(D_x)$, we also have
\begin{equation}\label{eq:tan-leakage-commutator}
 \|(a-a_e)^wB\|\lesssim1,\qquad
 \|[a^w,B]\|\lesssim\theta^{-1}.
\end{equation}
\end{lemma}

\begin{proof}
Recall that
\[
 d=b_\lambda-b_{\lambda,\theta},\qquad
 E=(d f_{\lambda,\theta})^w.
\]
All operator estimates below hold on $L^2(\R_x)$ uniformly
in $t$, and hence also on $\mathcal H_I$.

By Lemma~\ref{lem:quantization-bound},
\eqref{eq:tan-smoothing-difference} and
\eqref{eq:tan-kernel-moments},
\[
 E=d f_{\lambda,\theta}(D_x)+E_w,
 \qquad
 \|E_w\|
 \lesssim\|d_x\|_\infty
          \int_\R|zk_{f_{\lambda,\theta}}(z)|\dd z
 \lesssim c_0\theta.
\]
To separate the two contributions in
\eqref{eq:tan-smoothing-difference}, define
\[
 d_{\rm reg}
 =\frac{r_\theta^2}
        {r_\theta^2+r_\theta\langle x/r_\theta\rangle^{-2}}\,d,
 \qquad
 d_{\rm bd}=d-d_{\rm reg}.
\]
Applying \eqref{eq:tan-smoothing-difference} with $N=2$ gives
\[
 |d_{\rm reg}|\lesssim c_0r_\theta^2,\qquad
 |d_{\rm bd}|
 \lesssim c_0r_\theta\langle x/r_\theta\rangle^{-2}
 =c_0\lambda^{-1}m^2.
\]
Set
\[
 E_0=d_{\rm reg}f_{\lambda,\theta}(D_x)+E_w.
\]
Since $\|f_{\lambda,\theta}\|_\infty\lesssim\lambda$
and $\lambda r_\theta^2=\theta$, we obtain
\[
 \|E_0\|\lesssim c_0\lambda r_\theta^2+c_0\theta
 \lesssim c_0\theta.
\]

We next factor the remaining term
$d_{\rm bd}f_{\lambda,\theta}(D_x)$ through $m$.
The definition $m(x)=(\theta/r_\theta)^{1/2}\langle x/r_\theta\rangle^{-1}$ gives
\[
 \left|\frac{m(x)}{m(y)}-1\right|
 =\left|
   \frac{\langle y/r_\theta\rangle}
        {\langle x/r_\theta\rangle}-1
  \right|
 \leq\frac{|x-y|}{r_\theta}.
\]
The difference
\[
 m f_{\lambda,\theta}(D_x)m^{-1}
       -f_{\lambda,\theta}(D_x)
\]
is initially defined on $C_c^\infty(\R)$, since $m^{-1}$ is
unbounded. It has kernel
\[
 \left(\frac{m(x)}{m(y)}-1\right)
 k_{f_{\lambda,\theta}}(x-y).
\]
Schur's test and \eqref{eq:tan-kernel-moments} therefore give
\[
 \|m f_{\lambda,\theta}(D_x)m^{-1}\|
 \lesssim
 \lambda+r_\theta^{-1}
          \int_\R|zk_{f_{\lambda,\theta}}(z)|\dd z
 \lesssim\lambda+\theta/r_\theta
 \lesssim\lambda.
\]
Here we used $\theta/r_\theta=\lambda r_\theta\leq\lambda$.
Thus $m f_{\lambda,\theta}(D_x)m^{-1}$ has a unique bounded
extension to $L^2(\R_x)$, which we use in the following definition.
Consequently, the operator
\[
 \mathcal Q_\theta=\frac{d_{\rm bd}}{c_0m^2}\,
      m f_{\lambda,\theta}(D_x)m^{-1}
\]
is bounded uniformly, because
\[
 \left\|\frac{d_{\rm bd}}{c_0m^2}\right\|_\infty
 \lesssim\lambda^{-1}.
\]
Moreover, first on $C_c^\infty(\R)$ and then by continuity on
$L^2(\R_x)$,
\[
 c_0m\mathcal Q_\theta m=d_{\rm bd}f_{\lambda,\theta}(D_x).
\]
Together with the definition of $E_0$, this proves
\eqref{eq:tan-error-factor}.

For the first estimate in \eqref{eq:tan-leakage-commutator},
the support properties in
Subsection~\ref{ss:angular-decomposition} give
\[
 (f_\lambda-f_{\lambda,\theta})\beta_{\theta,+}=0,
 \qquad
 (k_\lambda-k_{\lambda,\theta})\beta_{\theta,+}=0.
\]
Thus
\[
 (a-a_e)^wB
 =
 \left[
  \bigl(b_\lambda(f_\lambda-f_{\lambda,\theta})\bigr)^w
  -b_\lambda(f_\lambda-f_{\lambda,\theta})(D_x)
 \right]B.
\]
Lemma~\ref{lem:quantization-bound} and
\eqref{eq:tan-kernel-moments} imply
\[
 \|(a-a_e)^wB\|
 \lesssim
 \|(b_\lambda)_x\|_\infty
 \left(
  \int_\R|zk_{f_\lambda}(z)|\dd z
  +\int_\R|zk_{f_{\lambda,\theta}}(z)|\dd z
 \right)
 \lesssim c_0.
\]
Lemma~\ref{lem:quantization-bound}, applied with
$c=b_\lambda$ and $\varphi=f_\lambda$, gives
\[
 a^w=b_\lambda f_\lambda(D_x)+k_\lambda(D_x)+E_a,
 \qquad \|E_a\|\lesssim c_0.
\]
Since Fourier multipliers commute,
\[
 [a^w,B]=[b_\lambda,B]f_\lambda(D_x)+[E_a,B].
\]
The kernel of $[b_\lambda,B]$ is
\[
 (b_\lambda(t,x)-b_\lambda(t,y))
 k_{\beta_{\theta,+}}(x-y).
\]
The mean value theorem, Schur's test and the third bound in \eqref{eq:tan-kernel-moments} give
\[
 \|[b_\lambda,B]\|
 \lesssim\|(b_\lambda)_x\|_\infty\Lambda^{-1}
 \lesssim c_0\Lambda^{-1}.
\]
Hence
\[
 \|[a^w,B]\|
 \lesssim c_0\Lambda^{-1}\lambda+c_0
 \lesssim\theta^{-1},
\]
which completes the proof of
\eqref{eq:tan-leakage-commutator}.
\end{proof}

\subsection{Resolvent estimates for $D_t-a_e^w$}
Fix $\theta>\theta_0$ and use the positive-band cutoffs
\[
 B=\beta_{\theta,+}(D_x),\qquad
 \widetilde B=\widetilde\beta_{\theta,+}(D_x),\qquad
 \widetilde B B=B
\]
from Subsection~\ref{ss:angular-decomposition}.
Recall that $L=D_t-a^w$ is the original first-order operator on
$\Hc=L^2(\R^2)$, and $R_L=(L-\I)^{-1}$.
The extensions $a_e$ and $a_{\theta,e}$ use the original and the
additionally smoothed coefficient, respectively. We keep the notation $G_I$ for
the zero-initial-condition inverse of $D_t-a_{\theta,e}^w-\I$ on
$\mathcal H_I=L^2(I\times\R)$, and we will construct the corresponding
inverse $S_I$ for $D_t-a_e^w-\I$.

\begin{proposition}\label{prop:tangential-local-resolvent}
Let $W\in L^3(\R^2)$. If the time projection of $\supp W$ is
contained in an interval of length $\varepsilon\theta/2$, then
\begin{equation}\label{eq:tangential-local-six}
 \|WB R_L\|_{\mathfrak S^6}
 \lesssim\lambda^{1/6}\|W\|_3.
\end{equation}
The constant is uniform in $\lambda,\theta$ and the interval location.
\end{proposition}

\begin{lemma}\label{lem:tan-perturbed-inverse}
Let $I=[a,b]$ with $|I|\leq\varepsilon\theta$. The operator
$D_t-a_e^w-\I$, with zero initial condition, has inverse
\begin{equation}\label{eq:tan-perturbed-volterra}
 (S_IF)(t)=\I\int_a^t e^{-(t-s)}V_e(t,s)F(s)\dd s,
 \qquad F\in\mathcal H_I,
\end{equation}
where $V_e(t,s)$ is the unitary propagator with generator
$-a_e^w(t)$. If $c_0$ is sufficiently small, then
\begin{equation}\label{eq:tan-perturbed-energy}
 \|S_I\|_{\mathcal B(\mathcal H_I)}\leq |I|,
\end{equation}
\begin{equation}\label{eq:tan-perturbed-weighted}
 \|mS_I\|_{\mathcal B(\mathcal H_I)}\lesssim |I|^{1/2}.
\end{equation}
Moreover, for $W\in L^3(I\times\R)$,
\begin{equation}\label{eq:tangential-local-factor}
 \|W\widetilde B S_I\|_{\mathfrak S^6(\mathcal H_I)}
 \lesssim\theta^{1/2}\lambda^{1/6}\|W\|_3.
\end{equation}
The constants are uniform in $\lambda,\theta$ and the interval location.

\end{lemma}

\begin{proof}
The operator $a_e^w$, like $a_{\theta,e}^w$, is $-\theta D_x$
plus a bounded self-adjoint operator, with domain $H^1(\R)$
for each fixed $\lambda,\theta$. The interaction representation of
Lemma~\ref{lem:tan-extension-propagator} therefore constructs
$V_e(t,s)$. We use the closed realization of $D_t-a_e^w-\I$
obtained by conjugating $D_t-\I$ on
$\{g\in H^1(I;L^2_x):g(a)=0\}$ by
$g(t)\mapsto V_e(t,a)g(t)$. Its inverse is
\eqref{eq:tan-perturbed-volterra}. Unitarity and Young's inequality give
\[
 \|S_IF\|_{\mathcal H_I}
 \leq\left(\int_0^{|I|}e^{-r}\dd r\right)\|F\|_{\mathcal H_I}
 \leq |I|\|F\|_{\mathcal H_I},
\]
which proves \eqref{eq:tan-perturbed-energy}.

By Lemma~\ref{lem:tan-error-factor},
$E=(a_e-a_{\theta,e})^w=E_0+c_0m\mathcal Q_\theta m$. Both generators have spatial domain $H^1(\R_x)$.
Their difference extends to a bounded operator on $\mathcal H_I$:
indeed, $\|E_0\|\lesssim c_0\theta$,
$\|\mathcal Q_\theta\|\lesssim1$ and
$\|m\|_\infty^2=\theta/r_\theta=\sqrt{\lambda\theta}$ give
\[
 \|E\|\lesssim c_0\bigl(\theta+\sqrt{\lambda\theta}\bigr).
\]
This norm is finite for each fixed $\lambda,\theta$; the uniform
weighted estimates will follow by absorption below.
Thus Duhamel's formula, first on smooth data and then by density, gives
\begin{equation}\label{eq:tan-perturbed-duhamel}
 S_I=G_I+G_IE_0S_I+c_0G_Im\mathcal Q_\theta mS_I.
\end{equation}
Multiplying on the left by $m$ and using
\eqref{eq:tan-weighted-volterra} and
\eqref{eq:tan-perturbed-energy}, we obtain
\[
 \|mS_I\|\leq C|I|^{1/2}(1+|I|)+Cc_0\|mS_I\|.
\]
Since $m$ is bounded for each fixed parameter, the left side is
finite. Taking $c_0$ sufficiently small and using $|I|\leq1$
proves \eqref{eq:tan-perturbed-weighted}.

For bounded $W$, multiplying \eqref{eq:tan-perturbed-duhamel}
on the left by $W\widetilde B$ gives
\[
 W\widetilde B S_I
 =W\widetilde B G_I(1+E_0S_I)
  +c_0W\widetilde B G_Im\mathcal Q_\theta mS_I.
\]
By the Schatten ideal property, \eqref{eq:tan-volterra-six} and
\eqref{eq:tan-perturbed-weighted},
\[
 \|W\widetilde B S_I\|_{\mathfrak S^6}
 \lesssim\lambda^{1/6}\|W\|_3
 \bigl(|I|^{1/2}(1+|I|)+c_0|I|^{1/2}\bigr).
\]
Since $|I|\leq\varepsilon\theta$, this proves
\eqref{eq:tangential-local-factor}. General $L^3$ weights follow
by truncation and the same estimate applied to differences.
\end{proof}

\begin{lemma}\label{lem:tan-localization}
Let $v,f\in\mathcal H_I$ satisfy $(D_t-a^w-\I)v=f$ on $I$.
Choose $\chi\in C_c^\infty(I)$ with
$\|\chi\|_\infty\lesssim1$ and $|\chi'|\lesssim\theta^{-1}$,
and put $w=\chi Bv$.  Then
\begin{equation}\label{eq:tan-localized-equation}
 \begin{aligned}
 (D_t-a_e^w-\I)w&=F,\\
 F&=\chi Bf+[D_t-a^w,\chi B]v+\chi(a-a_e)^wBv,
 \end{aligned}
\end{equation}
with
\begin{equation}\label{eq:tan-forcing-bound}
 \|F\|_{\mathcal H_I}
 \lesssim\|f\|_{\mathcal H_I}
       +\theta^{-1}\|v\|_{\mathcal H_I}.
\end{equation}
Moreover,
\begin{equation}\label{eq:tan-physical-resolvent-identity}
 w=S_IF.
\end{equation}
\end{lemma}

\begin{proof}
Since $a^w(t)$ is bounded for fixed $\lambda$, the equation for $v$
implies $v\in H^1(I;L^2_x)$. Also $B$ has compact frequency support,
so $w\in L^2(I;H^1_x)$. Direct computation gives
\eqref{eq:tan-localized-equation}. The identity
\[
 [D_t-a^w,\chi B]=-\I\chi'B-\chi[a^w,B]
\]
and \eqref{eq:tan-leakage-commutator} give
\eqref{eq:tan-forcing-bound}. Since $\chi$ vanishes near $a$,
$w$ has zero initial condition $w(a)=0$, and Lemma~\ref{lem:tan-perturbed-inverse}
gives \eqref{eq:tan-physical-resolvent-identity}.
\end{proof}

\begin{proof}[Proof of Proposition~\ref{prop:tangential-local-resolvent}]
Let \(J\) be an interval of length \(\varepsilon\theta/2\) containing the time projection of \(\supp W\), and let \(I\) be the concentric interval of length \(\varepsilon\theta\). Choose \(\chi\in C_c^\infty(I)\) such that \(\chi=1\) on \(J\) and \(|\chi'|\lesssim\theta^{-1}\). For $v=R_Lf$, we have $(L-\I)v=f$, and the energy estimate
\eqref{ineq: energy estimate} gives
\[
 \|v\|_{\mathcal H_I}\lesssim\theta^{1/2}\|f\|_2.
\]
Thus Lemma~\ref{lem:tan-localization} gives
\[
 \|F\|_{\mathcal H_I}
 \lesssim\|f\|_2+\theta^{-1}\|v\|_{\mathcal H_I}
 \lesssim\theta^{-1/2}\|f\|_2.
\]
The dependence of $F$ on $f$ is linear. Since
$\widetilde B B=B$ and $\chi=1$ on $\supp W$, we have
\[
 WB R_Lf=Ww=W\widetilde B S_IF.
\]
The Schatten ideal property and \eqref{eq:tangential-local-factor}
therefore prove \eqref{eq:tangential-local-six}.
\end{proof}

\subsection{Summation over intervals and angles}

We combine the short-interval estimates \eqref{eq:tangential-local-six} and sum over all angles $\theta$
to obtain the following endpoint estimate, thus proving \eqref{eq:three-local-resolvent-targets} for $\chi_{\rm tan}$. 

\begin{proposition}[Angular endpoint]\label{prop:bourgain-interpolation}
If $|E|\leq1$ and the time projection of $E$ is contained in an
interval of fixed length, then
\begin{equation}\label{eq:tangential-angular-endpoint}
 \|\mathbf1_E\beta_{\rm tan}(D_x/\lambda)R_L\|_{\mathfrak S^{4,\infty}}
       \lesssim\lambda^{1/4}|E|^{3/8}.
\end{equation}
Moreover, if $\widetilde\Gamma=\widetilde\chi_{\rm tan}$
is the enlarged characteristic cutoff fixed at the beginning of
Section~\ref{s:characteristic}, then
\begin{align}\label{eq:tangential-angular-endpoint-full-cutoff}
 \|\mathbf1_E\widetilde\Gamma^wR_L\|_{\mathfrak S^{4,\infty}}
       \lesssim\lambda^{1/4}|E|^{3/8}.
\end{align}
\end{proposition}

\begin{lemma}\label{lem:tangential-interval-sum}
Let $\theta>\theta_0$, and let the time support of $W$ be contained
in an interval of fixed length. Then
\begin{equation}\label{ineq:resolvent-bd-angular}
 \|WB_{\theta,+} R_L\|_{\mathfrak S^6}
       \lesssim\lambda^{1/6}\theta^{-1/6}\|W\|_3,
 \qquad
 \|WB_{\theta,+} R_L\|_{\mathfrak S^2}
       \lesssim(\lambda\theta)^{1/2}\|W\|_2.
\end{equation}
The first estimate holds for $W\in L^3$, the second for $W\in L^2$,
with constants uniform in $\lambda,\theta$ and the interval location.
\end{lemma}

\begin{proof}
Write $B=B_{\theta,+}$. Suppose the time projection of $\supp W$ is contained in a fixed bounded
interval. Partition it into $N\lesssim\theta^{-1}$ disjoint intervals
$I_k$ of length at most $\varepsilon\theta/2$, and put
$W_k=\mathbf1_{I_k}W$, $T_k=W_kB R_L$.
The ranges are orthogonal, so $T_j^*T_k=0$ for $j\ne k$ and
\begin{equation}\label{eq:tangential-time-sum}
 \Big\|\sum_kT_k\Big\|_{\mathfrak S^6}^2
 =\Big\|\sum_kT_k^*T_k\Big\|_{\mathfrak S^3}
 \leq\sum_k\|T_k\|_{\mathfrak S^6}^2.
\end{equation}
By Proposition~\ref{prop:tangential-local-resolvent},
$\|T_k\|_{\mathfrak S^6}\lesssim\lambda^{1/6}\|W_k\|_3$.
Since $\sum_k\|W_k\|_3^2\leq N^{1/3}\|W\|_3^2$, this proves the
first bound in \eqref{ineq:resolvent-bd-angular}. The second follows
directly from \eqref{eq:tangential-hilbert-schmidt}.
\end{proof}

\begin{lemma}\label{lem:tangential-dyadic-sum}
For measurable $E$ as in Proposition~\ref{prop:bourgain-interpolation},
\[
 \left\|\sum_{\theta>\theta_0}\mathbf1_E B_{\theta,+}R_L\right\|_{\mathfrak S^{4,\infty}}
 \lesssim\lambda^{1/4}|E|^{3/8}.
\]
\end{lemma}

\begin{proof}

Put $T_\theta=\mathbf1_E B_{\theta,+}R_L$ for $\theta>\theta_0$.
Equation~\eqref{ineq:resolvent-bd-angular} implies
\[
 s_n(T_\theta)\lesssim\min\{
 n^{-1/6}\lambda^{1/6}\theta^{-1/6}|E|^{1/3},
 n^{-1/2}\lambda^{1/2}\theta^{1/2}|E|^{1/2}\}.
\]
The terms agree at
$\theta_*=n^{1/2}\lambda^{-1/2}|E|^{-1/4}$.
Extend the positive dyadic sum to all scales and sum the two geometric
tails to obtain
$\sum_\theta s_n(T_\theta)\lesssim n^{-1/4}\lambda^{1/4}|E|^{3/8}$.
Ky Fan's inequality gives
\[
 \sum_{n=1}^N s_n\Big(\sum_\theta T_\theta\Big)
 \leq\sum_{n=1}^N\sum_\theta s_n(T_\theta)
 \lesssim N^{3/4}\lambda^{1/4}|E|^{3/8}.
\]

The equivalent Banach norm for $\mathfrak S^{4,\infty}$ in
Section~\ref{s:prelims} proves the assertion.
\end{proof}

\begin{proof}[Proof of Proposition~\ref{prop:bourgain-interpolation}]
Lemma~\ref{lem:tangential-dyadic-sum} bounds the positive-band sum.
By the reflection reduction in Subsection~\ref{ss:angular-decomposition},
the negative-band sum satisfies the same bound. Add these two sums
and the bottom band, estimated in Proposition~\ref{prop:gliding-resolvent},
using the triangle inequality in the equivalent Banach norm of
$\mathfrak S^{4,\infty}$ and
$\|\mathbf1_E\|_{8/3}=|E|^{3/8}$. The angular partition gives
\eqref{eq:tangential-angular-endpoint}.

Finally, recall that the cutoff $\beta_{\rm tan}$ in
Subsection~\ref{ss:angular-decomposition} equals one on the
normal-frequency support $\supp_{\xi}\widetilde\Gamma$. Since both cutoffs are Fourier multipliers,
\[
 \widetilde\Gamma^wR_L=\widetilde\Gamma^w\beta_{\rm tan}(D_x/\lambda)R_L.
\]
The bound \eqref{eq:tangential-angular-endpoint} is uniform in the location
of the containing time interval. The restricted weak assertion of
Lemma~\ref{lem:spacetime-cutoff} therefore gives
\eqref{eq:tangential-angular-endpoint-full-cutoff}
\end{proof}


\section{Proof of Theorem \ref{thm:main}}
\label{s:resolvent-closure}

We now reverse the reductions to complete the proof of Theorem \ref{thm:main}.
The transverse estimate in Section~\ref{ss:transverse}, the
tangential estimate in Section~\ref{s:tangential}, and the symmetry reductions in
Subsection~\ref{ss:microlocal-partition-of-unity} for the first-order operator, establish
\eqref{ineq: resolvent-first order-main} for $\Gamma\in\{\chi_{\rm tra},\chi_{\rm tan}\}$.
Proposition~\ref{prop:characteristic-resolvent-reduction} therefore gives
\[
 \|\mathbf1_E\Gamma^w R_\lambda\|_{\mathfrak S^{4,\infty}}
       \lesssim\lambda^{-3/4}|E|^{3/8}.
\]
These bounds are valid in charts
whose time projections lie in intervals of length~$\varepsilon$.
Since all estimates are uniform in the interval location, the triangle inequality in an
equivalent Banach norm on $\mathfrak S^{4,\infty}$ gives the same bounds on any fixed chart.
The microlocal cutoffs depend only on frequency, so their Weyl
and left quantizations agree. Together with the elliptic bound
\eqref{eq:elliptic-resolvent-hs} and the finite partition of unity,
this proves \eqref{ineq:resolvent for smoothed Lipschitz metric}.
The Neumann series bound in \eqref{eq:smoothing-resolvent-identity} then
proves~\eqref{ineq:resolvent for Lipschitz metric} for the
doubled operator $A$ constructed in Subsection \ref{ss:boundary-reduction}.

Returning to the Dirichlet/Neumann realizations $A_{D/N}$, apply the identity \eqref{eq:boundary-local-resolvent} in each boundary chart and
its interior version in each interior chart. The factor in parentheses
in \eqref{eq:boundary-local-resolvent} is uniformly bounded on $L^2$
by \eqref{eq:global-resolvent-energy}. Restriction,
parity extension, and change of measure are $L^2$ bounded maps with fixed
constants. The ideal property and the triangle inequality in an
equivalent Banach norm on $\mathfrak S^{4,\infty}$ thus give
\eqref{ineq:resolvent on M}.

Finally, the functional calculus argument in Subsection \ref{ss:reduction-to-resolvent-estimates} yields \eqref{ineq: weak form}.
Proposition~\ref{prop:cluster-interpolation}
now yields all the estimates in Theorem~\ref{thm:main}.

\section{Proof of Theorem~\ref{thm:optimality}: Optimality on the disk}\label{ss:disk example}
In this section we show that the upper bounds of Theorem~\ref{thm:main} are sharp
for the Dirichlet Laplacian on the unit disk $\mathbb D$. 
To do this, we construct two families of density matrices $\gamma_\lambda^{(\infty)}$ and $\gamma_\lambda^{(2)}$. The associated density $\rho_{\gamma_\lambda^{(\infty)}}$ is of size $\lambda$ near the origin on an annulus of area comparable to $N_\lambda^2\lambda^{-2}$, establishing the sharpness of our upper bound for $q \geq 8$.
  Similarly, $\rho_{\gamma_\lambda^{(2)}}$ concentrates near the boundary of the domain in a region of area $N_\lambda^{2/3} \lambda^{-2/3}_{\phantom\lambda}$ and achieves amplitude $N_\lambda^{1/3} \lambda^{2/3}_{\phantom\lambda}$, establishing sharpness for $2 \leq q \leq 8$. In the notation of Theorem~\ref{thm:optimality}, $\gamma_\lambda^{(\infty)}$ corresponds to the index set $J_2$, and $\gamma_\lambda^{(2)}$ corresponds to the index set $J_1$. The weak-type bound at $q=8$ is saturated for both systems, i.e. $J_3\in\{J_1,J_2\}$. 

In order to give the constructions, we first recall the explicit formula and asymptotics of the eigenfunctions on $\mathbb D$ in terms of Bessel functions and their zeros, and examine the concentration behavior of individual eigenfunctions in the two important asymptotic regimes.
Let $\lambda_{n,m}>0$ be the $m$th zero of the $n$th order Bessel function of the first kind, i.e. $J_n(\lambda_{n,m})=0$, arranged so that $\lambda_{n,m}$ is increasing for fixed $n$.
Let $\{e_{n,m}: n\in \mathbb Z,m\ge1\}$ be the complete system of normalized Dirichlet eigenfunctions on $\mathbb D$ with eigenvalues $\lambda_{n,m}^2$,
\begin{align*}
  e_{n,m}(r, \theta)\coloneq c_{n,m}e^{\I n\theta} J_{n}(\lambda_{n, m} r),
\end{align*}
where $r, \theta$ are polar coordinates and $c_{n,m}$ are the normalizing constants
\begin{align}\label{eq:normalized constant}
  c_{n,m}\coloneq\left(2\pi \int_0^1 |J_n(\lambda_{n,m} r)|^2 r \dd r\right)^{-1/2}, \quad c_{n,m}^2 =\frac{1}{\pi J_n'(\lambda_{n,m})^2}.
\end{align}
Consider a fixed $\lambda\gg1$ and suppose $\lambda_{n,m}\in[\lambda,\lambda+C]$.
We consider two illustrative cases: $n=0,m\gg1$ and $n\gg1, m=1$.

In the first case, $e_{0,m}$ is radial. We have $J_0(0)=1$ and, by~\cite[\href{https://dlmf.nist.gov/10.17\#E3}{10.17.3}]{NIST:DLMF},
\[
 J_0(s)=\left(\frac2{\pi s}\right)^{1/2}\cos\Big(s-\frac{\pi}{4}\Big)
 +O(s^{-3/2}),\qquad s\to\infty.
\]
Hence $c_{0,m}\asymp\lambda^{1/2}$ and, for $q\geq8$,
$\|e_{0,m}\|_q^2\asymp\lambda^{1-4/q}$.
A single eigenfunction thus gives the power of $\lambda$ in \eqref{ineq:low-bd-large-q}.
It turns out that the eigenfunctions $e_{n,m}$ also concentrate near the origin when $n \ll m$, and we will use this later.

In the $m=1$, $n\gg1$ case, we instead see from the asymptotics of high order Bessel functions \cite[Lemma 5.1]{Grieserthesis} that $e_{n,1}(r,\theta)$ concentrates within a $\lambda^{-{2}/{3}}$-neighborhood near the boundary with amplitude $\lambda ^{1/3}$.
Thus $\|e_{n,1}\|_q^2\gtrsim\lambda^{\frac23(1-\frac2q)}$ for $2\leq q\leq8$,
as in \eqref{ineq:low-bd-small-q}. For $m\ll n$ the relevant collar has width
$(m/n)^{2/3}$, as we will see below.

Guided by the above examples, let us construct the densities that satisfy the lower bounds in Theorem~\ref{thm:optimality}, starting with the large $q$ case. 
Let $1 \ll N_\lambda \ll \lambda$. For each $N_\lambda<k\leq 2N_\lambda$,  let $m_k$ be the index of the first zero of $J_k $ at or above $\lambda$; then $\lambda_{k, m_k} \in [\lambda, \lambda+2\pi)$ for all $N_\lambda<k\leq 2N_\lambda$. This is true by the Sturm comparison theorem. To be precise, let \(w(t)=\sqrt{t}J_k(t)\) be a solution of
\[
 w''+\left(1-\frac{k^2-1/4}{t^2}\right)w=0.
\]
The coefficient of $w$ is strictly larger than \(1/4\) for \(t\ge\lambda\).
Sturm comparison with \(\sin((t-\lambda)/2)\) gives a zero of $J_k $ in \([\lambda,\lambda+2\pi)\).
We define
\begin{align}
  {\gamma_\lambda ^{(\infty)}}=\sum_{k=N_\lambda+1}^{2N_\lambda}| e_{k, m_k}\rangle \langle  e_{k, m_k}|,
\end{align}
with the corresponding density
\begin{align*}
  \rho_{\gamma_\lambda^{(\infty)}}(r,\theta)
  =\sum_{k=N_\lambda+1}^{2N_\lambda}c_{k,m_k}^2|J_k(\lambda_{k,m_k}r)|^2.
\end{align*}
By  \cite[Lemma 5.2]{Grieserthesis},
\begin{align}\label{eq: coeff-size}
  c_{k, m_k} \asymp \lambda^{1/2} .
\end{align}

\begin{proposition}
  \label{prop:pw lower bd}
  Let $\gamma_\lambda ^{(\infty)}$ be defined as above. There exist $0<c_1<c_2$ such that when $c_1 \frac{N_\lambda}{\lambda}\leq r \leq c_2 \frac{N_\lambda}{\lambda}$, we have
  \begin{align*}
    \rho_{\gamma_\lambda ^{(\infty)}}(r, \theta) \gtrsim \frac{N_\lambda}{r} \asymp \lambda.
  \end{align*}
\end{proposition}
On this annulus, of area comparable to $(N_\lambda/\lambda)^2$,
we have $\rho_{\gamma_\lambda^{(\infty)}}>c\lambda$ for some $c>0$. Thus
\[
 \|\rho_{\gamma_\lambda^{(\infty)}}\|_{L^{q/2}}
 \gtrsim\lambda(N_\lambda/\lambda)^{4/q}
 =\lambda^{1-4/q}N_\lambda^{4/q},\qquad 8<q\leq\infty,
\]
where for $q=\infty$ we take the essential supremum. This gives
\eqref{ineq:low-bd-large-q}. At $q=8$, we have
\begin{align*}
      \|\rho_{\gamma_\lambda ^{(\infty)}}\|_{L^{4, \infty}} \geq  c \lambda V_g(\{ \rho_{\gamma_\lambda ^{(\infty)}}>c\lambda\})^{1/4} \gtrsim \lambda (N_\lambda /\lambda )^{2\times 1/4} =\lambda^{1/2} N_\lambda^{1/2}, 
\end{align*}
which gives \eqref{ineq:low-bd-large-8}.
 

To prove the lower bound of Proposition~\ref{prop:pw lower bd}, we need the following van der Corput lemma \cite[Theorem 2.2]{graham1991van} for sums of exponential functions to control the sums of the errors from the asymptotics.
\begin{lemma}[van der Corput]\label{lem:vdc} Let $I=(n_1, n_2]$ for some integers $n_1<n_2$. Suppose that $f$ is a real-valued function with two continuous derivatives on $I$. Suppose also that there is some $\mu>0$ and some $\alpha\geq 1$ such that
  \[
    \mu \leq |f''(x)|  \leq \alpha \mu
  \]
  on $I$. Then
  \begin{align*}
    \bigg| \sum_{n\in I} e^{2\pi if(n)} \bigg| \lesssim \alpha |I| \mu^{1/2}+\mu^{-\frac{1}{2}}.
  \end{align*}
\end{lemma}

  \begin{proof}[Proof of Proposition~\ref{prop:pw lower bd}]
     Let $\zeta=\zeta(z)\le 0$ be given for $z>1$ by
  \begin{align}
    \label{eq:zeta}
    \frac23|\zeta(z)|^{3/2} = \sqrt{z^2-1} - \arctan \sqrt{z^2-1}.
  \end{align}
  Recall the following asymptotic for Bessel functions \cite[\href{https://dlmf.nist.gov/10.19\#E6}{10.19.6}]{NIST:DLMF},
  \begin{align}
    \label{eq:bessel-asymp}
    J_k(k z)=\frac{\sqrt 2}{\sqrt{\pi k}(z^2-1)^{1/4}} \sin \Big(\frac{2}{3} k(-\zeta(z))^{\frac{3}{2}}+\frac{\pi}{4}\Big)+O(k^{-\frac{3}{2}}),
  \end{align}
  uniformly for $3/2\leq z\leq5$. Indeed, the two stationary points of
  $\tau-z\sin\tau$ in the integral representation of $J_k(kz)$ on
  $[-\pi,\pi]$ are uniformly nondegenerate in this range.
  Take $c_1=3$, $c_2=4$. For $3N_\lambda/\lambda\leq r\leq4N_\lambda/\lambda$ and $\lambda$ sufficiently large,
  \[
    \frac32\leq z_k\coloneq\frac{\lambda_{k,m_k}}{k}r\leq5.
  \]
  Then using \eqref{eq:bessel-asymp}, \eqref{eq: coeff-size} and $|a+b|^2\geq \frac{1}{2}|a|^2-|b|^2$, we have
  \begin{align*}
    \rho_{\gamma_\lambda ^{(\infty)}}
     & \gtrsim \sum_{k=N_\lambda+1}^{2N_\lambda}  r^{-1} \sin^2
    \Big(
    \frac{2}{3} k(-\zeta(z_k))^{\frac{3}{2}}+\frac{\pi}{4}
    \Big)
    - C\sum_{k=N_\lambda+1}^{2N_\lambda}  r^{-1} k^{-\frac{3}{2}} \\
     & \gtrsim
    r^{-1}\frac{1}{2}
    \sum_{k=N_\lambda+1}^{2N_\lambda}
    \bigg(
    1+\sin
    \Big(
    \frac{4}{3} k(-\zeta(z_k))^{\frac{3}{2}}
    \Big)
    \bigg)-C\frac{N_\lambda^{-\frac{1}{2}}}{r}                    \\
     & = r^{-1} \bigg(
    \frac{1}{2}N_\lambda + \frac{1}{2}\Im \sum_{k=N_\lambda+1}^{2N_\lambda}  e^{\I  \Phi_k(r)}
    \bigg)
    -
    C\frac{N_\lambda^{-\frac{1}{2}}}{r},
  \end{align*}
  where $\Phi_k (r)\coloneq \frac{4}{3} k(-\zeta(z_k))^{\frac{3}{2}} = 2k (\sqrt{z_{k}^2-1}-\arctan \sqrt{z_{k}^2-1})$.
  We claim that
  \begin{align} \label{eq: exponential sum}
    \bigg|\sum_{k=N_\lambda+1}^{2N_\lambda}  e^{\I  \Phi_k(r)} \bigg|  \lesssim N_\lambda^{1/2}+\frac{N_\lambda^2}{\lambda}=o(N_\lambda).
  \end{align}
  To prove this, we define $\widetilde z_k:=\frac{\lambda  }{k} r$ and the approximated phase function $\widetilde \Phi_k (r):=2k (\sqrt{\widetilde z_{k}^2-1}-\arctan \sqrt{\widetilde z_{k}^2-1})$. Both $\widetilde z_k$ and $\widetilde \Phi_k (r)$ can be viewed as smooth functions of $k$ and $\widetilde z_k>1$ for $r \in (3\frac{N_\lambda}\lambda,4\frac{N_\lambda}\lambda)$. Direct computation yields
  \begin{align}
      |\Phi_k (r)-\widetilde \Phi_k(r )|\lesssim r \lesssim \frac{N_\lambda}{\lambda},
  \end{align}
  which implies
  \begin{align}
       \sum_{k=N_\lambda+1}^{2N_\lambda}  e^{\I  \Phi_k(r)}  &= \sum_{k=N_\lambda+1}^{2N_\lambda}  e^{\I  \widetilde \Phi_k(r)} (1+O\big(\frac{N_\lambda}{\lambda}\big)) \\
       &= \sum_{k=N_\lambda+1}^{2N_\lambda}  e^{\I \widetilde  \Phi_k(r)}  +O\left(\frac{N_\lambda^2}{\lambda}\right).
  \end{align}
  To prove \eqref{eq: exponential sum}, it suffices to prove 
  \begin{align}\label{ineq: app-exp-sum}
    \bigg|\sum_{k=N_\lambda+1}^{2N_\lambda}  e^{\I \widetilde \Phi_k(r)} \bigg|  \lesssim N_\lambda^{1/2}.
  \end{align}
  To prove this,  by Lemma~\ref{lem:vdc}, it suffices to show that as a function of $k$, the second derivative of $\widetilde \Phi_k $ is roughly $N_\lambda^{-1}$ when $r \in (c_1 \frac{N_\lambda}{ \lambda}, c_2 \frac{N_\lambda}{\lambda})$.
  Let $z_x=\frac{\lambda}{x} r$, and take
  \begin{align*}
    f(x)=\frac{1}{\pi }x (\sqrt{z_x^2-1} -\arctan \sqrt{z_x^2-1}).
  \end{align*}
Direct computation gives
  \begin{align*}
    f''(x) & = \frac{1}{\pi\sqrt{(\lambda r)^2-x^2}}, 
  \end{align*}
  which leads to 
  \begin{align}
   \frac{c}{N_\lambda }  <\ f''(x)< \frac{c'}{N_\lambda }
  \end{align}
  for some positive constants $c$ and $c'$.
  By Lemma~\ref{lem:vdc}, we have \eqref{ineq: app-exp-sum}, hence \eqref{eq: exponential sum}.
  It follows that
  $
    \rho_{\gamma_\lambda ^{(\infty)}} (r, \theta) \gtrsim \frac{N_\lambda}r
  $
  if
  $3 \frac{N_\lambda}{\lambda}\leq r \leq 4 \frac{N_\lambda}{\lambda}$,
  and the proof is complete.
\end{proof}

Next we construct the sharp example for $2\leq q\leq 8$. 
Let $a_m$ be the $m$th negative zero of the Airy function $\operatorname{Ai}$, so that
$-a_m\asymp m^{2/3}$ by~\cite[\href{https://dlmf.nist.gov/9.9\#E6}{9.9.6}, \href{https://dlmf.nist.gov/9.9\#E18}{9.9.18}]{NIST:DLMF}.
We need a zero approximation that is uniform for $m\in [N_\lambda +1, 2N_\lambda]$. For fixed $m\in  [N_\lambda +1, 2N_\lambda]$, let $z(n)>1$ be such that 
\begin{align}\label{eq: uniform-parameter}
    n^{\frac{2}{3}} \zeta(z(n))=-2^{1/3}\alpha_m,  \quad -2^{1/3}\alpha_m=a_m,
\end{align}
where $\zeta$ is given by \eqref{eq:zeta}. The uniform Bessel-zero formula
\cite[\href{https://dlmf.nist.gov/10.21\#E41}{10.21.41}]{NIST:DLMF} gives
\begin{align}\label{eq: uniform-Bessel-zero}
    \lambda_{n,m}=nz(n) +O(\frac{1}{n}), \quad m=o(n).
\end{align}
For $n\asymp\lambda$ and $N_\lambda<m\leq2N_\lambda$, implicit differentiation gives
\begin{align}\label{eq: derivative of nzn}
 \frac{\partial( n z(n))}{\partial n}=\frac{\arccos(1/z(n))}{\sqrt{1-z(n)^{-2}}}=1+ O(({N_\lambda}/{\lambda })^{\frac{2}{3}}).
\end{align}

\begin{lemma}\label{lem:N to infty N/lambda to zero 2}
Assume that $N_\lambda$ satisfies
  \begin{align*}
\lim_{\lambda\to\infty}N_{\lambda}=\infty,\quad \lim_{\lambda\to\infty}\frac{N_{\lambda}}{\lambda}=0.
  \end{align*}
There exist $\lambda_0,\epsilon_0>0$ and a smooth function
\[
\eta:\{(\lambda,E):\lambda>\lambda_0, 0 < E < \epsilon_0 \lambda^{2/3}\} \to [0,\infty)
\]
such that for $\lambda>\lambda_0$ and $0<E<10N_\lambda^{2/3}$ we have $\eta(\lambda,E)\in(\lambda/2,\lambda)$ and
\begin{align}\label{eq:eta,E in interval}
   -\eta(\lambda,E) ^{2/3} \zeta(\lambda/\eta(\lambda,E)) =2^{1/3} E.
\end{align}
Moreover,
\begin{align}\label{eq:partial_E eta}
\eta(\lambda, E)&=\lambda-\lambda^{1/3} E+O(\lambda^{-1/3} E^2),\\
    \partial_E\eta(\lambda,E)&=-\lambda^{1/3}+O(\lambda^{-1/3}E), \\ \partial_E^2\eta(\lambda,E)&=\mathcal{O}(\lambda^{-1/3}).
\end{align}
\end{lemma}
\begin{proof}
 Consider the function
  \[
F(\tau,\eps):=\eps+2^{-1/3} \tau^{2/3}\zeta(\tau^{-1}),\quad 0<\tau\leq1,\eps\in\R.
 \]
 Here $\zeta$ extends smoothly across $1$ by \eqref{eq:zeta}. Since $\zeta(1)=0$ and $\zeta'(1)=-2^{1/3}$, we have $F(1,0)=0, \partial_{\eps}F(1,0)=1$ and $\partial_{\tau}F(1,0)=1$. By the implicit function theorem, there exists a unique smooth solution $\tau=\tau(\eps)$ of $F(\tau,\eps)=0$ near $\eps=0$ and $\tau=1$ such that
 \begin{align}\label{eq. tau(eps)}
    \tau(\eps)=1-\eps+O(\eps^2).
 \end{align}
Then let $\tau=\eta/\lambda$ and $\eps=E\lambda^{-\frac{2}{3}}$, then $\eta(\lambda, E)$ solves \eqref{eq:eta,E in interval} and satisfies 
\begin{align}
\eta(\lambda, E)&=\lambda-\lambda^{1/3} E+O(\lambda^{-1/3} E^2)\\
\partial_E\eta(\lambda,E)&=\tau'(E\lambda^{-2/3} )\lambda^{\frac{1}{3}}=-\lambda^{1/3}+O(\lambda^{-1/3}E), \\
\partial_E^2\eta(\lambda,E)&=\tau''(E\lambda^{-2/3})\lambda^{-\frac{1}{3}}=\mathcal{O}(\lambda^{-1/3}).
 \end{align}
It is clear that  
\[
\eta(\lambda, E) \in (\lambda/2, \lambda), 
\]
since by the constraint $E\in (0,10 N_\lambda^{\frac{2}{3}})$, there exists $\lambda_0>0$ such that $2E\lambda^{1/3}<\lambda/2$ for $\lambda>\lambda_0$. This proves the Lemma. 
\end{proof}

For $N_\lambda<m\leq2N_\lambda$, put $\eta_m=\eta(\lambda,\alpha_m)$
and $n_m=\lfloor\eta_m\rfloor+2$. By the definition of $z(n)$ and
\eqref{eq:eta,E in interval}, $\eta_m z(\eta_m)=\lambda$.
Since $1<n_m-\eta_m\leq2$, the mean value theorem and
\eqref{eq: uniform-Bessel-zero}--\eqref{eq: derivative of nzn} give
\[
 \lambda_{n_m,m}=n_m z(n_m)+O(\lambda^{-1})
 =\lambda+(n_m-\eta_m)+O((N_\lambda/\lambda)^{2/3}).
\]
Hence $\lambda_{n_m,m}\in[\lambda,\lambda+10)$ for all sufficiently large $\lambda$.

Now define
\begin{align}
  {\gamma_\lambda ^{(2)}}  \coloneq \sum_{m =N_\lambda+1}^{2N_\lambda}|e_{n_m, m}\rangle \langle e_{n_m, m}|,
\end{align}
with the corresponding density
\begin{align*}
  \rho_{\gamma_\lambda ^{(2)}}(r, \theta )=\sum_{m =N_\lambda+1}^{2N_\lambda}c_{n_m,m}^{2} |e^{\I  n_m \theta}J_{n_m}(\lambda_{n_m, m}r)|^2.
\end{align*}
By  \cite[Lemma 5.2]{Grieserthesis}, we have for all $m\in [N_\lambda+1, 2N_\lambda]$,
\begin{align}\label{ineq:normalizing constant-2}
  c_{n_m, m}^2 \asymp \lambda^{\frac{4}{3}} m^{-\frac{1}{3}}.
\end{align}

\begin{proposition}
  \label{prop:pw lower bd2}
  Let $\gamma_\lambda^{(2)}$ be defined as above. There exist $c_1> c_2>0$ such that for $r \in (1-c_1 N_\lambda^{\frac{2}{3}}\lambda^{-\frac{2}{3}}, 1-c_2 N_\lambda^{\frac{2}{3}}\lambda^{-\frac{2}{3}})$,
  \begin{align*}
    \rho_{\gamma_\lambda ^{(2)}}(r, \theta) \gtrsim \lambda^{\frac{2}{3}}_{\phantom\lambda}  N_\lambda^{\frac{1}{3}}.
  \end{align*}
\end{proposition}
The above proposition implies that
\begin{align*}
  \|\rho_{\gamma_\lambda ^{(2)}}\|_{L^{q/2}} \gtrsim  \lambda^{\frac{2}{3}(1-\frac{2}{q})}_{\phantom\lambda} N_\lambda^{\frac{q+4}{3q}},
\end{align*}
which gives the optimality of the Schatten exponent for $2\leq q< 8$. For $c>0$ sufficiently small,
\begin{align}
 \|\rho_{\gamma_\lambda ^{(2)}}\|_{L^{4, \infty}}&\geq c\lambda^{\frac{2}{3}}_{\phantom\lambda}  N_\lambda^{\frac{1}{3}}   V_g(\{\rho_{\gamma_\lambda ^{(2)}}>c\lambda^{\frac{2}{3}}_{\phantom\lambda}  N_\lambda^{\frac{1}{3}}\})^{1/4}\\ &\gtrsim \lambda^{\frac{2}{3}}_{\phantom\lambda}  N_\lambda^{\frac{1}{3}} (N_\lambda^{\frac{2}{3}}\lambda^{-\frac{2}{3}})^{1/4} =\lambda^{1/2} N_\lambda^{1/2}.
\end{align}
This gives a second proof of \eqref{ineq:low-bd-large-8}.
\begin{proof}[Proof of Proposition \ref{prop:pw lower bd2}]
  We recall \cite[Lemma 5.1]{Grieserthesis} that uniformly in  $z\ge1$,
  \begin{align*}
    J_n(nz) =n^{-\frac{1}{3}} g(z) \operatorname{Ai}(n^\frac{2}{3} \zeta(z))+ O(n^{-\frac{4}{3}}(1+n^{\frac{2}{3}}|\zeta|)^{-\frac{1}{4}}g(z)),
  \end{align*}
  where $\zeta$ is as in \eqref{eq:zeta},
  and $g(z)=\big(\frac{4 \zeta(z)}{1-z^2}\big)^{1/4}$.

By \eqref{eq:partial_E eta}, we can choose $c_2<c_1<1/2$ such that when $r\in (1-c_1 N_\lambda^{\frac{2}{3}}\lambda^{-\frac{2}{3}}, 1-c_2 N_\lambda^{\frac{2}{3}}\lambda^{-\frac{2}{3}})$, we have
  \[
    z_m\coloneq z_m(r) \coloneq \lambda_{n_m, m}r/n_m > 1 + \frac{1}{2}m^{\frac{2}{3}} n_m^{-\frac{2}{3}}>1.
  \]   This implies that
  \begin{align*}
    -n_m^{2/3}\zeta(z_m)\asymp n_m^{2/3}(z_m^2-1)\asymp m^{2/3}.
  \end{align*}
  In addition, one can check that $z_m\asymp1$ and $g(z_m)\asymp1$. Furthermore, using asymptotics \cite[Appendix A]{Grieserthesis} for the Airy function at negative infinity, 
  \begin{align*}
    \operatorname{Ai}(n^{\frac{2}{3}}\zeta(z))= \frac{1}{\sqrt{\pi} } (-n^{\frac{2}{3}} \zeta(z))^{-1/4} \sin \Big(\frac{2}{3} n (-\zeta(z))^{\frac{3}{2}}+\frac{\pi}{4}\Big)+O(n^{-1}(-\zeta(z))^{-\frac{3}{2}}),
  \end{align*}
  together with \eqref{ineq:normalizing constant-2}, we obtain that
  \begin{align*}
    \rho_{\gamma_\lambda ^{(2)}}(r, \theta) & \gtrsim \sum_{m=N_\lambda+1}^{2N_\lambda}
    \lambda^{\frac{4}{3}}  m^{-\frac{1}{3}} (n_m^{-\frac{1}{3}})^{2} \lvert \operatorname{Ai}(n_m^{\frac{2}{3}}\zeta(z_m))\rvert ^2                                                                                                                  \\
                                        & - \sum_{m=N_\lambda+1}^{2N_\lambda}\lambda^{\frac{4}{3}}  m^{-\frac{1}{3}} O(n_m^{-\frac{5}{3}}|\operatorname{Ai}(n_m^{\frac{2}{3}}\zeta(z_m))|(1+n_m^{\frac{2}{3}}|\zeta(z_m)| ) ^{-1/4})
    \\
                                        & \gtrsim \lambda^{\frac{2}{3}} \sum_{m=N_\lambda+1}^{2N_\lambda} n_m^{-\frac{1}{3}} m^{-\frac{1}{3}} (-\zeta(z_m))^{-\frac{1}{2}} \sin ^2\Big(\frac{2}{3} n_m(-\zeta(z_m))^{\frac{3}{2}}+\frac{\pi}{4}\Big) \\
                                        & \quad -\lambda^{\frac{2}{3}} \sum_{m=N_\lambda+1}^{2N_\lambda} m^{-\frac{1}{3}} m^{-\frac{7}{6}}
  \end{align*}
  The second sum can be discarded, since
  \begin{align*}
    \left | \lambda^{\frac{2}{3}} \sum_{m=N_\lambda+1}^{2N_\lambda} m^{-\frac{1}{3}} m^{-\frac{7}{6}}\right| \lesssim \lambda^{\frac{2}{3}} N_\lambda ^{-\frac{1}{2}}.
  \end{align*}

  For $r \in (1-c_1 N_\lambda^{\frac{2}{3}}\lambda^{-\frac{2}{3}}, 1-c_2 N_\lambda^{\frac{2}{3}}\lambda^{-\frac{2}{3}})$,
  since $(z_m^2-1)^{-\frac{1}{2}} \asymp m^{-\frac{1}{3}}n_m^{\frac{1}{3}}$, we have
  \begin{align*}
    \rho_{\gamma_\lambda ^{(2)}}(r, \theta) & \gtrsim\lambda^{\frac{2}{3}}  N_\lambda^{-\frac{2}{3}} \sum_{m=N_\lambda+1}^{2N_\lambda} \bigg(\frac{1}{2} +\frac{1}{2} \sin \Big( \frac{4}{3} n_m(-\zeta(z_m))^{\frac{3}{2}}\Big)\bigg)-\lambda^{\frac{2}{3}} N_\lambda ^{-\frac{1}{2}}
    \\
                                        & \gtrsim\lambda^{\frac{2}{3}} N_\lambda^{\frac{1}{3}} -\lambda^{\frac{2}{3}}  N_\lambda^{-\frac{2}{3}} \left|\sum_{m=N_\lambda+1}^{2N_\lambda}\frac{1}{2} \sin \Big(\frac{4}{3}n_m (-\zeta(z_m))^{\frac{3}{2}}\Big)\right|- \lambda^{\frac{2}{3}} N_\lambda ^{-\frac{1}{2}}.
  \end{align*}
  We claim that
  \begin{align}\label{ineq: claim-exp sum}
\left|\sum_{m=N_\lambda+1}^{2N_\lambda}\frac{1}{2} \sin \Big(\frac{4}{3}n_m (-\zeta(z_m))^{\frac{3}{2}}\Big)\right| =o(N_\lambda),
  \end{align}
  which implies
  \begin{align*}
    \rho_{\gamma_\lambda ^{(2)}}(r, \theta) \gtrsim\lambda^{\frac{2}{3}} N_\lambda^{\frac{1}{3}}.
  \end{align*}
  We will use Lemma~\ref{lem:vdc} to prove \eqref{ineq: claim-exp sum}. Define $\Phi_m(r)$ by
  \begin{align}
    \Phi_m(r)\coloneq\frac{4}{3}n_m (-\zeta(z_m(r)))^{\frac{3}{2}}.
  \end{align}
 We also set
  \begin{align*}
      \widetilde z_m (r) \coloneq \frac{\lambda}{\eta(\lambda, \alpha_m)} r, \ \widetilde\Phi_m(r):=\frac{4}{3}\eta(\lambda, \alpha_m)  (-\zeta(\widetilde z_m(r)))^{\frac{3}{2}}.
  \end{align*}
Direct computation gives 
  \begin{align}\label{ineq: phase-error}
      z_m (r)-\widetilde z_m (r)=O(\lambda^{-1}),\qquad
      \Phi_m(r)-\widetilde  \Phi_m(r)=O(\lambda^{-\frac{1}{3}}N_\lambda ^{\frac{1}{3}}).
  \end{align}
  Then
\begin{align*}
      \sum_{m = N_\lambda+1} ^{2N_\lambda}\sin \Phi_m 
    &= \Im \sum_{m = N_\lambda+1} ^{2N_\lambda} e^{i \widetilde\Phi_m} (1+O(\lambda^{-\frac{1}{3}}N_\lambda ^{\frac{1}{3}}))\\
    &= \Im \left(\sum_{m = N_\lambda+1} ^{2N_\lambda} e^{i \widetilde\Phi_m}\right)+ o(N_\lambda).
\end{align*}  
To apply Lemma~\ref{lem:vdc}, we extend $\eta_m$, $\widetilde z_m$ and $\widetilde\Phi_m$ smoothly in $m$. For $x\geq1$ set
\[
  \tilde\alpha_x := \frac{(3\pi)^{2/3}}2 \left(x-\frac14\right)^{2/3} + \frac5{24(3\pi)^{4/3}} \left(x-\frac14\right)^{-4/3}.
\] By~\cite[\href{https://dlmf.nist.gov/9.9\#E6}{9.9.6}, \href{https://dlmf.nist.gov/9.9\#E18}{9.9.18}]{NIST:DLMF}, $\alpha_m - \tilde \alpha_m = O(m^{-10/3}). $
Then let $\chi\in C^\infty_c((-\frac13,\frac13))$ with $\chi(0)=1$ and set
\(\alpha_x = \tilde \alpha_x + \sum_{k=1}^\infty (\alpha_k - \tilde\alpha_k)\chi(x-k)\),
together with  $\eta_x := \eta(\lambda,\alpha_x)$ and $ \tilde z_x(r) := \lambda r/\eta_x$.
From this, one sees that for $\ell=0,1,2,$
\begin{equation}\label{eqn:alphas}\alpha_x^{(\ell)} = c_\ell(x-\frac14)^{2/3-\ell} + O(x^{-4/3 - \ell}),\end{equation}
with $c_2<0$ and the cancellation $2c_0c_2 + c_1^2 = 0$. Hence, uniformly for $x \in [N_\lambda, 2N_\lambda]$,
\begin{align}-\alpha_x'' \asymp  N_\lambda^{-4/3},\qquad  2\alpha_x \alpha_x'' + (\alpha_x')^2 = O(N_\lambda^{-8/3}).\label{eq:essential-cancellation}\end{align}

Define
  \begin{align*}
    f(x)\coloneq \frac23\eta_x (-\zeta(\widetilde z_x(r)))^{\frac{3}{2}} =\eta_x (\sqrt{\widetilde z_x^2-1}-\arctan (\sqrt{\widetilde z_x^2-1})).
  \end{align*}
By Lemma~\ref{lem:N to infty N/lambda to zero 2} and the chain rule,
\begin{align*}
  \eta_x&=\lambda-\lambda^{1/3} \alpha_x +O(\lambda^{-1/3} N_\lambda^{4/3}),\\
 \eta_x'
 &=\partial_E\eta(\lambda,\alpha_x)\alpha_x'
 =-\lambda^{1/3}\alpha_x'
   +O(\lambda^{-1/3}N_\lambda^{1/3}),\\
 \eta_x''
 &=\partial_E\eta(\lambda,\alpha_x)\alpha_x''
   +\partial_E^2\eta(\lambda,\alpha_x)(\alpha_x')^2
 =-\lambda^{1/3}\alpha_x''
   +O(\lambda^{-1/3}N_\lambda^{-2/3}).
\end{align*}
Since $\tilde z'_x = -\frac{\lambda r}{\eta_x^2} \eta_x',$  $\tilde z''_x = -\frac{\lambda r}{\eta_x^2} \eta_x'' + \frac{2\lambda r}{\eta_x^3} (\eta_x')^2$, and $1-r = O((N_\lambda/\lambda)^{2/3})$, we have
\begin{align}
    \tilde z'_x &= \lambda^{-2/3} \alpha'_x  + O(\lambda^{-4/3} N_\lambda^{1/3}), \\
      \tilde z''_x &= \lambda^{-2/3} \alpha''_x  + O(\lambda^{-4/3} N_\lambda^{-2/3}), \\ 
        \tilde z_x^2 - 1 &= 2\lambda^{-2/3} \alpha_x - 2(1-r) + O((N_\lambda/\lambda)^{4/3}).\label{eqn:z2-1}
\end{align}  
 Furthermore, a direct computation gives that 
  \begin{align}
      f''(x)=\eta_{x} \frac{\widetilde z_x'' (\widetilde z_x^2-1)+(\widetilde z_x')^2 \widetilde z_x}{\widetilde z_x\sqrt{\widetilde z_x^2-1}}+o(N_\lambda^{-1}).\label{eqn:f''}
  \end{align}
  From the cancellation~\eqref{eq:essential-cancellation}, the numerator of the above fraction is
  \[
    \widetilde z_x'' (\widetilde z_x^2-1)+(\widetilde z_x')^2 \widetilde z_x = -2(1-r)\lambda^{-2/3}\alpha_x'' + O(\lambda^{-2} + \lambda^{-4/3} N_\lambda^{-8/3}).
  \]
  Since $1-r\asymp(N_\lambda/\lambda)^{2/3}$ on the chosen annulus and
  $-\alpha_x''\asymp N_\lambda^{-4/3}$ by~\eqref{eqn:alphas}, the leading
  term is positive and the relative error is
  $O((N_\lambda/\lambda)^{2/3}+N_\lambda^{-2})=o(1)$. Thus
  \[
     \widetilde z_x'' (\widetilde z_x^2-1)+(\widetilde z_x')^2 \widetilde z_x \asymp \lambda^{-4/3} N_\lambda^{-2/3}.
  \]
  From~\eqref{eqn:alphas} and~\eqref{eqn:z2-1}, we also know that 
  \(\widetilde z_x^2-1 \asymp (N_\lambda/\lambda)^{2/3}\).
  As $\tilde z_x\asymp 1$ and $\eta_x\asymp \lambda$, this gives
  \[ \frac{\eta_x}{\tilde z_x\sqrt{\tilde z_x^2 - 1}} \asymp \lambda^{4/3} N^{-1/3}_\lambda\]
  Substituting these estimates into~\eqref{eqn:f''}, there are two positive constants $c$ and $C$  such that
  \begin{align*}
   \frac{c}{N_\lambda}<f''(x) <\frac{C}{N_\lambda}.
  \end{align*}
  Since $\widetilde\Phi_m(r)=2f(m)$, Lemma~\ref{lem:vdc}
  applied to $f/\pi$ gives
  \[
    \left|\sum_{m=N_\lambda+1}^{2N_\lambda}
    \sin\big(\widetilde\Phi_m(r)\big)\right|
    \lesssim N_\lambda^{1/2}.
  \]
  Combining this with \eqref{ineq: phase-error} gives \eqref{ineq: claim-exp sum} and thus finishes the proof.
\end{proof}

\section{From orthonormal spectral cluster
to Schatten resolvent bounds}\label{s:cluster-to-resolvent}

On a closed smooth manifold $M$ of dimension $n\ge 2$ with a Lipschitz metric, we write $A=-\Delta_g$ for the self-adjoint nonnegative Laplacian defined by its quadratic form in $L^2(M,\mathrm dV_g)$.
On a smooth compact manifold with smooth boundary, we fix Dirichlet or Neumann boundary conditions. See Subsection \ref{ss:boundary-reduction} for the quadratic form definition in the case $n=2$; the abstract argument of this section applies to higher dimensions as well.

Let $\lambda\geq 1$, and fix a spectral parameter $z=w^2$ such that $|w|=\lambda$.
In this section, we use the notation
\[
 w=u+\I v,\quad v>0,\quad
 R=(A-z)^{-1}.
\]
Fix $1<p<\infty$. Use either $\cI_r=\Schat^r$ or
$\cI_r=\Schat^{r,\infty}$ throughout, with the equivalent norm
$\sup_{m\ge1}m^{1/r-1}\sum_{j\le m}s_j$ in the latter case.
For $W\in L^{\infty}(M)$ we define $\mathcal N(W)\in[0,\infty]$ by
\begin{equation}\label{N}
 \mathcal N(W)^2=\sn{W\big(\lambda v RR^*+(A+\lambda^2)^{-1}\big) W^*}{p}.
\end{equation}
Note that one can always replace $\lambda v RR^*$ by $|\Im R|$ up to constants.
Indeed, if $|u|\ge v$, then $\lambda v RR^*\asymp|\Im R|$. If $|u|<v$,
$\lambda v RR^*\lesssim (A+\lambda^2)^{-1}$ by spectral calculus.

\begin{theorem}\label{comp}
Let $M$ be a closed smooth manifold of dimension $n\geq2$ with a Lipschitz metric.
Then, uniformly for $v\ge1$ and $W_1,W_2\in L^{\infty}(M)$,
\begin{equation}\label{target}
 \sn{W_1RW_2}{p}\lesssim \mathcal N(W_1)\mathcal N(W_2).
\end{equation}
The constant depends only on $p$, a fixed atlas, ellipticity and Lipschitz bounds.
\end{theorem}

Let $\mathcal X$ be a quasi-normed space of measurable functions on $M$.
Assume that for every $W\in\mathcal X$ and $m\geq1$, the truncation
$W_m=W\mathbf 1_{\{|W|\leq m\}}$ belongs to
$L^\infty(M)\cap\mathcal X$ and satisfies
\begin{align}\label{eq:truncation-asspt-X}
 \sup_{m\geq1}\|W_m\|_{\mathcal X}
 \leq C_{\mathcal X}\|W\|_{\mathcal X}.
\end{align}
Let $\Pi_k=\mathbf{1}_{[k,k+1)}(\sqrt A)$, $k\geq 0$, denote the spectral projector.

\begin{corollary}\label{cluster}
Let $M$ be a closed smooth manifold of dimension $n\geq2$ with a
Lipschitz metric, or a smooth compact manifold with smooth boundary.

Suppose that for some $0\leq\sigma<1$, every $k\geq0$ and every
$W\in L^\infty(M)\cap\mathcal X$,
\begin{equation}\label{cl}
 \|W\Pi_k W^*\|_{\mathcal I_p}
 \lesssim (1+k)^\sigma\|W\|_{\mathcal X}^2 .
\end{equation}
In the boundary case, assume \eqref{cl} holds for both Dirichlet and
Neumann realizations.

Then, for $w=u+\I v$ with $v>0$ and $\lambda=|w|\geq1$,
\begin{equation}\label{par}
 \|W_1RW_2\|_{\mathcal I_p}
 \lesssim \max(1,v^{-1})\lambda^{\sigma-1}
          \|W_1\|_{\mathcal X}\|W_2\|_{\mathcal X}.
\end{equation}
In the boundary case, the conclusion holds for both Dirichlet and Neumann realizations.
For general $W_1,W_2\in\mathcal X$, the operator in \eqref{par} is
defined as the bounded operator representing the form $(f,g)\mapsto \langle W_1^*f,RW_2g\rangle$, $f,g\in C_c^\infty(M^\circ)$.
\end{corollary}


\begin{proof}[Proof of Corollary \ref{cluster}]
We first assume that $W_1,W_2\in L^{\infty}(M)\cap \mathcal{X}$ and that $v\ge1$. For $r\ge0$,
\begin{align}\label{eq:r2-w2}
 |r^2-w^2|^2=(r^2-\lambda^2)^2+4v^2r^2
 \geq\frac{1}{5} (r^2+\lambda^2)((r-\lambda)^2+v^2).
\end{align}
Indeed, the equality follows by writing $\re(w^2)=\lambda^2-2v^2$, and the inequality by estimating $(r+\lambda)^2\geq r^2+\lambda^2$ and distinguishing the cases $r\geq \lambda/2$ and $r<\lambda/2$.

Let $B=\lambda vRR^*+(A+\lambda^2)^{-1}$, and observe that $B\geq 0$.
Using \eqref{eq:r2-w2}, 
\[
B\Pi_k\lesssim b_k\Pi_k,\qquad \mbox{where}\quad
b_k=\frac{1}{k^2+\lambda^2}
+\frac{v}{\lambda}\frac{1}{(k-\lambda)^2+v^2}.
\]
Conjugating by \(W\in \{W_1,W_2\}\),
\[
0\le WBW^*\lesssim \sum_{k\ge0}b_k\,W\Pi_kW^*.
\]
Monotonicity of the Schatten norm on positive operators, followed by the triangle inequality, now gives
\begin{align}\label{eq:cluster-positive-sum}
\mathcal N(W)^2
\lesssim \sum_{k\ge0}b_k\|W\Pi_kW^*\|_{\mathcal I_p}
\lesssim \|W\|_{\mathcal X}^2\sum_{k\ge0}b_k(1+k)^\sigma \lesssim \lambda^{\sigma-1}\|W\|_{\mathcal X}^2.
\end{align}
Assuming Theorem~\ref{comp}, this proves \eqref{par} when $M$ is closed and $v\geq 1$.

In the boundary case, let $\widetilde A$ be the Laplacian on the
double $\widetilde M$ of $M$, and let $\widetilde W$ be the even extension of $W$. Identifying \(L^2(\widetilde M)\) with \(L^2(M)\oplus L^2(M)\) by restriction to the two copies of \(M\), the normalized reflection maps of Subsection \ref{ss:boundary-reduction} are
\[
J_Nu=2^{-1/2}(u,u),\qquad J_Du=2^{-1/2}(u,-u),\qquad u\in L^2(M).
\]
Their ranges are the orthogonal even and odd subspaces of \(L^2(\widetilde M)\). Thus
\[
U:L^2(M)\oplus L^2(M)\to L^2(\widetilde M),
\qquad U(f_N,f_D)=J_Nf_N+J_Df_D,
\]
is unitary, with \(U^*F=(J_N^*F,J_D^*F)\). Moreover, the operator identity 
\[
U^*\widetilde A U=A_N\oplus A_D
\]
holds, with equality of domains. Here, $A_N$ and $A_D$ are the Neumann and Dirichlet Laplacians, respectively.
To see this identity at the form level, even reflection identifies \(H^1(M)\) with the even part of \(H^1(\widetilde M)\), whereas odd reflection identifies \(H^1_0(M)\) with the odd part. The mixed term in the quadratic form vanishes by symmetry of the reflected metric on \(\widetilde M\). Under the unitary identification \(U\), the form of \(\widetilde A\) is the direct sum of the Neumann and Dirichlet forms. The first representation theorem \cite[Theorem~VI.2.1]{MR407617} then yields the operator identity, including the operator domains.
Since \(\widetilde WJ_B=J_BW\) for \(B=N,D\), multiplication by \(\widetilde W\) acts as \(W\oplus W\) under the same unitary identification $U$. The operator inside the norm in \eqref{N} for the pair
$(\widetilde A,\widetilde W)$ is therefore the direct sum of the
corresponding operators for the pairs $(A_N,W)$ and $(A_D,W)$. In particular,
\[
 \mathcal N_{\widetilde A}(\widetilde W)^2
 \leq \mathcal N_{A_N}(W)^2+\mathcal N_{A_D}(W)^2
 \lesssim \lambda^{\sigma-1}\|W\|_{\mathcal X}^2,
\]
where we used \eqref{eq:cluster-positive-sum} for both realizations and used subscripts to indicate the operator used in the definition of \eqref{N}.
Applying Theorem~\ref{comp} on the double and restricting to the even
or odd subspace proves \eqref{par} for both  Neumann and Dirichlet
realizations.

It remains to consider $0<v<1$. We set $z_0=(\lambda+\I)^2$ and $R_0=(A-z_0)^{-1}$. Since $|w^2-\lambda^2|=2v\lambda$, we have $|z-z_0|\lesssim\lambda$.
Also $\|R\|\le(v\lambda)^{-1}$ since for $r\ge0$ the smaller of $|r\pm w|$
is at least $v$ and the larger is at least $\lambda$. By the first resolvent identity, iterated once,
\[
 R-R_0=(z-z_0)RR_0=
(z-z_0)R_0(I+(z-z_0)R)R_0.
\]
By \eqref{basic} below and \eqref{eq:cluster-positive-sum} at
$w_0=\lambda+\I$, with $|w_0|\asymp\lambda$,
\[
 \sn{W_jR_0}{2p}+\sn{R_0W_j}{2p}
 \lesssim\lambda^{\sigma/2-1}\|W_j\|_{\mathcal X}.
\]
Hence, by Schatten H\"older,
\[
 \sn{W_1(R-R_0)W_2}{p}
 \lesssim\lambda(1+v^{-1})\sn{W_1R_0}{2p}\sn{R_0W_2}{2p}
 \lesssim v^{-1}\lambda^{\sigma-1}
 \|W_1\|_{\mathcal X}\|W_2\|_{\mathcal X}.
\]
Together with \eqref{par} at $w_0$ this proves the assertion for bounded weights.

Finally, let $W_1,W_2\in\mathcal X$ and write
$W_{j,m}=W_j\mathbf 1_{\{|W_j|\leq m\}}$. Let $A_0$ be the
Laplacian in the closed case and the Neumann realization in the
boundary case, and denote the corresponding spectral projector onto frequencies in $[0,1)$ by $\Pi_0^{A_0}$. Let \(P_0\) be the orthogonal projection onto the normalized constant function. Since its range lies in \(\operatorname{ran}\Pi_0^{A_0}\),
\[
0\le W_{j,m}P_0W_{j,m}^*
   \le W_{j,m}\Pi_0^{A_0}W_{j,m}^*.
\]
The first operator has rank at most one, with Schatten norm \(\|W_{j,m}\|_2^2/\operatorname{Vol}_g(M)\). Monotonicity of the Schatten norm on positive operators, \eqref{eq:truncation-asspt-X} and \(\eqref{cl}\) give 
\[
 \frac{\|W_{j,m}\|_{L^2(M)}^2}{\operatorname{Vol}_g(M)}
 \leq \|W_{j,m}\Pi_0^{A_0}W_{j,m}^*\|_{\mathcal I_p}
 \lesssim \|W_{j,m}\|_{\mathcal X}^2
 \lesssim \|W_j\|_{\mathcal X}^2.
\]
By monotone convergence, $W_j\in L^2(M)$. In particular,
$W_1^*f,W_2g\in L^2(M)$ for every $f,g\in C_c^\infty(M^\circ)$.
We now apply \eqref{par} to the operator $T_m=W_{1,m}RW_{2,m}$. The assumption \eqref{eq:truncation-asspt-X} gives a uniform $\mathcal I_p$ bound by the right-hand side of \eqref{par}, up to a
factor $C_{\mathcal X}^2$. By dominated convergence,
\[
 \langle f,T_m g\rangle
 \to \langle W_1^*f,RW_2 g\rangle
\qquad f,g\in C_c^\infty(M^\circ).
\]
Since $C_c^\infty(M^\circ)$ is dense in $L^2(M)$ and the $T_m$ are
uniformly bounded in operator norm, $T_m$ converges in the weak
operator topology to the bounded operator $T$ representing this
form. For every finite-rank orthogonal projection $P$, the
compressions $PT_mP$ converge to $PTP$ in $\mathcal I_p$.
Taking the supremum over such $P$ gives \eqref{par} for
$T=W_1RW_2$.
\end{proof}

\begin{proof}[Proof of Corollary \ref{cor:intro-resolvent}]
Let $W\in L^\infty(M)$. For either boundary condition, the nonzero
eigenvalues of $W\Pi_k W^*$ coincide with those of
$\Pi_k |W|^2\Pi_k$. Let $(f_j)$ be an orthonormal eigenbasis of $\Pi_k |W|^2\Pi_k$
on $\Ran\Pi_k$, with eigenvalues
\(a_j=\langle f_j,|W|^2f_j\rangle\) in decreasing order.

For $k\geq1$ and $q\ne8$, the coefficient exponent in
Theorem~\ref{thm:main} is $p(q)'$. Since
$(q/2)'=r(q)/2$, H\"older's inequality gives
\[
 \left|\sum_j \nu_j a_j\right|
 \leq \||W|^2\|_{L^{r(q)/2}}
       \left\|\sum_j \nu_j|f_j|^2\right\|_{L^{q/2}}
 \lesssim k^{\sigma(q)}\|W\|_{L^{r(q)}}^2
          \|\nu\|_{\ell^{p(q)'}}.
\]
Taking the supremum over the unit ball of $\ell^{p(q)'}$ gives
\eqref{cl} with $\mathcal I_p=\mathfrak S^{p(q)}$ and
$\mathcal X=L^{r(q)}(M)$.

At $q=8$, the restricted weak estimate in Theorem~\ref{thm:main}
and Lorentz H\"older give
\[
 \sum_{j=1}^m a_j
 =\int_M |W|^2\sum_{j=1}^m |f_j|^2\,\mathrm dV_g
 \lesssim k^{1/2}m^{1/2}\||W|^2\|_{L^{4/3,1}}
 \asymp k^{1/2}m^{1/2}\|W\|_{L^{8/3,2}}^2 .
\]
Dividing by $m^{1/2}$ and taking the supremum gives \eqref{cl}
with $\sigma=1/2$, $\mathcal I_p=\mathfrak S^{2,\infty}$ and
$\mathcal X=L^{8/3,2}(M)$. For $k=0$, since there are only a finite number of
eigenfunctions with frequencies in $[0,1)$ and since eigenfunctions are smooth by elliptic regularity,
$\|W\Pi_0W^*\|_{\mathfrak S^1}\lesssim\|W\|_{L^2}^2$.

The cluster hypothesis \eqref{cl} thus holds for both boundary conditions,
and bounded truncations are contractive in both $\mathcal X=L^{r(q)}(M)$ and $\mathcal X=L^{8/3,2}(M)$, thus verifying \eqref{eq:truncation-asspt-X}. Apply Corollary~\ref{cluster} with
$w=\pm\lambda+\I$, so that $w^2=(\lambda\pm\I)^2$,
$\im w=1$ and $|w|\asymp\lambda$.
\end{proof}

\section{Proof of Theorem \ref{comp}}\label{s:comparison}

Write $\mathcal N_j=\mathcal N(W_j)$, which we may assume finite.
For either ideal we use $\sn{T}{2p}^2\asymp\sn{TT^*}{p}$ and
$\sn{T_1T_2}{p}\lesssim\sn{T_1}{2p}\sn{T_2}{2p}$, which follow from
Subsection~\ref{ss:Schatten} and $s_{2j-1}(T_1T_2)\leq s_j(T_1)s_j(T_2)$.
With $D=(A+\lambda^2)^{1/2}$, positivity in \eqref{N} gives
\begin{align}
 \sn{WR}{2p}+\sn{RW}{2p}
 &\lesssim(\lambda v)^{-1/2}\mathcal N(W),\quad
 \sn{WD^{-1}}{2p}\lesssim\mathcal N(W),\label{basic}\\
 \sn{WRD}{2p}+\sn{DRW}{2p}
 &\lesssim(\lambda/v)^{1/2}\mathcal N(W).\label{der}
\end{align}
For \eqref{der} use $RD=D^{-1}+(z+\lambda^2)RD^{-1}$ and $v\leq\lambda$.
We may take adjoints since $R$ is normal and replacing $W$ by
$\overline W$ only changes its phase. In particular, for any bounded
$F:\Hc\to H^1(M)$ from a Hilbert space, we have
\begin{equation}\label{reverse}
 \sn{WF}{2p}\lesssim(\lambda/v)^{1/2}\mathcal N(W)
 \|D^{-1}(A-z)F\|.
\end{equation}
Indeed, $F=(RD)D^{-1}(A-z)F$ in the form sense. Here $\|Df\|_2$
is the $H^1_\lambda$ norm and $\|D^{-1}f\|_2$ its dual norm.

\subsection*{Localization and elliptic frequencies}
Choose a finite family of smooth cutoffs $\chi$ supported in small
coordinate balls and satisfying $\sum_\chi\chi^2=1$. It suffices to show
that, for each $\chi$,
\[
 \sn{\chi^2 W_1RW_2}{p}\lesssim\mathcal N_1\mathcal N_2.
\]
The product rule on $M$ gives
\[
 (A-z)\chi RW_2=\chi W_2+[A,\chi]RW_2.
\]
Let $J_\lambda=(\lambda^2-\Delta)^{1/2}$ in local coordinates.
Extending the output of $\chi RW_2$ by zero, we have
\begin{equation}\label{eq:comparison-local-energy}
 \sn{J_\lambda(\chi RW_2)}{2p}
 +\sn{[A,\chi]RW_2}{2p}
 \lesssim(\lambda/v)^{1/2}\mathcal N_2.
\end{equation}
This follows from \eqref{der}, since $[A,\chi]$ is first order and the
local and global $H^1_\lambda$ norms are equivalent on functions
supported in the chart. For the weights $\chi W_j$, extended by zero outside the chart, we have
\begin{equation}\label{eq:comparison-elliptic}
 \sn{(\chi W_j)J_\lambda^{-1}}{2p}
 +\sn{J_\lambda^{-1}(\chi W_j)}{2p}
 \lesssim\mathcal N_j
\end{equation}
by composing $W_jD^{-1}$ with $D\chi J_\lambda^{-1}$ in the chart and
taking adjoints.

As in Subsection~\ref{ss:microlocal-partition-of-unity}, use a smooth
Fourier partition at scale $\lambda$ into low and high frequencies
and finitely many cones in a narrow annulus about $|\zeta|=\lambda$.
After a linear change of coordinates, extend $g^{jk}$ to a Lipschitz
matrix on $\R^n$ uniformly close to the identity. With $\rho$ the
volume density of the extended metric, set
\[
 G^{jk}=\rho g^{jk},\qquad P=D_jG^{jk}D_k-\rho z.
\]
In the chart, $P=\rho(A-z)$, so
\begin{equation}\label{eq:comparison-local}
 P(\chi RW_2)=\rho\chi W_2+\rho[A,\chi]RW_2.
\end{equation}

Let $Q$ be either the low- or the high-frequency multiplier in the
partition, with symbol supported in $|\zeta|\leq(1-c)\lambda$ or
$|\zeta|\geq(1+c)\lambda$, respectively. Set
$P_0=P+\rho(z-\lambda^2)$. By Plancherel and closeness to the
Euclidean metric,
\begin{align}\label{eq:JQU}
 \|J_\lambda Qu\|_2^2
 \lesssim |\langle Qu,P_0Qu\rangle|
 \leq \|J_\lambda Qu\|_2\|J_\lambda^{-1}P_0Qu\|_2.
\end{align}
For a Lipschitz function $m$, \cite[Lemma~2.97]{BahouriCheminDanchin2011}
gives $\|[m,Q]\|_{L^2\to L^2}\lesssim
\lambda^{-1}\|\nabla m\|_\infty$. For the high-frequency cutoff,
apply the lemma to $I-Q$, whose symbol is compactly supported.
Applying this with \(m=G^{jk}\) and \(m=\rho\) yields
$\|J_\lambda^{-1}[P_0,Q]J_\lambda^{-1}\|\lesssim\lambda^{-1}$.
Using \eqref{eq:comparison-local}, $|z-\lambda^2|=2\lambda v$,
and the boundedness of multiplication by $\rho$ on $H^{-1}_\lambda$,
we obtain
\begin{align*}
 \sn{J_\lambda Q(\chi RW_2)}{2p}
 &\lesssim \sn{J_\lambda^{-1}P_0Q(\chi RW_2)}{2p}\\
 &\lesssim \sn{J_\lambda^{-1}(\chi W_2)}{2p}
   +\lambda^{-1}\sn{[A,\chi]RW_2}{2p}\\
 &\quad{}+(v/\lambda)\sn{J_\lambda(\chi RW_2)}{2p}\\
 &\lesssim \mathcal N_2.
\end{align*}
The first inequality follows from \eqref{eq:JQU} by the min--max principle. The last follows from
\eqref{eq:comparison-local-energy} and \eqref{eq:comparison-elliptic}.
Thus \eqref{eq:comparison-elliptic} also gives
\[
 \sn{(\chi W_1)Q(\chi RW_2)}{p}
 \lesssim\mathcal N_1\mathcal N_2.
\]

\subsection*{Factorization on a cone}
Write $y=(t,x)$, $\zeta=(\tau,\xi)$, choosing the $t$-axis so that
$\tau$ has fixed sign and $|\tau|\gtrsim\lambda$ on the support of
the real cutoff $\Gamma=\Gamma(D_y/\lambda)$. As in \eqref{eq:factorization-of-p},
\[
 p_0=G^{jk}\zeta_j\zeta_k-\rho\lambda^2
     =e(\tau-a(y,\xi)),\qquad |e|\gtrsim\lambda
\]
on a slightly larger cone.
Choose a real spatial cutoff $B=\beta(D_x/\lambda)$ equal to one on
the projected support of $\Gamma$ and extend $a$ by a real frequency
cutoff so that $p_0(y,a,\xi)=0$ on $\supp\beta(\cdot/\lambda)$.
Set
\[
 L=D_t-a^w,\qquad C_v=R_L(\I v),\qquad
 b=\Gamma(\zeta/\lambda)/e,\qquad T=b(y,D_y).
\]
We use the Kohn--Nirenberg quantization here so that $BT^*=T^*$.

The symbols $c=a,b$ of orders $m=1,-1$, respectively, have
compact support in the scaled frequency $\eta/\lambda$ and satisfy
$\|\partial_\eta^\alpha c(\cdot,\eta)\|_{W^{1,\infty}}
\lesssim_\alpha\lambda^{m-|\alpha|}$ with $\eta=\xi,\zeta$, respectively.
In frequency dimension $d$ their kernels are bounded by
$C_N\lambda^{m+d}\langle\lambda(y-y')\rangle^{-N}$ by integration
by parts, with $x,x'$ in place of $y,y'$ for spatial operators.
The same bound holds for a first derivative of the symbol in the base
variable. Hence changing quantization or replacing a composition by
the quantization of the product gives an $L^2$ error of order one
less than the total order. Indeed, freezing the symbols at the output
point introduces a kernel distance, gaining $\lambda^{-1}$ by Schur's
test. This applies also to $a^w\Gamma$, with $t$ fixed in the spatial kernel.

The analogue of \eqref{eq:characteristic-factorization} is
\begin{equation}\label{eq:comparison-factor}
 (L-\I v)\Gamma=T^*P+E,\qquad
 \|EJ_\lambda^{-1}\|\lesssim v/\lambda .
\end{equation}
In fact, $P^*T=(p_0b)(y,D_y)$ up to an error of norm
$O(v/\lambda)$ from $L^2$ to $H^{-1}_\lambda$. In the identity
$D_kT=(\zeta_k b)(y,D_y)+(D_k b)(y,D_y)$, 
the second term is $O(\lambda^{-1})$ on $L^2$, so its contribution
to $P^*T$ is $O(\lambda^{-1})$ from $L^2$ to $H^{-1}_\lambda$.
Differentiating the
coefficients of $G^{jk}\zeta_k b$ costs $O(1)$ on $L^2$, and
$|\bar z-\lambda^2|\|T\|\lesssim v$. Taking adjoints and using
$p_0 b=(\tau-a)\Gamma$ and $v\geq1$ gives \eqref{eq:comparison-factor}.

\subsection*{The one-sided estimate}
For $h\in\R^n$, set $S_hF(y)=F(y-h/\lambda)$. We claim that
\begin{equation}\label{eq:comparison-lift}
 \sn{(\chi W_j)S_h B C_v}{2p}
 \lesssim (1+|h|/v)(\lambda/v)^{1/2}\mathcal N_j.
\end{equation}
The proof in Subsection~\ref{ss:operator-dyn} applies with
$\mathfrak h=L^2(\R^{n-1})$ since $a^w(t)$ is bounded, self-adjoint
and Lipschitz in $t$. For $r=C_v F$ we have
$\|r\|_2\leq v^{-1}\|F\|_2$ and $D_t r=a^w r+F_v$, where
$F_v=F+\I v r$. Thus $\|J_\lambda Br\|_2\lesssim(\lambda/v)\|F\|_2$.

To see that $\|J_\lambda^{-1}PBr\|_2\lesssim\|F\|_2$, substitute
$D_t^2r=(a^w)^2r+[D_t,a^w]r+a^w F_v+D_tF_v$ in $PBr$ in the sense
of distributions. With $j,k$ restricted to spatial indices we have
\[
 G^{tt}B(a^w)^2+2G^{tj}D_jB a^w+G^{jk}D_jD_kB-\rho\lambda^2B
 =O(\lambda)
\]
in operator norm on $L^2_x$, by the kernel bounds and
$\beta p_0(y,a,\xi)=0$. The commutator $[D_t,a^w]$ is $O(\lambda)$
by the same bounds for the weak derivative. Since
$|z-\lambda^2|=2\lambda v$, all terms, including those with a
derivative on $G^{jk}$, are $O(\lambda\|F\|_2)$ in $L^2$ except
$G^{tt}BD_tF_v$, which is $O(\|F_v\|_2)$ in $H^{-1}_\lambda$.

Translation changes $G^{jk}$ and $\rho$ by $O(|h|/\lambda)$,
so by the divergence form and the product rule,
\[
 \|J_\lambda^{-1}P\chi S_h Br\|_2
 \lesssim\|F\|_2+\lambda^{-1}(1+|h|)\|J_\lambda Br\|_2.
\]
Transferring $\chi S_h BC_v$ to $M$ and applying \eqref{reverse}
gives \eqref{eq:comparison-lift}.

\subsection*{Conclusion}
Let $\cT$ denote triangular truncation of the time kernel,
$(\cT K)(t,s)=\mathbf1_{\{s<t\}}K(t,s)$. By \eqref{eq:R_L}
and \eqref{eq:R_LR_L*},
\[
\begin{aligned}
 (\chi W_1)BC_vBS_h(\chi W_2)
 =2\I v\,\cT\Big[
   \big((\chi W_1)BC_v\big)
   \big(S_h(\chi\overline{W_2})S_{-h}BC_v\big)^*
 \Big]S_h.
\end{aligned}
\]
Both
factors inside $\cT$ are Hilbert--Schmidt by the calculation in
Remark~\ref{rem:fourier-cutoff-hilbert-schmidt}, with
$\beta(D_x/\lambda)$ and the time integral
$\int_0^\infty e^{-2vs}\dd s=(2v)^{-1}$.

By Theorem~\ref{thm:Gohberg-Krein} and the observation following it,
$\cT$ is bounded on $\Schat^r$ for
$1<r<\infty$. Interpolation between two such classes with
exponents on either side of $p$ gives boundedness on
$\Schat^{p,\infty}$. Applying \eqref{eq:comparison-lift} at
$0$ and $-h$, and using unitary invariance and
$\mathcal N(\overline{W_2})=\mathcal N(W_2)$, gives
\begin{equation}\label{eq:comparison-truncated}
 \sn{(\chi W_1)BC_vBS_h(\chi W_2)}{p}
 \lesssim \lambda(1+|h|/v)\mathcal N_1\mathcal N_2.
\end{equation}

By \eqref{eq:comparison-local}, \eqref{eq:comparison-factor},
$B\Gamma=\Gamma$, and $BT^*=T^*$,
\[
\begin{aligned}
 (\chi W_1)\Gamma(\chi RW_2)
 &= (\chi W_1)BC_vBT^*\rho(\chi W_2)\\
 &\quad+(\chi W_1)BC_v
 \bigl(T^*\rho[A,\chi]RW_2+E(\chi RW_2)\bigr).
\end{aligned}
\]
By \eqref{eq:comparison-local-energy}, the expression in parentheses
has $\cI_{2p}$ norm $O((v/\lambda)^{1/2}\mathcal N_2)$, since
$\|T^*\rho\|\lesssim\lambda^{-1}$ and
$\|EJ_\lambda^{-1}\|\lesssim v/\lambda$. Thus
\eqref{eq:comparison-lift} with $h=0$ bounds the second term
by $C\mathcal N_1\mathcal N_2$ in $\cI_p$.

For the first term, the kernel formula
\eqref{eq:common-spacetime-cutoff-kernel} in dimension $n$ gives
\[
 T^*\rho=\lambda^{-1}\int_{\R^n}S_h c_h\,\dd h,
 \qquad \|c_h\|_\infty\lesssim_N\langle h\rangle^{-N},
\]
where $c_h$ acts by multiplication. Commuting $c_h$ past
$\chi W_2$ and integrating \eqref{eq:comparison-truncated} gives the same
$\cI_p$ bound for the first term, since $N>n+1$ and $v\geq1$.
For the weak ideal, first integrate after compression to an arbitrary
finite-dimensional subspace and then take the supremum over these subspaces.

Summing over the characteristic cones and the two elliptic pieces
gives the estimate for $\chi^2W_1RW_2$. Summing over $\chi$ gives
\eqref{target}.\hfill$\square$

\appendix

\section{Pseudodifferential calculus}\label{sec:Pseudodifferential-calculus}
We briefly recall the pseudodifferential calculus used throughout the paper.

\begin{definition}[Symbols with large parameter]
Let $a(x,\xi;\lambda)$ be a family of symbols in $(x,\xi)\in T^*\R^d$, depending on a large parameter $\lambda\geq 1$. For $\sigma\in [0,1]$,  we say $a(x,\xi;\lambda)\in S^m_{\lambda;\sigma}$ if, for all multi-indices $\alpha,\beta$, there exist constants $C_{\alpha,\beta}$ such that
\begin{align}\label{eq:symbol-bounds-Sm}
|\partial_{x}^{\alpha}\partial_{\xi}^{\beta}a(x,\xi;\lambda)|&\leq C_{\alpha,\beta}\,\lambda^{\sigma |\alpha|}(\lambda+|\xi|)^{m-|\beta|}.
\end{align}
 If $s>0$, we say $a(x,\xi;\lambda)\in C^sS^m_{\lambda;\sigma}$ if the stronger bound 
 \begin{align}\label{eq:symbol-bounds-CsSm} |\partial_{x}^{\alpha}\partial_{\xi}^{\beta}a(x,\xi;\lambda)|&\leq
 C_{\alpha,\beta}\,\lambda^{\sigma(|\alpha|-s)_+}(\lambda+|\xi|)^{m-|\beta|}
 \end{align}
 holds, where $r_+=\max(r,0)$. 
 
 We also define the fixed-frequency classes $S_{\lambda,\lambda^{\sigma}}$ and $C^sS_{\lambda,\lambda^{\sigma}}$ to consist of all bounded symbols for which \eqref{eq:symbol-bounds-Sm} or \eqref{eq:symbol-bounds-CsSm} hold with $m=0$ and $(\lambda+|\xi|)$ replaced by $\lambda$.
\end{definition}

We use these classes both for spatial quantization depending smoothly on an additional
parameter $t$ and for full spacetime quantization.
In the second case, $t$ and its dual variable $\tau$ are part of the phase space.

The \emph{Kohn-Nirenberg quantization} of a symbol $a$ is the pseudodifferential operator defined by 
\[
a(x,D;\lambda)u(x):=(2\pi)^{-d}\int_{\R^d}\e^{\I x\cdot\xi}a(x,\xi;\lambda)\widehat{u}(\xi)\rd\xi,\quad u\in\mathcal{S}(\R^d),
\]
We also use the \emph{Weyl quantization}, defined by
\begin{align*}
    a^w(x,D;\lambda)u(x):=(2\pi)^{-d}\int_{\R^d}\int_{\R^d}\e^{\I (x-y)\cdot\xi}a\Big(\frac{x+y}{2},\xi,\lambda\Big)u(y)\rd y\rd\xi,\quad u\in \mathcal{S}(\R^d).
\end{align*}
If $a$ is real-valued, then $a^w$ is symmetric; if in addition, $a^w$ is bounded, then it is self-adjoint. The class of pseudodifferential operators with symbols in $S^m_{\lambda;\sigma}$ is denoted by $OPS^m_{\lambda;\sigma}$. Setting $$S^{-\infty}_{\lambda;\sigma}:=\bigcap_{m\in\R}S^{m}_{\lambda;\sigma}$$ we call an element in $OPS^{-\infty}_{\lambda;\sigma}$ a \emph{smoothing operator}. 

For the bounded symbol classes, the notation $a\in\lambda^mS_{\lambda,\lambda^{\sigma}}$
and $a\in\lambda^mC^1S_{\lambda,\lambda^{\sigma}}$ means that
$\lambda^{-m}a$ belongs to the corresponding class.
The class of pseudodifferential operators with symbols in
$S_{\lambda,\lambda^{\sigma}}$ is denoted by $OPS_{\lambda,\lambda^{\sigma}}$. 

For $\sigma\in [0,1)$ there is a full asymptotic calculus; see, e.g., \cite{cuenin2025spectralclusterboundsorthonormal} for details. Here we consider the case $\sigma=1$ for which only a first-order calculus is available.

\begin{lemma}[First-order calculus]\label{lem:composition and adjoint}
The following hold.
\begin{enumerate}
\item [(i)]If $a\in C^1 S^m_{\lambda;1}$, then
\[
a^w(x,D;\lambda)=a(x,D;\lambda)+E_1,
\qquad E_1\in OPS^{m-1}_{\lambda;1}
\]

\item[(ii)] If $a\in S^{m_1}_{\lambda;1}$ and $b\in C^1 S^{m_2}_{\lambda;1}$,
then
\[
a(x,D;\lambda)\,b(x,D;\lambda)=(ab)(x,D;\lambda)+E_2,
\qquad E_2 \in OPS^{m_1+m_2-1}_{\lambda;1}
\]
\item[(iii)] If $a\in\lambda^mC^1S_{\lambda,\lambda}$, then
\[
a^w(x,D;\lambda)=a(x,D;\lambda)+E_3,
 \qquad E_3\in\lambda^{m-1}OPS_{\lambda,\lambda}.
\]
\item[(iv)] If $a\in\lambda^{m_1}S_{\lambda,\lambda}$ and
$b\in\lambda^{m_2}C^1S_{\lambda,\lambda}$, then
\[
 a(x,D;\lambda)\,b(x,D;\lambda)=(ab)(x,D;\lambda)+E_4,
 \qquad E_4\in\lambda^{m_1+m_2-1}OPS_{\lambda,\lambda}.
\]
If, in addition, $a\in\lambda^{m_1}C^1S_{\lambda,\lambda}$, then
\[
 a^w(x,D;\lambda)b^w(x,D;\lambda)=(ab)^w(x,D;\lambda)+E_5,
 \qquad E_5\in\lambda^{m_1+m_2-1}OPS_{\lambda,\lambda}.
\]
In particular, by Proposition \ref{prop: boundedness of order zero symbols} and Corollary \ref{cor:Sobolev-boundedness},
\begin{align}
\|E_1\|_{H^{s}_{\lambda}\to H^{s-m+1}_{\lambda}}+\|E_2\|_{H^{s}_{\lambda}\to H^{s-m_1-m_2+1}_{\lambda}}\lesssim 1,\\
\|E_3\|\lesssim \lambda^{m-1},\quad \|E_4\|+\|E_5\|\lesssim \lambda^{m_1+m_2-1}.
\end{align}
\end{enumerate}
\end{lemma}

\begin{proof}
We only prove (i) and (ii); the proofs for (iii) and (iv) are similar. 

Let $U_\lambda$ be the unitary scaling operator
\begin{align}\label{def. Ulambda}
 (U_\lambda u)(x):=\lambda^{-d/2}u(\lambda^{-1}x),
\end{align}
and set
\[
 \widetilde a(x,\xi;\lambda)
 :=\lambda^{-m} a(\lambda^{-1}x,\lambda\xi;\lambda).
\]
For either quantization, conjugation by $U_\lambda$ gives
\begin{align}
 U_\lambda a(x,D;\lambda)U_\lambda^{-1}
 &=\lambda^m\widetilde a(x,D;\lambda),\label{eq: conjugation-a}\\
 U_\lambda a^w(x,D;\lambda)U_\lambda^{-1}
 &=\lambda^m\widetilde a^w(x,D;\lambda).\label{eq: conjugation-a-Weyl}
\end{align}
If $a\in S^m_{\lambda;1}$, then
\[
|\partial_x^\alpha\partial_\xi^\beta\widetilde a|
       \lesssim_{\alpha,\beta}\langle\xi\rangle^{m-|\beta|},
\]
hence the normalized symbols are bounded in the standard H\"ormander classes $S^m_{1,0}$.
If $a\in C^1S^m_{\lambda;1}$, every derivative with
$|\alpha|\geq1$ has an additional factor $\lambda^{-1}$. 

Write $\widetilde{a}^w(x,D;\lambda)=\widetilde{c}(x,D;\lambda)$.
The standard change-of-quantization formula \cite[Theorem 4.13]{Zworski-2012} expresses $\widetilde c(x,\xi;\lambda)$ as the oscillatory integral
\[
\widetilde c(x,\xi;\lambda)
=\frac1{(2\pi)^d}\iint
e^{-\I z\cdot\eta}
\widetilde a\!\left(x+\frac z2,\xi+\eta;\lambda\right)\,dz\,d\eta.
\]
First-order Taylor expansion in the base variable and subsequent integration by parts in $\eta$ give
\[
 \widetilde c(x,\xi;\lambda)-\widetilde{a}(x,\xi;\lambda)
    =\lambda^{-1}r_1(x,\xi;\lambda),
 \qquad r_1\in S^{m-1}_{1,0},
\]
with uniform seminorm bounds with respect to $\lambda$. This proves (i).

The corresponding composition remainder for normalized
symbols $\widetilde a,\widetilde b$ is the oscillatory integral
\[
 \frac{1}{\I(2\pi)^d}\sum_{j=1}^d
 \int_0^1\iint e^{-\I z\cdot \eta}
 (\partial_{\xi_j}\widetilde a)(x,\xi+\eta)
 (\partial_{x_j}\widetilde b)(x+tz,\xi)\,dz\,d\eta\,dt.
\]
This follows by expanding $\widetilde b(x+z,\xi)$ at $x$ and
integrating the factor $z_j$ by parts in $\eta_j$.
The ordinary $S^m_{1,0}$ symbol bounds show that this is of the form
$\lambda^{-1}r_{2}(x,\xi;\lambda)$ with $r_2\in S^{m_1+m_2-1}_{1,0}$ uniformly in $\lambda$. This proves (ii).
\end{proof}



\begin{proposition}[$L^2$ boundedness of order zero symbols]
\label{prop: boundedness of order zero symbols}
If $a\in S_{\lambda,\lambda}$, then its Weyl
quantization is bounded on $L^2$, uniformly in $\lambda$:
\[
\|a^w(x,D;\lambda)\|_{2\to2}\lesssim1.
\]
In particular, this holds for $a\in S^0_{\lambda;1}\subset S_{\lambda,\lambda}$. 
The implicit constant depends only on finitely many symbol seminorms. 
\end{proposition}

\begin{proof}
Under the same rescaling as in the proof of Lemma \ref{lem:composition and adjoint}, 
the defining estimates for $S_{\lambda,\lambda}$ imply
\[
 |\partial_x^\alpha\partial_\xi^\beta
       \widetilde a(x,\xi;\lambda)|
 \leq C_{\alpha,\beta}.
\]
Thus $\widetilde a$ is uniformly bounded in $S^0_{0,0}$.
Changing quantization preserves $S^0_{0,0}$, so the Calder\'on--Vaillancourt
theorem gives the bound for either quantization, see
\cite[Theorems 4.13 and 4.23(i)]{Zworski-2012}.
Unitary conjugation proves the asserted estimates.
\end{proof}

\begin{corollary}[Boundedness between Sobolev spaces]
\label{cor:Sobolev-boundedness}
Let $J_{\lambda}=(\lambda^2-\Delta)^{1/2}$ and $H^{s}_{\lambda}:=J_{\lambda}^{-s}L^2(\R^d)$ for $s\in\R$. 
If $a\in S^m_{\lambda;1}$, then for either quantization
\[
\|a(x,D;\lambda)\|_{H^{s}_{\lambda}\to H^{s-m}_{\lambda}}\lesssim 1.
\]
\end{corollary}

\begin{proof}
Conjugating $J_\lambda^{s-m}a(x,D;\lambda)J_\lambda^{-s}$ by
$U_\lambda$ as in Lemma~\ref{lem:composition and adjoint} gives
\[
 \langle D\rangle^{s-m}\widetilde a(x,D;\lambda)\langle D\rangle^{-s}.
\]
Since $\widetilde a$ is uniformly bounded in $S^m_{1,0}$, the usual
symbolic calculus gives a uniformly bounded family of symbols in $S^0_{1,0}$.
The claim follows from the Calder\'on--Vaillancourt theorem.
\end{proof}

\begin{proposition}[Hilbert-Schmidt norm]\label{prop:Hilbert-Schmidt norm}
Let $a\in \mathcal{S}'(\R^{2d})$. Then $A_{\lambda}=a(x,D;\lambda)$ is a Hilbert-Schmidt operator if and only if $a\in L^2(\R^{2d})$. In this case,
\[
\|A_{\lambda}\|^2_{\mathfrak{S}^2(L^2(\R^d))}=(2\pi)^{-d}\int_{\R^{d}}\int_{\R^{d}}|a(x,\xi;\lambda)|^2\rd x\rd\xi.
\]
In particular, if $A_{\lambda}$ is a smoothing operator and $\phi\in C_c^{\infty}(\R^d)$, then 
\[
\|\phi A_{\lambda}\|_{\mathfrak{S}^2(L^2(\R^d))}\lesssim_{N,\phi} \lambda^{-N}\quad\forall N>0.
\]
\end{proposition}

\begin{proof}
See, e.g., \cite[Proposition 9.2]{MR1735654}.
\end{proof}

\subsection*{Acknowledgements}

Support was provided by the Engineering \& Physical Sciences Research Council (EP/X011488/1).

\subsection*{Declaration of AI use}
We began this project in 2023 and presented early results at the LMS--Bath Symposium on Advances in Spectral Theory in July 2024 and at the LMS Harmonic Analysis and PDE meeting in Loughborough in November 2025. These talks preceded the release of the recent AI models used in preparing this manuscript.
During later revisions, we used OpenAI's ChatGPT to improve the exposition, review mathematical arguments for gaps, and explore possible ways to address them. We reviewed the suggestions, checked the arguments included in the manuscript, and revised the text as needed. We take full responsibility for the content of the article.

\bibliographystyle{siam}

\bibliography{biblio.bib}

@book {Grieserthesis,
    AUTHOR = {Grieser, Daniel},
     TITLE = {{$L^p$} bounds for eigenfunctions and spectral projections of
              the {L}aplacian near concave boundaries},
      NOTE = {Thesis (Ph.D.)--University of California, Los Angeles},
 PUBLISHER = {ProQuest LLC, Ann Arbor, MI},
      YEAR = {1992},
     PAGES = {87},
   MRCLASS = {Thesis},
  MRNUMBER = {2688254},
       URL =
              {http://gateway.proquest.com/openurl?url_ver=Z39.88-2004&rft_val_fmt=info:ofi/fmt:kev:mtx:dissertation&res_dat=xri:pqdiss&rft_dat=xri:pqdiss:9301953},
}

@article {MR4664427,
    AUTHOR = {Cuenin, Jean-Claude},
     TITLE = {From spectral cluster to uniform resolvent estimates on
              compact manifolds},
   JOURNAL = {J. Funct. Anal.},
  FJOURNAL = {Journal of Functional Analysis},
    VOLUME = {286},
      YEAR = {2024},
    NUMBER = {2},
     NOTE = {Article 110214},
      ISSN = {0022-1236,1096-0783},
   MRCLASS = {58J50 (35P15)},
  MRNUMBER = {4664427},
       DOI = {10.1016/j.jfa.2023.110214},
       URL = {https://doi.org/10.1016/j.jfa.2023.110214},
}

@Article{FrankSabin-2017rest,
  author   = {Frank, R. L. and Sabin, J.},
  title    = {Restriction theorems for orthonormal functions, {S}trichartz inequalities, and uniform {S}obolev estimates},
  journal  = {Amer. J. Math.},
  year     = {2017},
  volume   = {139},
  number   = {6},
  pages    = {1649--1691},
  fjournal = {American Journal of Mathematics},
  issn     = {0002-9327},
  mrclass  = {42B25 (46E30)},
  mrnumber = {3730931},
  url      = {https://doi.org/10.1353/ajm.2017.0041},
}

@article{FrankSabin-2017clust,
    AUTHOR = {Frank, Rupert L. and Sabin, Julien},
     TITLE = {Spectral cluster bounds for orthonormal systems and
              oscillatory integral operators in {S}chatten spaces},
   JOURNAL = {Adv. Math.},
  FJOURNAL = {Advances in Mathematics},
    VOLUME = {317},
      YEAR = {2017},
     PAGES = {157--192},
      ISSN = {0001-8708},
   MRCLASS = {42B20 (35P05 42B25)},
  MRNUMBER = {3682666},
MRREVIEWER = {Christoph Kriegler},
       DOI = {10.1016/j.aim.2017.06.023},
       URL = {https://doi.org/10.1016/j.aim.2017.06.023},
}

@book{Simon-2005,
  AUTHOR = {Simon, Barry},
  TITLE = {Trace ideals and their applications},
  SERIES = {Mathematical Surveys and Monographs},
  VOLUME = {120},
  EDITION = {Second},
  PUBLISHER = {American Mathematical Society, Providence, RI},
  YEAR = {2005},
  PAGES = {viii+150},
  ISBN = {0-8218-3581-5},
  MRCLASS = {47L20 (47A40 47A55 47B10 47B36 47E05 81Q15 81U99)},
  MRNUMBER = {2154153},
  MRREVIEWER = {Pavel B. Kurasov},
  DOI = {10.1090/surv/120},
  URL = {https://doi.org/10.1090/surv/120},
}

@book{Zworski-2012,
    AUTHOR = {Zworski, Maciej},
     TITLE = {Semiclassical analysis},
    SERIES = {Graduate Studies in Mathematics},
    VOLUME = {138},
 PUBLISHER = {American Mathematical Society, Providence, RI},
      YEAR = {2012},
     PAGES = {xii+431},
      ISBN = {978-0-8218-8320-4},
   MRCLASS = {58J40 (35P05 35S05 81Q20)},
  MRNUMBER = {2952218},
MRREVIEWER = {David Borthwick},
       DOI = {10.1090/gsm/138},
       URL = {https://doi.org/10.1090/gsm/138},
}

@Article{Sogge-1988-concerning,
  author     = {Sogge, C. D.},
  title      = {Concerning the {$L^p$} norm of spectral clusters for second-order elliptic operators on compact manifolds},
  journal    = {J. Funct. Anal.},
  year       = {1988},
  volume     = {77},
  number     = {1},
  pages      = {123--138},
  coden      = {JFUAAW},
  doi        = {10.1016/0022-1236(88)90081-X},
  fjournal   = {Journal of Functional Analysis},
  issn       = {0022-1236},
  mrclass    = {35P05 (35J25 58G25)},
  mrnumber   = {930395},
  mrreviewer = {David Gurarie},
  url        = {http://dx.doi.org/10.1016/0022-1236(88)90081-X},
}

@article {MR2316270,
    AUTHOR = {Smith, Hart F. and Sogge, Christopher D.},
     TITLE = {On the {$L^p$} norm of spectral clusters for compact manifolds
              with boundary},
   JOURNAL = {Acta Math.},
  FJOURNAL = {Acta Mathematica},
    VOLUME = {198},
      YEAR = {2007},
    NUMBER = {1},
     PAGES = {107--153},
      ISSN = {0001-5962},
   MRCLASS = {58J50 (35J15 35P15 47F05 47G10)},
  MRNUMBER = {2316270},
MRREVIEWER = {Elena A. Mazepa},
       DOI = {10.1007/s11511-007-0014-z},
       URL = {https://doi.org/10.1007/s11511-007-0014-z},
}

@book {MR407617,
    AUTHOR = {Kato, Tosio},
     TITLE = {Perturbation theory for linear operators},
    SERIES = {Grundlehren der Mathematischen Wissenschaften, Band 132},
   EDITION = {Second},
 PUBLISHER = {Springer-Verlag, Berlin-New York},
      YEAR = {1976},
     PAGES = {xxi+619},
   MRCLASS = {47-XX},
  MRNUMBER = {407617},
}

@article {MR5012875,
    AUTHOR = {Cuenin, Jean-Claude},
     TITLE = {Eigenvalue bounds for {S}chr\"odinger operators with complex
              potentials on compact manifolds},
   JOURNAL = {Forum Math.},
  FJOURNAL = {Forum Mathematicum},
    VOLUME = {38},
      YEAR = {2026},
    NUMBER = {3},
     PAGES = {649--665},
      ISSN = {0933-7741,1435-5337},
   MRCLASS = {58J50 (31C12 35P15)},
  MRNUMBER = {5012875},
MRREVIEWER = {Michael\ A.\ Perelmuter},
       DOI = {10.1515/forum-2024-0564},
       URL = {https://doi.org/10.1515/forum-2024-0564},
}

@book{BahouriCheminDanchin2011,
  author    = {Bahouri, Hajer and Chemin, Jean-Yves and Danchin, Rapha{\"e}l},
  title     = {Fourier Analysis and Nonlinear Partial Differential Equations},
  series    = {Grundlehren der mathematischen Wissenschaften},
  volume    = {343},
  publisher = {Springer},
  address   = {Berlin, Heidelberg},
  year      = {2011},
  doi       = {10.1007/978-3-642-16830-7}
}

@article {MR4150258,
    AUTHOR = {Guillarmou, Colin and Hassell, Andrew and Krupchyk, Katya},
     TITLE = {Eigenvalue bounds for non-self-adjoint {S}chr\"odinger
              operators with nontrapping metrics},
   JOURNAL = {Anal. PDE},
  FJOURNAL = {Analysis \& PDE},
    VOLUME = {13},
      YEAR = {2020},
    NUMBER = {6},
     PAGES = {1633--1670},
      ISSN = {2157-5045,1948-206X},
   MRCLASS = {58J50 (35P15 35R01 42B37 58J40)},
  MRNUMBER = {4150258},
MRREVIEWER = {Victor\ Kalvin},
       DOI = {10.2140/apde.2020.13.1633},
       URL = {https://doi.org/10.2140/apde.2020.13.1633},
}

@book {MR264447,
    AUTHOR = {Gohberg, I. C. and Kre{\u{\i}}n, M. G.},
     TITLE = {Theory and applications of {V}olterra operators in {H}ilbert
              space},
    SERIES = {Translations of Mathematical Monographs},
    VOLUME = {24},
      NOTE = {Translated from the Russian by A. Feinstein},
 PUBLISHER = {American Mathematical Society, Providence, RI},
      YEAR = {1970},
     PAGES = {x+430},
   MRCLASS = {47.45 (47.40)},
  MRNUMBER = {264447},
}

@misc{cuenin2025spectralclusterboundsorthonormal,
      title={Spectral cluster bounds for orthonormal functions on manifolds with nonsmooth metrics}, 
      author={Jean-Claude Cuenin and Ngoc Nhi Nguyen and Xiaoyan Su},
      year={2025},
      eprint={2505.05904},
      note={\href{https://arxiv.org/abs/2505.05904}{arXiv:2505.05904}},
      archivePrefix={arXiv},
      primaryClass={math.AP},
      url={https://arxiv.org/abs/2505.05904}, 
}

@book {MR493420,
    AUTHOR = {Reed, Michael and Simon, Barry},
     TITLE = {Methods of modern mathematical physics. {II}. {F}ourier
              analysis, self-adjointness},
 PUBLISHER = {Academic Press [Harcourt Brace Jovanovich, Publishers], New
              York-London},
      YEAR = {1975},
     PAGES = {xv+361},
   MRCLASS = {47-02 (81.47)},
  MRNUMBER = {493420},
MRREVIEWER = {P.\ R.\ Chernoff},
}

@book{graham1991van,
  title={Van der Corput's method of exponential sums},
  author={Graham, Sidney W and Kolesnik, Grigori},
  volume={126},
  year={1991},
  publisher={Cambridge University Press}
}

@misc{NIST:DLMF,
         key = "{\relax DLMF}",
       title = "{\it NIST Digital Library of Mathematical Functions}",
howpublished = "\url{https://dlmf.nist.gov/}, Release 1.2.5 of 2025-12-15",
         url = "https://dlmf.nist.gov/",
        note = "F.~W.~J. Olver, A.~B. {Olde Daalhuis}, D.~W. Lozier, B.~I. Schneider,
                R.~F. Boisvert, C.~W. Clark, B.~R. Miller, B.~V. Saunders,
                H.~S. Cohl, and M.~A. McClain, eds."}

@article {MR393861,
    AUTHOR = {Friedlander, F. G.},
     TITLE = {The wave front set of the solution of a simple
              initial-boundary value problem with glancing rays},
   JOURNAL = {Math. Proc. Cambridge Philos. Soc.},
  FJOURNAL = {Mathematical Proceedings of the Cambridge Philosophical
              Society},
    VOLUME = {79},
      YEAR = {1976},
    NUMBER = {1},
     PAGES = {145--159},
      ISSN = {0305-0041,1469-8064},
   MRCLASS = {35L20},
  MRNUMBER = {393861},
MRREVIEWER = {H.\ Kumano-go},
       DOI = {10.1017/S0305004100052166},
       URL = {https://doi.org/10.1017/S0305004100052166},
}

@book {MR3243734,
    AUTHOR = {Grafakos, Loukas},
     TITLE = {Classical {F}ourier analysis},
    SERIES = {Graduate Texts in Mathematics},
    VOLUME = {249},
   EDITION = {Third},
 PUBLISHER = {Springer, New York},
      YEAR = {2014},
     PAGES = {xviii+638},
      ISBN = {978-1-4939-1193-6; 978-1-4939-1194-3},
   MRCLASS = {42-01 (42Bxx)},
  MRNUMBER = {3243734},
MRREVIEWER = {Atanas\ G.\ Stefanov},
       DOI = {10.1007/978-1-4939-1194-3},
       URL = {https://doi.org/10.1007/978-1-4939-1194-3},
}

@article {MR4912672,
    AUTHOR = {Hadama, Sonae},
     TITLE = {Asymptotic stability of a wide class of stationary solutions
              for the {H}artree and {S}chr\"odinger equations for infinitely
              many particles},
   JOURNAL = {Ann. H. Lebesgue},
  FJOURNAL = {Annales Henri Lebesgue},
    VOLUME = {8},
      YEAR = {2025},
     PAGES = {181--218},
      ISSN = {2644-9463},
   MRCLASS = {35Q40 (35B35 35B40)},
  MRNUMBER = {4912672},
}

@article {MR2002663,
    AUTHOR = {Birman, Mikhail Sh. and Solomyak, Michael},
     TITLE = {Double operator integrals in a {H}ilbert space},
   JOURNAL = {Integral Equations Operator Theory},
  FJOURNAL = {Integral Equations and Operator Theory},
    VOLUME = {47},
      YEAR = {2003},
    NUMBER = {2},
     PAGES = {131--168},
      ISSN = {0378-620X,1420-8989},
   MRCLASS = {47B25 (47A55 47B49 47G30)},
  MRNUMBER = {2002663},
MRREVIEWER = {Andrea\ Posilicano},
       DOI = {10.1007/s00020-003-1157-8},
       URL = {https://doi.org/10.1007/s00020-003-1157-8},
}

@book {MR1735654,
    AUTHOR = {Dimassi, Mouez and Sj\"ostrand, Johannes},
     TITLE = {Spectral asymptotics in the semi-classical limit},
    SERIES = {London Mathematical Society Lecture Note Series},
    VOLUME = {268},
 PUBLISHER = {Cambridge University Press, Cambridge},
      YEAR = {1999},
     PAGES = {xii+227},
      ISBN = {0-521-66544-2},
   MRCLASS = {35P20 (35S05 47F05 47G30 58J37 58J40 81Q20)},
  MRNUMBER = {1735654},
MRREVIEWER = {George\ D.\ Raikov},
       DOI = {10.1017/CBO9780511662195},
       URL = {https://doi.org/10.1017/CBO9780511662195},
}

@misc{MarzuolaMetcalfeTataru-2010,
  author = {Marzuola, Jeremy L. and Metcalfe, Jason and Tataru, Daniel},
  title = {Wave packet parametrices for evolutions governed by PDO's with rough symbols},
  year = {2010},
  note = {arXiv:math/0611252v2},
  url = {https://arxiv.org/abs/math/0611252}
}

@book {MR1814364,
    AUTHOR = {Gilbarg, David and Trudinger, Neil S.},
     TITLE = {Elliptic partial differential equations of second order},
    SERIES = {Classics in Mathematics},
   EDITION = {1998},
 PUBLISHER = {Springer-Verlag, Berlin},
      YEAR = {2001},
     PAGES = {xiv+517},
      ISBN = {3-540-41160-7},
   MRCLASS = {35-02 (35Jxx)},
  MRNUMBER = {1814364},
}
\end{document}